\documentclass[11pt,reqno]{amsproc}
\allowdisplaybreaks
\numberwithin{equation}{section}
\newlength{\drop}

\usepackage{fullpage}
\usepackage{graphicx}
\usepackage{tikz}
\usetikzlibrary{positioning}

\usepackage{amsmath}
\usepackage{amssymb}
\usepackage{bm}
\usepackage{siunitx}

\usepackage{booktabs}
\usepackage{tabularx}
\usepackage{array}
\usepackage{longtable}
\usepackage{multirow}
\usepackage{rotating}
\usepackage{bigstrut}
\usepackage{hhline}

\usepackage{float}
\usepackage{morefloats}
\usepackage{subcaption}
\usepackage{algorithm}
\usepackage{algpseudocode}
\usepackage{amsmath}

\theoremstyle{plain}

\usepackage{textcomp}
\usepackage{lettrine}
\usepackage{appendix}
\usepackage{enumerate}

\definecolor{APPinnerred}{RGB}{180,0,0}

\usepackage[
    font=small,
    labelfont=bf,
    justification=justified,
    format=plain
]{caption}

\usepackage[table]{xcolor}
\usepackage[most]{tcolorbox}

\definecolor{amethyst}{rgb}{0.6, 0.4, 0.8}
\definecolor{burgundy}{rgb}{0.5, 0.0, 0.13}

\newtcbox{\mymath}[1][]{%
    nobeforeafter,
    math upper,
    tcbox raise base,
    enhanced,
    colframe=blue!30!black,
    colback=blue!30,
    boxrule=1pt,
    #1}

\usepackage[semicolon,square,authoryear,sort]{natbib}
\usepackage{orcidlink}

\hypersetup{
    debug=false,
    colorlinks=true,
    pdfstartview=FitV,
    linkcolor=blue,
    citecolor=blue,
    urlcolor=blue
}

\usepackage[doipre={DOI:~}]{uri}

\title{Residual-Stress Shielding in Brittle Fracture: A Configurational Phase-Field Framework with Diffuse Virtual Crack Extension}

\author{\textbf{V.~S.~Maduri} and \textbf{K.~B.~Nakshatrala} \\
{\small Department of Civil and Environmental Engineering, University of Houston.}\\
{\small \textbf{Correspondence to}: knakshatrala@uh.edu (email), +1-713-743-4418 (phone)}}


\begin{document}

%===========================;
%  Title page of the paper  ;
%===========================;
\begin{titlepage}
  \drop=0.1\textheight
  \centering
  \vspace*{\baselineskip}
  \rule{\textwidth}{1.6pt}\vspace*{-\baselineskip}\vspace*{2pt}
  \rule{\textwidth}{0.4pt}\\[\baselineskip]
       {\Large \textbf{\color{burgundy}
       Residual-Stress Shielding in Brittle Fracture: A Configurational \\[0.3\baselineskip]
       Phase-Field Framework with Diffuse Virtual Crack Extension}}\\[0.3\baselineskip]
       \rule{\textwidth}{0.4pt}\vspace*{-\baselineskip}\vspace{3.2pt}
       \rule{\textwidth}{1.6pt}\\[0.25\baselineskip]
       \scshape
       An e-print of this paper is available on arXiv. \par
       \vspace*{0.25\baselineskip}
       Authored by \\[0.1\baselineskip]

    {\Large Venkat~S.~Maduri\,\orcidlink{0009-0006-9248-5827}\par} 
    {\itshape Graduate Student, Department of Civil \& Environmental Engineering \\
    University of Houston, Houston, Texas 77204.}\\[0.1\baselineskip]

    {\Large Kalyana~B.~Nakshatrala\,\orcidlink{0000-0002-1744-6338}\par}
    {\itshape Department of Civil \& Environmental Engineering \\
    University of Houston, Houston, Texas 77204. \\
    \textbf{phone:} +1-713-743-4418, \textbf{e-mail:} knakshatrala@uh.edu \\
    \textbf{website:} http://www.cive.uh.edu/faculty/nakshatrala}\\[0.1\baselineskip]
    %%%
    \begin{figure}[H]
        \centering
        \includegraphics[width=0.8\linewidth]{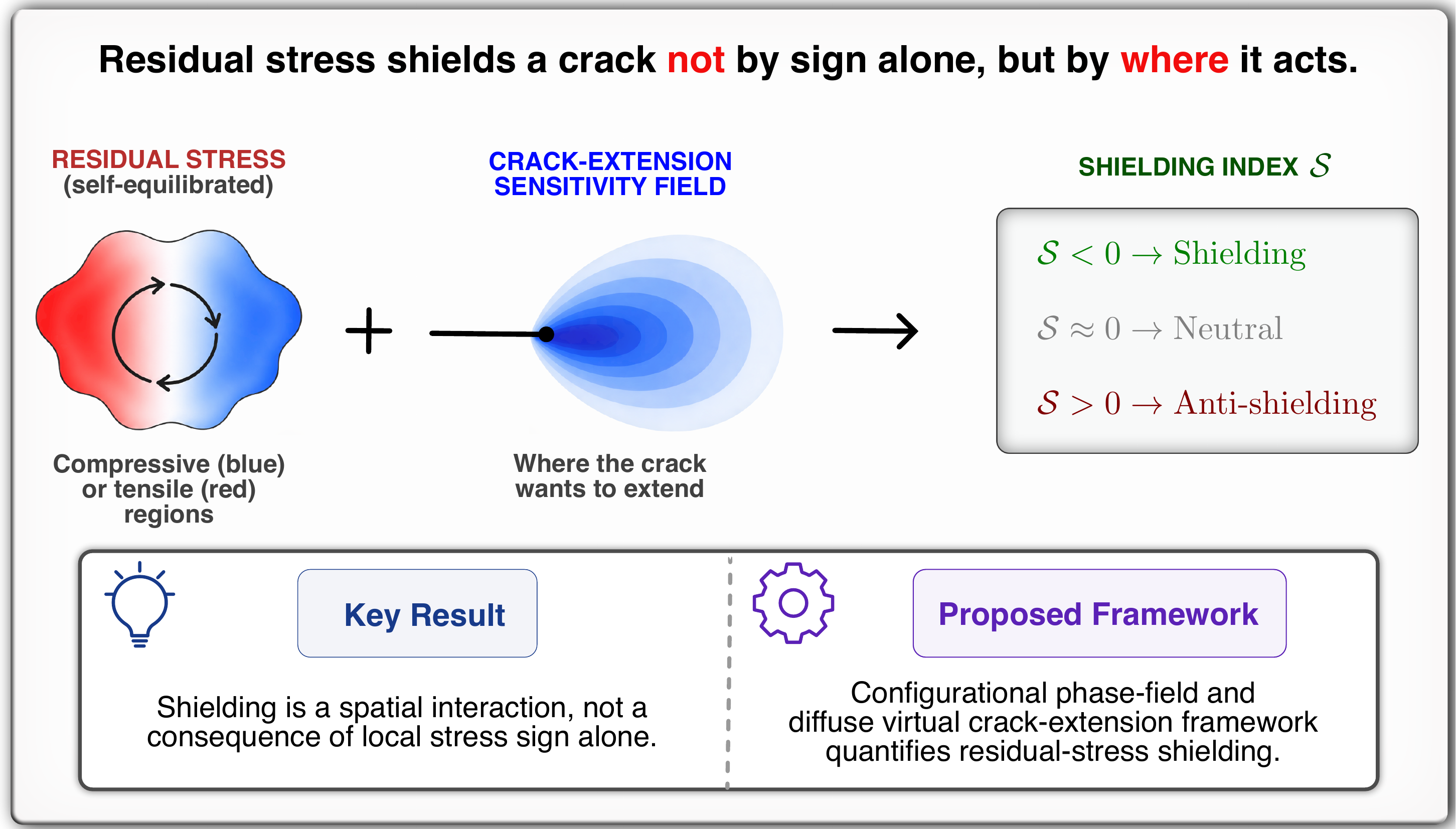}
        \captionsetup{labelformat=empty}
        \caption{\textbf{Graphical abstract.} Shielding, the reduction of the crack-driving force by the residual field, is governed by the spatial interaction between the equilibrated residual field and the crack-extension sensitivity field, rather than by the local sign of residual stress alone. The proposed configurational phase-field and diffuse virtual crack-extension framework isolates the residual-stress contribution to crack driving and quantifies it through the shielding index \(\mathcal{S}\): \(\mathcal{S}<0\) indicates shielding, \(\mathcal{S}\approx0\) neutrality, and \(\mathcal{S}>0\) anti-shielding.}
    \end{figure}
    %%%
    \vfill
    {\scshape 2026} \\
    {\small Computational \& Applied Mechanics Laboratory} \par
\end{titlepage}

%=========================;
%  Abstract of the paper  ;
%=========================;
\begin{abstract}
    When does a self-equilibrated residual-stress field impede a crack, and when does it promote its growth? This question arises in brittle solids manufactured by thermal treatment, coating deposition, phase transformation, sintering, peening, and additive manufacturing, and in composites affected by cure shrinkage, anisotropic contraction, and constituent mismatch. Previous phase-field studies have reported toughening, acceleration, arrest, and deflection in particular configurations, but they do not provide a general criterion for separating the effects of the initial stress state from those of applied loading. We address this gap through a variational formulation integrating phase-field fracture, configurational mechanics, and diffuse virtual crack extension. The phase field captures crack initiation and evolving geometry without explicit interface tracking; configurational mechanics supplies an energetic measure of propagation; and virtual crack extension partitions this measure according to the origin of its contributions. The body is first equilibrated under an eigenstrain-generated stress field and then externally loaded. A diffuse perturbation of the existing crack yields an interaction functional that isolates the residual-state contribution at the current fracture state. Its normalized value defines a shielding index whose sign identifies whether a selected extension mode is impeded, unaffected, or promoted. Crucially, this behavior is determined not by the stress value near the tip alone, but by the spatial interaction between the equilibrated field and the sensitivity to admissible crack advance. Numerical examples involving compressive, tensile, shifted, and self-equilibrated distributions demonstrate delayed growth, arrest, and acceleration consistent with the index. The proposed framework thus provides a mechanics-based diagnostic for isolating residual-stress effects and distinguishing them from other sources of variability in numerical predictions and experimental observations. 
\end{abstract}

%==============================;
%  Include all sections below  ;
%==============================;
% \input{Sections/S0_Residual_Stress_Notation}
\setcounter{figure}{0}
\setcounter{table}{0}

%*********************************************;
%                                             ;
%  NAME                                       ;
%    S1_Residual_Intro.tex                    ;
%                                             ;
%*********************************************;
\section{INTRODUCTION AND MOTIVATION}
\label{Sec:S1_Residual_Intro}

Residual stresses are ubiquitous in processed brittle and quasi-brittle solids and can either retard or promote fracture. Deliberately introduced compressive stresses improve resistance in chemically strengthened glass, transformation-toughened ceramics, and peened components \citep{Terakado2020,GarvieHanninkPascoe1975,SeilerKellerKashaevKlusemannKaestner2021}. In contrast, stresses generated by thermal contraction, phase transformation, curing shrinkage, coating deposition, sintering, additive manufacturing, and other nonuniform processes can drive cracking, delamination, warping, or strength loss \citep{WithersBhadeshia2001b,ClyneGill1996,MercelisKruth2006}. Such stresses arise across composites, metals, ceramics, coatings, and biological tissues; in arteries, for example, they persist without external loading and redistribute stresses through the vessel wall \citep{ChuongFung1983,Fung1991}. This dual role raises a fundamental question: \emph{what distinguishes residual-stress fields that shield a crack from those that enhance its driving force?}

Composite materials provide a particularly important setting for this question. Thermal-expansion mismatch, cure shrinkage, spatial variations in
temperature and degree of cure, and anisotropic ply constraint generate residual stresses at the ply and structural scales
\citep{HahnPagano1975,BogettiGillespie1992,WisnomGigliottiErsoyCampbellPotter2006,BaranCinarErsoyAkkermanHattel2017}. Secondary phases or embedded inclusions introduced for toughening, sensing, healing, or other functions add further heterogeneity and can alter both local stress fields and interlaminar fracture behavior \citep{TuricekKamalaNakshatralaHaikalPatrick2025}. The same mismatch mechanisms act at the constituent scale: between an inclusion and its surroundings they generate localized, self-equilibrated stresses near internal interfaces \citep{ClyneGill1996,ParlevlietBerseeBeukers2007}. Depending on their distribution, these stresses may promote matrix cracking, fiber--matrix debonding, delamination, and distortion, or instead impede crack growth; the shielding question posed above therefore arises at every scale.

A second motivation arises when numerical fracture predictions are compared with experiments. The observed response of a heterogeneous material may
reflect not only externally applied loading and fracture resistance, but also pre-existing residual stresses and microstructural variability. If
residual stresses are neglected, discrepancies between numerical predictions and experiments may be incorrectly attributed to that variability, to
geometric imperfections, or to uncertain material parameters. Quantifying the residual-stress contribution to crack driving is therefore important
both for fracture prediction and for interpreting numerical--experimental discrepancies.

The question posed at the outset---whether a residual-stress field shields a crack or enhances its driving force---is experimentally addressable because the underlying residual state can be characterized, even though stress itself is not measured directly. Diffraction techniques determine elastic lattice strains, from which residual stresses are reconstructed using elastic constants and a stress-free reference; laboratory X-ray diffraction probes the near-surface region, whereas neutron and high-energy synchrotron diffraction resolve stresses within the bulk \citep{WithersBhadeshia2001a,Withers2007}. These measurements provide residual-strain or reconstructed residual-stress fields that can inform the initial internal state used in fracture analysis. Characterizing the residual field, however, does not by itself establish whether that field impedes or promotes crack advance.

A common interpretation relies on the local stress sign: compression is read as beneficial, tension as detrimental. This heuristic is incomplete on two counts. First, residual stresses in a traction-free body satisfy global force and moment balance, so a compressive region may be accompanied by compensating tensile stresses elsewhere. A crack extending beyond the compressive region may therefore encounter a markedly different residual-stress environment. Second, and more fundamentally, fracture is governed by an energy balance. \emph{The relevant question is therefore not simply whether a crack encounters compression or tension, but whether the residual field decreases or increases the energy released during a prescribed crack extension.}

Classical fracture mechanics provides the basis for this energetic accounting. \citet{Griffith1921} formulated brittle fracture as an energy balance; \citet{Irwin1957} related this view to crack-tip stress-intensity factors; and \citet{Rice1968} introduced a path-independent integral characterizing the energy-release rate. In linear elastic fracture mechanics, the energy-release rate depends quadratically on the combined residual and applied stress-intensity contributions, producing interaction terms that preclude simple superposition of their energetic effects. Moreover, spatially varying eigenstrains\footnote{An eigenstrain represents the local strain a material would undergo in the absence of mechanical constraints.} introduce configurational sources that can compromise the path independence of classical fracture integrals \citep{Lei2000}.

Configurational mechanics provides a framework for quantifying these energetic contributions. Eshelby's material-force concept and the associated energy--momentum tensor describe the driving forces acting on defects, inclusions, and cracks in material space \citep{Eshelby1951,Eshelby1975}. Subsequent developments extended this framework to moving boundaries and phase-transition fronts \citep{Maugin1993,Gurtin2000}. Within this framework, a residual-stress field shields a crack when its contribution reduces the configurational driving force for a prescribed virtual extension, anti-shields it when the contribution increases that force, and is neutral when the contribution vanishes.

Variational fracture recasts crack evolution as energy minimization \citep{FrancfortMarigo1998}, while phase-field regularizations represent the
sharp crack by a diffuse crack variable and approximate the crack-surface energy through a length-scale-dependent functional
\citep{BourdinFrancfortMarigo2000,BourdinFrancfortMarigo2008}. Such formulations naturally accommodate crack nucleation, branching, coalescence, and complex propagation paths without explicit crack tracking \citep{MieheWelschingerHofacker2010,MieheHofackerWelschinger2010}.

Recent phase-field studies have reported residual-stress-induced toughening, retardation, acceleration, arrest, deflection, and bifurcation in brittle
fracture, fatigue, chemically strengthened glass, and layered ceramics \citep{Salvati2021,SalvatiMenegattiKumarPelegattiTognan2021,
SeilerKellerKashaevKlusemannKaestner2021,EgboiyiMatteyKonicaNikamGhoshSain2022,BeheraRahamanRoy2024}. Nevertheless, existing phase-field studies have not established a general configurational criterion that isolates the contribution of a prescribed self-equilibrated residual-stress field to the driving force for a selected diffuse crack extension.

\begin{figure}
    \centering
    \includegraphics[width=0.9\linewidth]{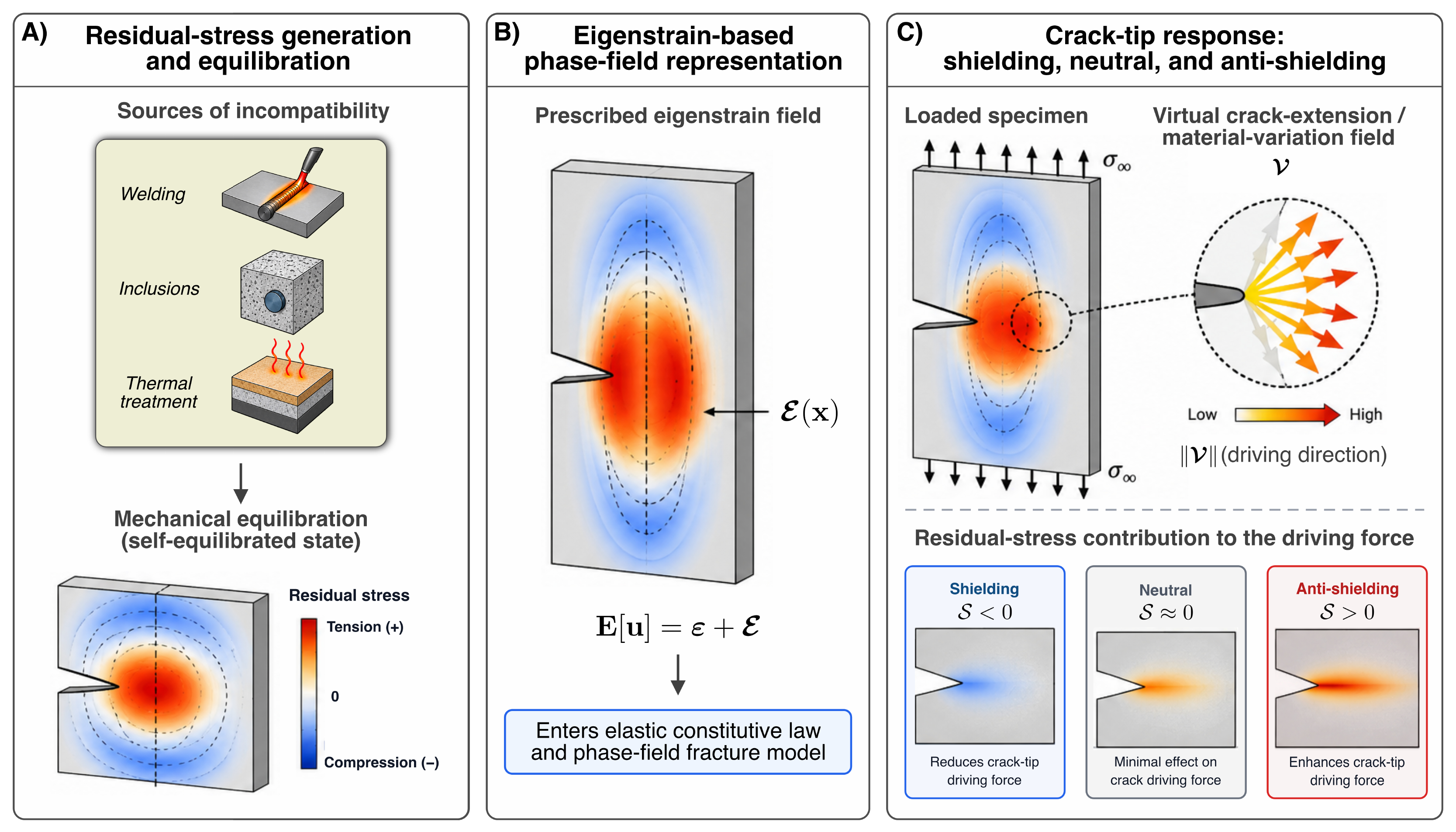}
    \caption{Conceptual overview of residual-stress effects on brittle fracture. A) Nonuniform processing mechanisms, including welding, inclusions, and thermal treatment, generate incompatible eigenstrains that produce a self-equilibrated residual-stress field after mechanical equilibration. B) The residual state is represented through a prescribed eigenstrain field \(\bm{\mathcal{E}}(\mathbf{x})\), which enters the elastic strain and phase-field fracture formulation. C) At a prescribed fracture state, a diffuse virtual crack extension is introduced without re-equilibration or further fracture evolution. A fixed-state comparison isolates the residual-stress interaction in the configurational driving force. The resulting shielding index \(\mathcal S\) classifies the selected extension mode as shielding (\(\mathcal S<0\)), approximately neutral (\(\mathcal S\approx0\)), or anti-shielding (\(\mathcal S>0\)).}
    \label{Fig1:Residual_Concept_figure}
\end{figure}

This paper develops such a \emph{criterion} by integrating variational phase-field fracture, diffuse virtual crack extension, and configurational mechanics. At a prescribed fracture state, a virtual crack extension is introduced \emph{without} re-equilibrating the transported fields or advancing the fracture state. A fixed-state comparison between the residually stressed evaluation and a residual-free counterpart isolates the residual-stress interaction while holding the displacement increment, phase field, and virtual-extension field unchanged. A normalized interaction measure defines a shielding index whose sign classifies the residual field as shielding, neutral, or anti-shielding for the selected extension mode. \textbf{Figure~\ref{Fig1:Residual_Concept_figure}} summarizes the framework.

The central physical insight is that shielding depends on the spatial interaction between the equilibrated residual state and the sensitivity to a prescribed virtual crack extension. Consequently, the magnitude and sign of residual stresses alone are insufficient; their spatial distribution relative to the selected extension mode also matters. To illustrate and evaluate this criterion, the computational examples examine compressive, tensile, shifted, and self-equilibrated residual-stress patterns that produce delayed propagation, crack arrest, acceleration, and deflection, in agreement with the proposed classification.

The remainder of the paper is organized as follows. Section~\ref{Sec:Residual_Phase_field_model} presents the eigenstrain-based phase-field model; Section~\ref{Sec:Residual_Configurational} derives the diffuse virtual crack-extension formulation, interaction functional, and shielding index; Section~\ref{Sec:Residual_Implementation} describes the numerical implementation; Section~\ref{Sec:Residual_Numerical_examples} presents the computational examples; and Section~\ref{Sec:Residual_Conclusions} summarizes the main findings, discusses the broader significance of the work, and outlines possible directions for future research.

%----------------------------;
%  Figure 1: Concept figure  ;
%----------------------------;
%*********************************************;
%                                             ;
%  NAME                                       ;
%    S2_Residual_Phase_field_model.tex        ;
%                                             ;
%*********************************************;
\section{PHASE-FIELD FRACTURE WITH RESIDUAL EIGENSTRAIN}
\label{Sec:Residual_Phase_field_model}

This section presents the first ingredient of the framework: a variational phase-field formulation for fracture in a body containing a prescribed eigenstrain. The representation of residual stress through a prescribed eigenstrain is rooted in the classical theory of eigenstrains \citep{Mura1987} and has been employed in fracture analyses of residually stressed components \citep{Salvati2021} and in recent phase-field formulations for residually stressed brittle solids \citep{SeilerKellerKashaevKlusemannKaestner2021,
EgboiyiMatteyKonicaNikamGhoshSain2022,BeheraRahamanRoy2024}.

The formulation follows the physical loading sequence and comprises two sequential stages:
%-------------------------;
%  Enumerate: Two stages  ;
%-------------------------;
\begin{enumerate}
    \item the \emph{residual-equilibrium problem}, which determines the
    equilibrated displacement field in the undamaged body and, from it, the
    equilibrated residual-stress field; and
    \item the \emph{incremental fracture problem}, which determines the
    displacement and crack phase field at each increment of external loading,
    subject to crack irreversibility.
\end{enumerate}

The prescribed eigenstrain remains \emph{fixed in material coordinates} during residual equilibration and throughout the subsequent external loading. It enters both stages through the elastic strain. The response in the both stages are assumed to be isothermal and quasistatic, with infinitesimal deformations; fracture evolution in the second stage is rate-independent.

The residual stress is not prescribed independently; instead, it arises through mechanical equilibration in the presence of the prescribed eigenstrain. During fracture evolution, the stress field therefore redistributes as the material stiffness degrades, while the eigenstrain remains fixed. This eigenstrain-based formulation provides the mechanical foundation for the configurational analysis developed below.

The remainder of this section presents the variational formulation of residual equilibrium and the regularized energy underlying the incremental fracture problem. The constrained incremental fracture problem and the history-field approximation used in the computations are specified in Appendix~\ref{Sec:APP_Residual_Phase_field}. Throughout this work, tensor operations are expressed in direct notation, with indicial notation used only to clarify contractions involving third-order tensors.

%==========================;
%  Subsection: Kinematics  ;
%==========================;
\subsection{Kinematics}
\label{Sec:Residual_Kinematics}

Let \(\Omega\subset\mathbb{R}^{d}\), with \(d\in\{2,3\}\), be a bounded reference domain with outward unit normal \(\widehat{\mathbf{n}}\). Its boundary is decomposed into relatively open displacement and traction portions, denoted by \(\Gamma_{u}\) and \(\Gamma_{t}\), respectively, such
that
%------------------------------------;
%  Equation: Boundary decomposition  ;
%------------------------------------;
\begin{equation}
    \partial\Omega
    = \overline{\Gamma}_{u} \cup \overline{\Gamma}_{t}
    \qquad
    \Gamma_{u}\cap\Gamma_{t} = \emptyset
    \label{Eqn:Residual_boundary_decomposition}
\end{equation}
All fields are referred to the reference domain \(\Omega\), and
\(\mathrm{grad}[\cdot]\) and \(\mathrm{div}[\cdot]\) denote the gradient and divergence with respect to the material coordinate \(\mathbf{x}\in\Omega\). 

Under the assumption of infinitesimal deformation, define the linearized strain
operator \(\mathbf{E}\) acting on a vector field
\(\mathbf{v}:\Omega\rightarrow\mathbb{R}^{d}\) by
%----------------------------------;
%  Equation: Infinitesimal strain  ;
%----------------------------------;
\begin{equation}
    \mathbf{E}[\mathbf{v}]
    = \operatorname{sym}\!
    \big[\mathrm{grad}[\mathbf{v}]\big]
    = \frac{1}{2}
    \left(
    \mathrm{grad}[\mathbf{v}]
    +
    \big(\mathrm{grad}[\mathbf{v}]\big)^{\mathrm{T}}
    \right)
    \label{Eqn:Residual_small_strain}
\end{equation}

The prescribed eigenstrain is a symmetric tensor field:
%-------------------------------;
%  Equation: Eigenstrain field  ;
%-------------------------------;
\begin{equation}
    \bm{\mathcal{E}}: \Omega \rightarrow \mathrm{Sym}(d)
    \label{Eqn:Residual_eigenstrain_field}
\end{equation}
where $\mathrm{Sym}(d)$ denotes the space of symmetric second-order tensors on $\mathbb{R}^{d}$. In general, $\bm{\mathcal{E}}$ need not be compatible with a global displacement field. Consequently, incompatibility of the eigenstrain, external kinematic constraints, or both may prevent its complete accommodation, leaving an elastic strain that generates residual stress.

%===========================================;
%  Subsection: Equilibrated residual state  ;
%===========================================;
\subsection{Equilibrated residual state}
\label{Sec:Residual_Equilibration}

The first stage determines the equilibrated mechanical state induced by the prescribed eigenstrain in the undamaged body, in the absence of prescribed tractions and body forces. Subject to the imposed displacement boundary conditions, the body deforms to accommodate the eigenstrain as far as compatibility and kinematic constraints permit. The portion that cannot be accommodated gives rise to an elastic strain and, consequently, a self-equilibrated residual-stress field. We denote the resulting displacement field by $\mathbf{u}_{\mathrm{res}}:\Omega\rightarrow\mathbb{R}^{d}$.

The residual elastic strain is then defined as 
%-------------------------------------;
%  Equation: Residual elastic strain  ;
%-------------------------------------;
\begin{equation}
    \bm{\varepsilon}_{\mathrm{res}}
    = \mathbf{E}[\mathbf{u}_{\mathrm{res}}] 
    - \bm{\mathcal{E}}
    \label{eq:residual_strain}
\end{equation}
At this stage, the body is undamaged and is assumed to be homogeneous, isotropic, and linearly elastic. The elasticity tensor is 
\begin{equation}
    \mathbb{C}
    := \lambda\,\mathbf{I}\otimes\mathbf{I}
    + 2\mu\,\mathbf{I}\boxtimes\mathbf{I}
    \label{Eqn:Residual_isotropic_elasticity_tensor}
\end{equation}
where \(\lambda\) and \(\mu\) are the Lamé parameters satisfying 
\begin{align*}
    \mu > 0 \qquad \lambda + \frac{2\mu}{d} > 0
\end{align*}
Under these conditions, \(\mathbb{C}\) is positive definite on \(\mathrm{Sym}(d)\). For completeness, the box product of two second-order tensors $\mathbf{A}$ and $\mathbf{B}$ is defined by \citep{Jog2015} 
%-------------------------;
%  Equation: Box product  ;
%-------------------------;
\begin{equation}
    (\mathbf{A}\boxtimes\mathbf{B})\mathbf{C}
    = \mathbf{A}\mathbf{C}\mathbf{B}^{\mathsf{T}}
    \qquad \forall\,\mathbf{C}
    \label{Eqn:Residual_box_product}
\end{equation}
where $\mathbf{C}$ is an arbitrary second-order tensor. 

At the residual state, the undamaged stored-energy density is
%----------------------------------------------;
%  Equation: Energy density at residual state  ;
%----------------------------------------------;
\begin{equation}
    \psi_{\mathrm{res}}(\bm{\varepsilon}_{\mathrm{res}})
    =
    \frac{1}{2}
    \bm{\varepsilon}_{\mathrm{res}}
    \bullet
    \mathbb{C}\bm{\varepsilon}_{\mathrm{res}}
    \label{Eqn:Residual_elastic_energy_density}
\end{equation}
The residual stress follows from 
%-----------------------------;
%  Equation: Residual stress  ;
%-----------------------------;
\begin{equation}
    \mathbf{T}_{\mathrm{res}} 
    = \frac{\partial \psi_{\mathrm{res}}(\bm{\varepsilon}_{\mathrm{res}})}{\partial \bm{\varepsilon}_{\mathrm{res}}}
    = \mathbb{C} \, \bm{\varepsilon}_{\mathrm{res}}
    = \mathbb{C} \, 
    \big(
        \mathbf{E}[\mathbf{u}_{\mathrm{res}}]
        - \bm{\mathcal{E}}
    \big)
    \label{eq:residual_stress}
\end{equation}
In the absence of body forces, equilibrium requires
%-------------------------;
%  Equation: Equilibrium  ;
%-------------------------;
\begin{equation}
    \label{eq:residual_equilibrium}
    \mathrm{div}[\mathbf{T}_{\mathrm{res}}]
    = \mathbf{0} \qquad \text{in }\Omega
\end{equation}
with the equation understood in the weak sense for non-smooth fields. Homogeneous displacement constraints, when present, are specified for each problem and may generate support reactions; tractions conjugate to unconstrained displacement components vanish. For a completely traction-free body, we have 
%------------------------------;
%  Equation: Traction-free BC  ;
%------------------------------;
\begin{align*}
    \mathbf{T}_{\mathrm{res}}\widehat{\mathbf{n}}=\mathbf{0} \quad \text{on} \, \partial\Omega
\end{align*}

The residual equilibrium admits an equivalent variational characterization. Let \(\mathcal{U}_{\mathrm{res}}\) denote the set of kinematically admissible displacement fields satisfying the prescribed homogeneous displacement constraints. The residual potential is
%--------------------------------;
%  Equation: Residual potential  ;
%--------------------------------;
\begin{equation}
    \Pi_{\mathrm{res}}
    \big[
    \mathbf{v};
    \bm{\mathcal{E}}
    \big]
    =
    \int_{\Omega}
    \psi_{\mathrm{res}}
    \left(
    \mathbf{E}[\mathbf{v}]
    - \bm{\mathcal{E}} \right)
    \,\mathrm{d}\Omega 
    \label{Eqn:Residual_equilibration_energy}
\end{equation}
\noindent\textit{Notation.} Here and throughout, the semicolon distinguishes the variable field from prescribed quantities that are held fixed in the corresponding variational problem. Thus, in \(\Pi_{\mathrm{res}}[\mathbf{v};\bm{\mathcal{E}}]\), the field \(\mathbf{v}\) is varied while the prescribed \(\bm{\mathcal{E}}\) is held fixed.

The residual displacement satisfies
%---------------------------------;
%  Equation: Variational problem  ;
%---------------------------------;
\begin{equation}
\mathbf{u}_{\mathrm{res}}
\in
\operatorname*{arg\,min}_{
\mathbf{v}\in\mathcal{U}_{\mathrm{res}}
} \; 
\Pi_{\mathrm{res}}
\big[
\mathbf{v};
\bm{\mathcal{E}}
\big]
\label{Eqn:Residual_equilibration_minimization}
\end{equation}
For a completely traction-free body, the displacement is determined only up to an infinitesimal rigid motion, while
\(\bm{\varepsilon}_{\mathrm{res}}\) and
\(\mathbf{T}_{\mathrm{res}}\) are unique. A rigid-motion normalization may be imposed when needed.

The resulting fields \(\mathbf{u}_{\mathrm{res}}\),
\(\bm{\varepsilon}_{\mathrm{res}}\), and
\(\mathbf{T}_{\mathrm{res}}\)
define the undamaged residual reference state for the subsequent fracture problem and are retained as reference fields during fracture evolution.

%===========================================;
%  Subsection: Regularized fracture energy  ;
%===========================================;
\subsection{Regularized fracture energy under external loading}
\label{Sec:Residual_Total_Energy}

We now consider the response of the body to external loading, starting from the equilibrated residual state induced by the prescribed eigenstrain. As loading progresses, the body undergoes additional deformation and may fracture. Crack initiation and evolution are described using a phase-field regularization.

The crack is represented by a scalar phase field
\(\phi:\Omega\rightarrow[0,1]\), where \(\phi=0\) denotes intact material and
\(\phi=1\) denotes the fully developed diffuse-crack state, subject to the
residual-stiffness regularization introduced below. A pre-existing crack may
be specified through an initial phase field \(\phi_0:\Omega\rightarrow[0,1]\).
Its preservation during subsequent loading is ensured by the phase-field
irreversibility condition introduced below. In particular, when the crack is
enforced through an essential phase-field condition, we prescribe
\(\phi=1\) on a set \(\Gamma_0\subset\overline{\Omega}\) and maintain this
condition throughout the loading history; consequently,
\(\phi_0=1\) on \(\Gamma_0\). The set \(\Gamma_0\) may represent either an
internal crack or an edge crack intersecting the external boundary. If no
pre-existing crack is imposed through such a condition, we set
\(\Gamma_0=\emptyset\). Alternatively, a geometric notch may be incorporated
explicitly into the domain, with its faces forming part of
\(\partial\Omega\).

Let \(\mathbf u\) denote the total displacement field during the coupled
loading and fracture process. We define the displacement increment relative
to the equilibrated residual state by
\begin{equation}
    \widetilde{\mathbf u}
    := \mathbf u-\mathbf u_{\mathrm{res}} 
    \label{Eqn:Residual_total_displacement_decomposition}
\end{equation}
This decomposition is purely kinematic and does not imply a superposition of
independently equilibrated residual and externally induced responses. Under
the infinitesimal-strain assumption, the elastic strain during loading is
\begin{equation}
    \bm{\varepsilon}
    :=
    \mathbf E[\mathbf u]-\bm{\mathcal E}
    = \mathbf E[\mathbf u_{\mathrm{res}}]
    +\mathbf E[\widetilde{\mathbf u}]
    -\bm{\mathcal E}
    = \bm{\varepsilon}_{\mathrm{res}}
    +\mathbf E[\widetilde{\mathbf u}] 
    \label{eq:elastic_strain_during_loading}
\end{equation}

Following the variational theory of brittle fracture and its elliptic
regularization
\citep{Griffith1921,FrancfortMarigo1998,AmbrosioTortorelli1990,
BourdinFrancfortMarigo2000,BourdinFrancfortMarigo2008},
we write the regularized total potential energy as
\begin{equation}
    \Pi[\mathbf u,\phi;\bm{\mathcal E}]
    =
    \Pi_{\mathrm{int}}[\mathbf u,\phi;\bm{\mathcal E}]
    -
    \Pi_{\mathrm{ext}}[\mathbf u]
    \label{Eqn:Residual_total_potential_energy}
\end{equation}
where $\Pi_{\mathrm{int}}$ and $\Pi_{\mathrm{ext}}$ denote the internal energy and external work functionals, respectively. Neglecting body forces and assuming displacement-independent tractions, the external work functional at a prescribed value of the loading parameter is
%--------------------------------------;
%  Equation: External work functional  ;
%--------------------------------------;
\begin{equation}
    \Pi_{\mathrm{ext}}[\mathbf u]
    =
    \int_{\Gamma_t}
        \overline{\mathbf{t}}\bullet\mathbf u
    \,\mathrm{d}\Gamma
    \label{Eqn:Residual_external_work}
\end{equation}
where \(\overline{\mathbf{t}}\) denotes the traction prescribed on \(\Gamma_t\).

The total internal energy can be written in terms of regularized internal-energy density: 
%-------------------------------------;
%  Equation: Internal energy density  ;
%-------------------------------------;
\begin{align}
    \Pi_{\mathrm{int}}[\mathbf u,\phi;\bm{\mathcal E}] 
    = \int_{\Omega} \Psi_{\ell}[\mathbf u,\phi;\bm{\mathcal E}] 
    \, \mathrm{d} \Omega 
\end{align}

\textit{Notation.}
In \(\Psi_\ell[\mathbf{u},\phi;\bm{\mathcal E}]\), the square brackets list the fields that determine the energy-density field,
and the semicolon separates the variable fields \(\mathbf{u}\) and \(\phi\) from the prescribed field \(\bm{\mathcal E}\). The argument \(\mathbf{x}\) denotes the material point at which the density is evaluated; accordingly, all fields and their spatial derivatives on the right-hand side are understood to be evaluated at \(\mathbf{x}\). The subscript \(\ell\) indicates dependence on the phase-field regularization length. When the underlying fields are clear from context, we use the abbreviated notation
\begin{equation}
    \Psi_\ell(\mathbf{x})
    := \Psi_\ell[\mathbf{u},\phi;\bm{\mathcal E}]
\end{equation}

\vspace{0.1in}

The regularized internal-energy density associated with the phase-field model is decomposed into elastic and fracture contributions:
%------------------------------------------------------;
%  Equation: Decomposition of internal energy density  ;
%------------------------------------------------------;
\begin{align}
    \Psi_{\ell}[\mathbf u,\phi;\bm{\mathcal E}] 
    = \Psi^{\mathrm{el}}[\mathbf u,\phi;\bm{\mathcal E}] 
    + \Psi^{\mathrm{frac}}_{\ell}[\phi]
\end{align}
Consequently, the total energy is decomposed as follows: 
%----------------------------------------------;
%  Equation: Decomposition of internal energy  ;
%----------------------------------------------;
\begin{align}
    \Pi_{\mathrm{int}}[\mathbf u,\phi;\bm{\mathcal E}] 
    = \Pi^{\mathrm{el}}[\mathbf u,\phi;\bm{\mathcal E}] 
    + \Pi^{\mathrm{frac}}_{\ell}[\phi]
\end{align}
with the understanding that 
\begin{subequations}
    \begin{align}
         &\Pi^{\mathrm{el}}[\mathbf u,\phi;\bm{\mathcal E}] 
         = \int_{\Omega} \Psi^{\mathrm{el}}[\mathbf u,\phi;\bm{\mathcal E}] 
         \, \mathrm{d} \Omega \\
         &\Pi^{\mathrm{frac}}_{\ell}[\phi] 
         = \int_{\Omega} \Psi^{\mathrm{frac}}_{\ell}[\phi] 
         \, \mathrm{d} \Omega
    \end{align}
\end{subequations}

The elastic contribution takes the following form:
%----------------------------------;
%  Equation: Elastic contribution  ;
%----------------------------------;
\begin{equation}
    \Psi^{\mathrm{el}}[\mathbf u,\phi;\bm{\mathcal E}]
    \equiv \psi\left(\mathbf E[\mathbf u]-\bm{\mathcal E},\phi\right)
    := g(\phi) \psi^{+}(\boldsymbol{\varepsilon}) + \psi^{-}(\boldsymbol{\varepsilon})
    \quad \mathrm{with} \quad 
    \boldsymbol{\varepsilon} = \mathbf{E}[\mathbf{u}] 
    - \boldsymbol{\mathcal{E}}
    \label{Eqn:Residual_internal_energy}
\end{equation}
where \(g(\phi)\) is the degradation function, and \(\psi^{+}\) and \(\psi^{-}\) denote the active (tensile) and passive (compressive) elastic energy contributions, respectively \citep{MieheHofackerWelschinger2010,MieheWelschingerHofacker2010,AmbatiGerasimovDeLorenzis2015}. Their specific forms and the degradation function are provided in Appendix~\ref{Sec:APP_Residual_Phase_field}.

The regularized fracture-energy density is defined as 
%----------------------------------------;
%  Equation: Regularized energy density  ;
%----------------------------------------;
\begin{equation}
    \Psi_\ell^{\mathrm{frac}}[\phi]
    \equiv G_c \, \gamma(\phi,\mathbf{g})  
    := \frac{G_c}{2\ell}\phi^2
    + \frac{G_c\ell}{2}\mathbf{g}
    \bullet \mathbf{g}
    \qquad \text{with} \qquad 
    \mathbf{g} = \mathrm{grad}[\phi]
    \label{Eqn:Residual_fracture_energy_density_for_configurational}
\end{equation}
where \(G_c\) is the critical energy release rate, representing the energy required per unit of newly created crack area, and \(\gamma\) is the regularized crack-surface density. The product \(G_c\gamma\) therefore gives the regularized fracture energy per unit volume.

Throughout this derivation, the toughness \(G_c\) and regularization length \(\ell\) are spatially uniform.

%*********************************************;
%                                             ;
%  NAME                                       ;
%    S3_Residual_Configurational.tex          ;
%                                             ;
%*********************************************;
\section{CONFIGURATIONAL DRIVING FORCE AND SHIELDING INDEX}
\label{Sec:Residual_Configurational}

The phase-field problem formulated in Section~\ref{Sec:Residual_Phase_field_model} determines the displacement, phase field, and stress at each loading step. Its solution identifies where and when fracture occurs, but it does not isolate whether the prescribed residual state promotes or opposes a particular increment of crack advance. That distinction requires the energetic sensitivity of the computed state to a prescribed virtual extension of the existing crack \citep{Hellen1975}.

We evaluate this sensitivity through an \emph{inner variation} induced by a one-parameter family of material diffeomorphisms. At a fixed loading parameter, the perturbation is localized near the selected diffuse crack front and vanishes near the external boundary \citep{GiaquintaHildebrandt1996}. The displacement and phase fields are transported by inverse composition, preserving their values at corresponding material points. In contrast, the prescribed eigenstrain remains fixed as a function of reference position rather than being transported with the fields. This construction represents a diffuse virtual crack extension relative to the prescribed eigenstrain distribution.

Following the classical virtual-crack-extension approach \citep{Parks1974,Hellen1975,DeLorenzi1982}, the configurational driving force is evaluated from the previously computed fracture state without additional loading, irreversible crack evolution, or re-equilibration of the transported fields. For a specified and normalized virtual-extension field, the force is defined as the negative inner derivative of the regularized total potential. It is conjugate to the material-perturbation parameter rather than to the physical displacement of a material particle \citep{Gurtin2000}.

The influence of residual stress is isolated through a fixed-state comparison between the following two evaluations:
\begin{subequations}
\begin{align}
    \text{Residually stressed evaluation}
    &\qquad
    \bigl(
        \mathbf{u},
        \phi;
        \bm{\mathcal E}
    \bigr)
    \qquad
    \mathbf{u}
    =
    \mathbf{u}_{\mathrm{res}}
    +
    \widetilde{\mathbf{u}}
    \\
    \text{Residual-free evaluation}
    &\qquad
    \bigl(
        \widetilde{\mathbf{u}},
        \phi;
        \mathbf{0}
    \bigr)
\end{align}
\label{Eqn:Residual_fixed_state_comparison}
\end{subequations}
Both evaluations use the same displacement increment \(\widetilde{\mathbf{u}}\), phase field \(\phi\), and normalized virtual-extension field. Only the residual displacement and prescribed eigenstrain are removed in the residual-free evaluation. This comparison does not require a second equilibrium solution; rather, it is evaluated directly using the displacement increment and phase field obtained at the computed fracture state.

\begin{figure}
    \centering
    \includegraphics[width=0.9\linewidth]{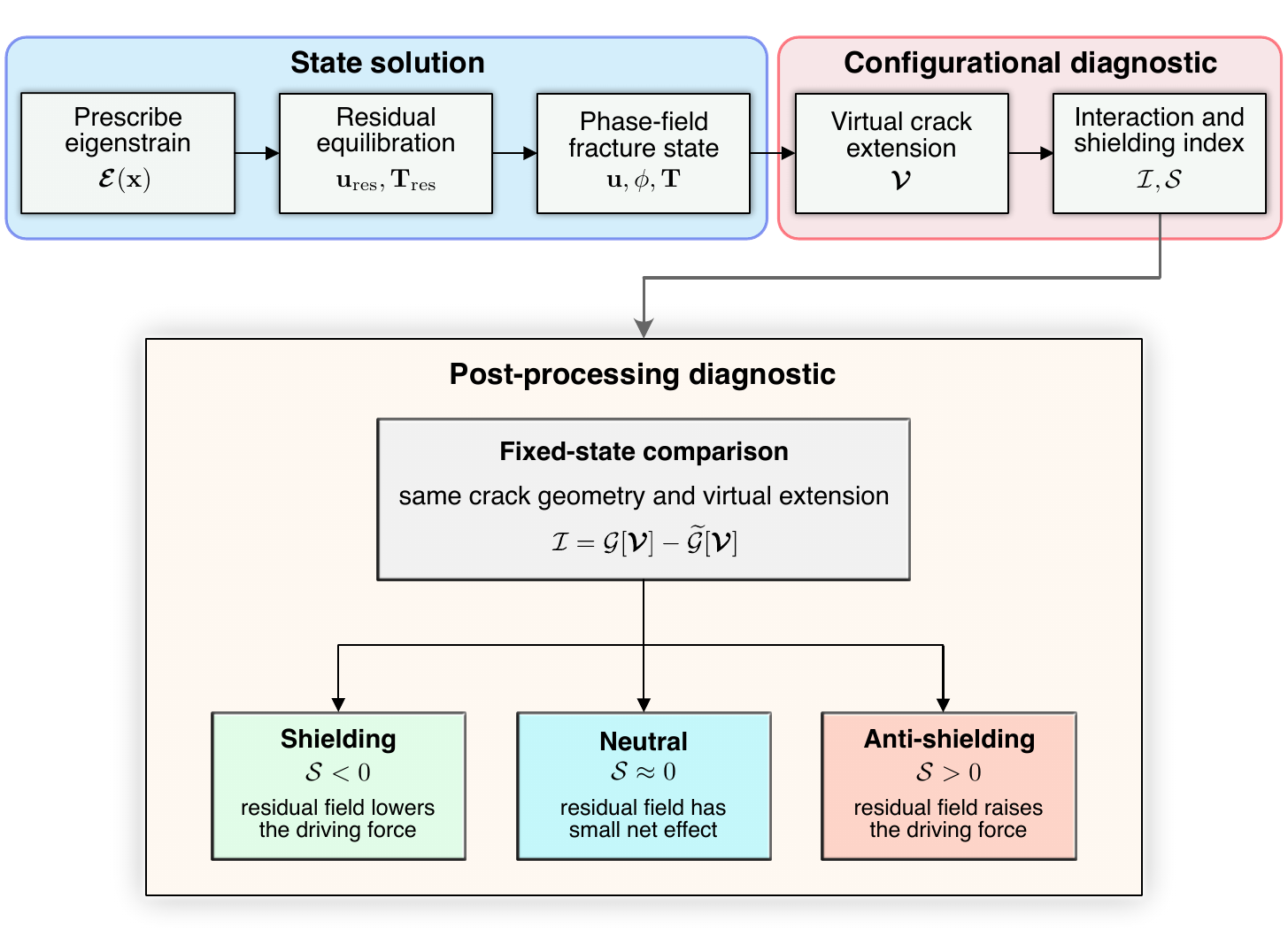}
    \caption{Workflow for evaluating the configurational effect of residual stress on crack advance. The prescribed eigenstrain is first mechanically equilibrated to obtain the residual state, which is then carried into the phase-field fracture problem. At a given fracture state, a prescribed virtual crack extension is used to evaluate the configurational driving force. A fixed-state comparison with the corresponding residual-free evaluation, holding the displacement increment, phase field, and virtual extension unchanged, isolates the residual-stress interaction. A normalized measure of this interaction, termed the \emph{shielding index} \(\mathcal S\), classifies the residual field as shielding (\(\mathcal S<0\)), neutral (\(\mathcal S\approx0\)), or anti-shielding (\(\mathcal S>0\)) for the selected virtual crack extension.}
    \label{Fig2:Residual_Workflow}
\end{figure}

Following the energetic interpretation of configurational forces \citep{Eshelby1975,Gurtin2000}, the residual interaction is defined as the
configurational force for the residually stressed evaluation minus that for the residual-free evaluation. A \emph{negative} residual interaction indicates \emph{shielding}, a \emph{positive} value indicates \emph{anti-shielding}, and a \emph{zero} value indicates \emph{neutrality} with respect to the selected virtual crack extension. A normalized form of this interaction defines the shielding index introduced later in this section. The sequence of residual equilibration, fracture-state computation, and configurational comparison is summarized in \textbf{Fig.~\ref{Fig2:Residual_Workflow}}.

The analysis proceeds in three steps. We first define the admissible material variation and associated field-transport rules. We then derive the configurational force and, finally, compare the residually stressed and residual-free evaluations to obtain the residual interaction and shielding index.

%----------------------;
%  Figure 2: Workflow  ;
%----------------------;

%=========================================================;
%  Subsection: Material variation of the diffusive crack  ;
%=========================================================;
\subsection{Material variation of the diffuse crack}
\label{Sec:Residual_Material_Variation}

We now formalize the virtual crack-extension construction introduced above. Throughout the derivation, untilded quantities refer to the current residually stressed state, whereas a superposed tilde denotes the corresponding residual-stress-free comparison state. The derivation is presented for the former; the latter follows by setting \(\bm{\mathcal E}=\mathbf 0\) and replacing \(\mathbf u\) with \(\widetilde{\mathbf u}\), while retaining the same phase field and virtual-extension field.

Let \(\Omega_{\mathrm{cz}}\subset\Omega\) denote an open neighborhood of the active diffuse crack-extension zone, with \(\overline{\Omega}_{\mathrm{cz}}\subset\Omega\). The virtual crack extension is generated by
%-------------------------------------------;
%  Equation: Virtual crack-extension field  ;
%-------------------------------------------;
\begin{equation}
    \boldsymbol{\mathcal V}
    \in
    \left[
        C_c^1(\Omega_{\mathrm{cz}})
    \right]^d
    \label{Eqn:Residual_virtual_extension_space}
\end{equation}
which induces the material perturbation
%------------------------------;
%  Equation: Material mapping  ;
%------------------------------;
\begin{equation}
    \boldsymbol{\chi}_a(\mathbf x)
    =
    \mathbf x
    +
    a\boldsymbol{\mathcal V}(\mathbf x)
    \label{Eqn:S3A_material_map}
\end{equation}
Here, \(a\) is the virtual-extension parameter with units of length, and \(\boldsymbol{\mathcal V}\) is dimensionless. The compact support of \(\boldsymbol{\mathcal V}\) leaves the external boundary unchanged. 

The displacement and phase fields are transported by inverse composition:
%--------------------------------;
%  Equation: Transported fields  ;
%--------------------------------;
\begin{equation}
    \mathbf u_a
    =
    \mathbf u\circ\boldsymbol{\chi}_a^{-1}
    \qquad
    \phi_a
    =
    \phi\circ\boldsymbol{\chi}_a^{-1}
    \label{Eqn:Residual_transported_fields}
\end{equation}
Their pullback derivatives, including those of their spatial gradients, are given in Appendix~\ref{Sec:Residual_Inner_variation}.

Unlike the transported fields, the prescribed eigenstrain remains fixed as a function of reference position, which is a modeling choice. Consequently, its representation on the original domain after pullback is
%----------------------------------;
%  Equation: Eigenstrain pullback  ;
%----------------------------------;
\begin{equation}
    \widehat{\bm{\mathcal E}}_a
    =
    \bm{\mathcal E}
    \circ
    \boldsymbol{\chi}_a
    \label{Eqn:Residual_eigenstrain_pullback}
\end{equation}
which gives
%-----------------------------------;
%  Equation: Eigenstrain variation  ;
%-----------------------------------;
\begin{equation}
    \delta_{\boldsymbol{\mathcal V}}^{\mathrm P}
    \bm{\mathcal E}
    =
    \mathrm{grad}[\bm{\mathcal E}]
    \boldsymbol{\mathcal V}
    \label{Eqn:Residual_material_variation_eigenstrain}
\end{equation}
Here, the contraction is understood componentwise:
\(
(\mathrm{grad}[\bm{\mathcal E}]
\boldsymbol{\mathcal V})_{ij}
=
\mathcal E_{ij,k}\mathcal V_k
\).

The elastic strain on the perturbed domain is
%----------------------------;
%  Equation: Elastic strain  ;
%----------------------------;
\begin{equation}
    \bm{\varepsilon}_a
    =
    \operatorname{sym}
    \big[
        \mathrm{grad}_a[\mathbf u_a]
    \big]
    -
    \bm{\mathcal E}
    \label{Eqn:Residual_perturbed_elastic_strain}
\end{equation}
Using the displacement transport relation, its pullback to \(\Omega\) becomes
%--------------------------------;
%  Equation: Pulled-back strain  ;
%--------------------------------;
\begin{equation}
    \widehat{\bm{\varepsilon}}_a
    =
    \operatorname{sym}
    \left[
        \mathrm{grad}[\mathbf u]
        \mathbf G_a^{-1}
    \right]
    -
    \bm{\mathcal E}
    \circ
    \boldsymbol{\chi}_a
    \label{Eqn:Residual_pulled_back_strain}
\end{equation}
where \(\mathbf G_a=\mathrm{grad}[\boldsymbol{\chi}_a]\). The pullback derivative of the elastic strain is 
%--------------------------------------;
%  Equation: Elastic-strain variation  ;
%--------------------------------------;
\begin{equation}
    \boxed{
    \delta_{\boldsymbol{\mathcal V}}^{\mathrm P}
    \bm{\varepsilon}
    =
    -
    \operatorname{sym}
    \left[
        \mathrm{grad}[\mathbf u]
        \mathbf L
    \right]
    -
    \mathrm{grad}[\bm{\mathcal E}]
    \boldsymbol{\mathcal V}
    }
    \label{Eqn:Residual_material_variation_elastic_strain}
\end{equation}
with \(\mathbf L=\mathrm{grad}[\boldsymbol{\mathcal V}]\). This expression separates the contribution from the transported displacement gradient from that arising from the spatial variation of the prescribed eigenstrain.

%==========================================;
%  Subsection: Configurational derivative  ;
%==========================================;
\subsection{Configurational derivative of the regularized internal energy}
\label{Sec:Residual_Material_Derivative_Energy}

We begin by expressing the regularized internal-energy density on the original domain \(\Omega\) through composition pullback (see Appendix \ref{Sec:Residual_Inner_variation}):
%------------------------------------------------;
%  Equation: Energy-density pullback definition  ;
%------------------------------------------------;
\begin{equation}
    \widehat{\Psi}_{\ell,a}(\mathbf{x})
    :=
    \bigl(
        \Psi_{\ell,a}
        \circ
        \boldsymbol{\chi}_a
    \bigr)(\mathbf{x})
    =
    \Psi_{\ell,a}(\mathbf{x}_a)
    \label{Eqn:Residual_energy_density_pullback_definition}
\end{equation}
Using the transport relations and the invariance of the pulled-back phase field, \(\widehat{\phi}_a=\phi\), the energy density becomes
%----------------------------------------;
%  Equation: Pulled-back energy density  ;
%----------------------------------------;
\begin{equation}
    \widehat{\Psi}_{\ell,a}(\mathbf{x})
    =
    \psi\left(
        \widehat{\bm{\varepsilon}}_a,
        \phi
    \right)
    + \widehat{\Psi}_{\ell,a}^{\mathrm{frac}}(\mathbf{x})
    \label{Eqn:Residual_pulled_back_energy_density}
\end{equation}
where the pulled-back fracture-energy density is
%----------------------------------------;
%  Equation: Pulled-back energy density  ;
%----------------------------------------;
\begin{equation}
    \widehat{\Psi}_{\ell,a}^{\mathrm{frac}}(\mathbf{x}) 
    = \frac{G_c}{2\ell}\phi^2
    +
    \frac{G_c\ell}{2}
    \widehat{\mathbf{g}}_a
    \bullet
    \widehat{\mathbf{g}}_a
    \label{Eqn:Residual_pulled_back_fracture_energy_density}
\end{equation}
The prescribed eigenstrain enters \(\widehat{\bm{\varepsilon}}_a\) through \(\bm{\mathcal E}\circ\boldsymbol{\chi}_a\), since it is held fixed as a function of reference position rather than transported by inverse composition.

The internal energy under the material perturbation is
%-----------------------------------------;
%  Equation: Pulled-back internal energy  ;
%-----------------------------------------;
\begin{equation}
    \Pi_{\mathrm{int},a}
    =
    \int_{\Omega_a}
        \Psi_{\ell,a}
    \,\mathrm d\Omega_a
    =
    \int_{\Omega}
        \widehat{\Psi}_{\ell,a}
        J_a
    \,\mathrm d\Omega
    \label{Eqn:Residual_pulled_back_internal_energy}
\end{equation}
Applying the inner-variation formula established in Appendix~\ref{Sec:Residual_Inner_variation} and rearranging the terms to expose the Euler--Lagrange contributions yields
%---------------------------------------------;
%  Equation: Material derivative, first form  ;
%---------------------------------------------;
\begin{align}
    D_{\boldsymbol{\mathcal V}}\Pi_{\mathrm{int}}
    := \left.
        \frac{\mathrm d\Pi_{\mathrm{int},a}}
        {\mathrm da}
    \right|_{a=0}
    &=
    \int_{\Omega}
        \Psi_\ell\,
        \mathrm{div}[\boldsymbol{\mathcal V}]
    \,\mathrm d\Omega
    \notag \\
    &\quad+
    \int_{\Omega}
        \boldsymbol{\mathcal V}\bullet
        \mathrm{grad}[\mathbf u]^{\mathsf T}
        \left(
            \frac{\partial\Psi_\ell}{\partial\mathbf u}
            -
            \mathrm{div}\!
            \left[
                \frac{\partial\Psi_\ell}
                {\partial\bm{\varepsilon}}
            \right]
        \right)
    \,\mathrm d\Omega
    \notag \\
    &\quad+
    \int_{\Omega}
        \big(
            \boldsymbol{\mathcal V} \bullet 
             \mathrm{grad}[\phi]
        \big)
        \left(
            \frac{\partial\Psi_\ell}{\partial\phi}
            -
            \mathrm{div}\!
            \left[
                \frac{\partial\Psi_\ell}
                {\partial\mathbf g}
            \right]
        \right)
    \,\mathrm d\Omega
    \notag \\
    &\quad+
    \int_{\Omega}
        \boldsymbol{\mathcal V}\bullet
        \mathrm{div}\!
        \left[
            \mathrm{grad}[\mathbf u]^{\mathsf T}
            \frac{\partial\Psi_\ell}
            {\partial\bm{\varepsilon}}
        \right]
    \,\mathrm d\Omega
    \notag \\
    &\quad+
    \int_{\Omega}
        \boldsymbol{\mathcal V}\bullet
        \mathrm{div}\!
        \left[
            \mathbf{g} \otimes \frac{\partial\Psi_\ell}{\partial\mathbf g}
        \right]
    \,\mathrm d\Omega
    \notag \\
    &\quad+
    \int_{\Omega}
        \boldsymbol{\mathcal V}\bullet
        \left(
            \frac{\partial\Psi_\ell}{\partial\mathbf x}
            -
            \mathrm{grad}[\bm{\mathcal E}]
            \frac{\partial\Psi_\ell}
            {\partial\bm{\varepsilon}}
        \right)
    \,\mathrm d\Omega
    \label{Eqn:Residual_material_derivative_first_form}
\end{align}
In deriving the preceding relation, we used Green's identity, the compact support of $\boldsymbol{\mathcal{V}}$, and the symmetry of \(\partial\Psi_\ell/\partial\bm{\varepsilon}\). The term \(\partial\Psi_\ell/\partial\mathbf x\) represents explicit spatial dependence of the energy density, with the displacement, phase field, their gradients, and prescribed eigenstrain held fixed. For the homogeneous constitutive properties and spatially uniform fracture parameters adopted in this work,
\begin{equation}
    \frac{\partial\Psi_\ell}{\partial\mathbf x}
    =
    \mathbf 0
    \label{Eqn:Residual_explicit_spatial_derivative}
\end{equation}
The spatial variation of the prescribed eigenstrain is accounted for separately through the configurational source term.

The Euler--Lagrange equations associated with stationarity of the internal energy are
%----------------------------------;
%  Equation: Euler-Lagrange equations ;
%----------------------------------;
\begin{subequations}
\label{Eqn:Residual_configurational_EL}
\begin{align}
    \frac{\partial\Psi_\ell}{\partial\mathbf u}
    -
    \mathrm{div}\!
    \left[
        \frac{\partial\Psi_\ell}
        {\partial\bm{\varepsilon}}
    \right]
    &=
    \mathbf 0
    \label{Eqn:Residual_configurational_EL_u}
    \\
    \frac{\partial\Psi_\ell}{\partial\phi}
    -
    \mathrm{div}\!
    \left[
        \frac{\partial\Psi_\ell}
        {\partial\mathbf g}
    \right]
    &=
    0
    \label{Eqn:Residual_configurational_EL_phi}
\end{align}
\end{subequations}
When both Euler--Lagrange equations hold, the corresponding residual terms in Eq.~\eqref{Eqn:Residual_material_derivative_first_form} vanish. The configurational derivative then reduces to
%----------------------------------------------;
%  Equation: Material derivative, second form  ;
%----------------------------------------------;
\begin{align}
    D_{\boldsymbol{\mathcal V}}\Pi_{\mathrm{int}}
    &=
    \int_{\Omega}
        \Psi_\ell\,
        \mathrm{div}[\boldsymbol{\mathcal V}]
    \,\mathrm d\Omega
    \\
    &\quad+
    \int_{\Omega}
        \boldsymbol{\mathcal V}\bullet
        \mathrm{div}\!
        \left[
            \mathrm{grad}[\mathbf u]^{\mathsf T}
            \frac{\partial\Psi_\ell}
            {\partial\bm{\varepsilon}}
        \right]
    \,\mathrm d\Omega
    \\
    &\quad+
    \int_{\Omega}
        \boldsymbol{\mathcal V}\bullet
        \mathrm{div}\!
        \left[
            \mathbf g \otimes \frac{\partial\Psi_\ell}
            {\partial\mathbf g}
        \right]
    \,\mathrm d\Omega
    \\
    &\quad+
    \int_{\Omega}
        \boldsymbol{\mathcal V}\bullet
        \left(
            \frac{\partial\Psi_\ell}{\partial\mathbf x}
            -
            \mathrm{grad}[\bm{\mathcal E}]
            \frac{\partial\Psi_\ell}
            {\partial\bm{\varepsilon}}
        \right)
    \,\mathrm d\Omega
    \label{Eqn:Residual_material_derivative_second_form}
\end{align}
For irreversible fracture, the phase-field Euler--Lagrange equation is replaced by the corresponding variational inequality wherever the irreversibility constraint is active. The general inner-variation expression remains applicable without imposing phase-field stationarity.

The additive decomposition of the internal energy into elastic and fracture contributions gives
%--------------------------------------------;
%  Equation: Inner derivative decomposition  ;
%--------------------------------------------;
\begin{equation}
    D_{\boldsymbol{\mathcal V}}
    \Pi_{\mathrm{int}}
    =
    D_{\boldsymbol{\mathcal V}}
    \Pi^{\mathrm{el}}
    +
    D_{\boldsymbol{\mathcal V}}
    \Pi^{\mathrm{frac}}_{\ell}
    \label{Eqn:Residual_material_derivative_linearity}
\end{equation}
Since the fracture contribution has already been derived in Appendix~\ref{Subsubsec:APP_Inner_fracture_energy}, we focus here on the elastic contribution.

The stress energetically conjugate to the elastic strain is
%------------------------------------;
%  Equation: Degraded Cauchy stress  ;
%------------------------------------;
\begin{equation}
    \mathbf T
    :=
    \frac{\partial\psi(\bm{\varepsilon},\phi)}
    {\partial\bm{\varepsilon}}
    \label{Eqn:Residual_current_stress_configurational}
\end{equation}
which is the degraded Cauchy stress of the phase-field model. Since the pulled-back phase field is invariant under the prescribed transport, the pulled-back derivative of the elastic-energy density is
%----------------------------------------;
%  Equation: Elastic-density derivative  ;
%----------------------------------------;
\begin{equation}
    \delta_{\boldsymbol{\mathcal V}}^{\mathrm P}
    \psi
    =
    \mathbf T
    \bullet
    \delta_{\boldsymbol{\mathcal V}}^{\mathrm P}
    \bm{\varepsilon}
    \label{Eqn:Residual_elastic_density_derivative}
\end{equation}
Using the elastic-strain variation from Eq.~\eqref{Eqn:Residual_material_variation_elastic_strain} gives
%---------------------------------------;
%  Equation: Elastic-density variation  ;
%---------------------------------------;
\begin{equation}
    \delta_{\boldsymbol{\mathcal V}}^{\mathrm P}
    \psi
    =
    -
    \mathbf T
    \bullet
    \operatorname{sym}
    \left[
        \mathrm{grad}[\mathbf u]\mathbf L
    \right]
    -
    \mathbf T
    \bullet
    \left(
        \mathrm{grad}[\bm{\mathcal E}]
        \boldsymbol{\mathcal V}
    \right)
    \label{Eqn:Residual_elastic_density_variation}
\end{equation}
where \(\mathbf L=\mathrm{grad}[\boldsymbol{\mathcal V}]\). Combining this result with the Jacobian contribution and using the symmetry of \(\mathbf T\), the elastic inner variation becomes
%-------------------------------------;
%  Equation: Elastic inner variation  ;
%-------------------------------------;
\begin{equation}
\begin{aligned}
    D_{\boldsymbol{\mathcal V}}
    \Pi^{\mathrm{el}}
    =
    \int_\Omega
    \Big[
        \big(
            \psi\mathbf I
            -
            \mathrm{grad}[\mathbf u]^{\mathsf T}
            \mathbf T
        \big)
        \bullet\mathbf L
        -
        \mathbf T\bullet
        \left(
            \mathrm{grad}[\bm{\mathcal E}]
            \boldsymbol{\mathcal V}
        \right)
    \Big]
    \,\mathrm d\Omega
\end{aligned}
\label{Eqn:Residual_elastic_inner_variation}
\end{equation}
This expression identifies the elastic contribution to the energy--momentum tensor:
%--------------------------------------------;
%  Equation: Elastic energy-momentum tensor  ;
%--------------------------------------------;
\begin{equation}
    \mathbf P^{\mathrm{el}}
    :=
    \Psi_\ell^{\mathrm{el}}\mathbf I
    -
    \mathrm{grad}[\mathbf u]^{\mathsf T}
    \mathbf T
    \label{Eqn:Residual_elastic_Eshelby_tensor}
\end{equation}
The configurational source associated with the prescribed eigenstrain gradient and any explicit spatial dependence of the total internal-energy density is defined by
%----------------------------------------;
%  Equation: Configurational source      ;
%----------------------------------------;
\begin{equation}
    \boxed{
    f_k
    := T_{ij}
    \frac{\partial\mathcal E_{ij}}
    {\partial x_k}
    -\frac{\partial (\Psi_\ell)}{\partial x_k}
    }
    \label{Eqn:Residual_configurational_source}
\end{equation}
Here, the partial derivative with respect to \(x_k\) denotes explicit spatial dependence with the field arguments and prescribed eigenstrain held fixed. Indicial notation specifies the contraction involving the third-order tensor \(\mathrm{grad}[\bm{\mathcal E}]\). For the homogeneous constitutive properties and spatially uniform fracture parameters adopted in this work, the explicit spatial derivative vanishes, leaving only the eigenstrain-gradient contribution.

The total regularized energy--momentum tensor combines the elastic contribution with the fracture-energy contribution derived in Appendix~\ref{Subsubsec:APP_Inner_fracture_energy}:
%------------------------------------------------;
%  Equation: Regularized energy-momentum tensor  ;
%------------------------------------------------;
\begin{equation}
    \boxed{
    \begin{aligned}
        \mathbf P
        &:=
        \mathbf P^{\mathrm{el}}
        +
        \mathbf P_\ell^{\mathrm{frac}}
        \\
        &=
        \Psi_\ell\mathbf I
        -
        \mathrm{grad}[\mathbf u]^{\mathsf T}
        \mathbf T
        -
        G_c\ell\,
        \mathrm{grad}[\phi]
        \otimes
        \mathrm{grad}[\phi]
    \end{aligned}
    }
    \label{Eqn:Residual_diffuse_Eshelby_tensor}
\end{equation}
This tensor is the small-strain phase-field counterpart of the classical energy--momentum tensor \citep{Eshelby1975,Gurtin2000,GurtinFriedAnand2010}.

Combining the elastic and fracture contributions, the inner variation of the regularized internal energy becomes
%---------------------------------------------;
%  Equation: Material derivative, final form  ;
%---------------------------------------------;
\begin{equation}
    D_{\boldsymbol{\mathcal V}}
    \Pi_{\mathrm{int}}
    =
    \int_\Omega
    \left(
        \mathbf P\bullet
        \mathrm{grad}[\boldsymbol{\mathcal V}]
        -
        \mathbf f\bullet
        \boldsymbol{\mathcal V}
    \right)
    \,\mathrm d\Omega
    \label{Eqn:Residual_material_derivative_internal_energy}
\end{equation}
Because the material perturbation has compact support in the interior of \(\Omega\), the external-work functional remains unchanged under the prescribed boundary loading. Consequently,
%-----------------------------------------------;
%  Equation: Inner derivative of the potential  ;
%-----------------------------------------------;
\begin{equation}
    \Pi
    =
    \Pi_{\mathrm{int}}-\Pi_{\mathrm{ext}}
    \qquad
    D_{\boldsymbol{\mathcal V}}\Pi_{\mathrm{ext}}
    =
    0
    \qquad
    D_{\boldsymbol{\mathcal V}}\Pi
    =
    D_{\boldsymbol{\mathcal V}}\Pi_{\mathrm{int}}
    \label{Eqn:S3A_potential_derivative}
\end{equation}
The regularized configurational driving force associated with the prescribed virtual crack extension is defined as the negative inner variation of the total potential:
%--------------------------------------------;
%  Equation: Crack driving force definition  ;
%--------------------------------------------;
\begin{equation}
    \boxed{
    \begin{aligned}
    \mathcal G[\boldsymbol{\mathcal V}]
    &:=
    -
    D_{\boldsymbol{\mathcal V}}\Pi
    \\
    &=
    -
    \int_\Omega
        \mathbf P\bullet
        \mathrm{grad}[\boldsymbol{\mathcal V}]
    \,\mathrm d\Omega
    +
    \int_\Omega
        \mathbf f \bullet
        \boldsymbol{\mathcal V}
    \,\mathrm d\Omega
    \end{aligned}
    }
    \label{Eqn:Residual_regularized_crack_driving_force_definition}
\end{equation}

The configurational force is an energetic quantity,
distinct from a Newtonian force associated with a
physical push or pull on a material particle.
Whereas a Newtonian force is conjugate to physical
displacement, a configurational force is conjugate
to a change in material configuration
\citep{Eshelby1975,Maugin1993,Gurtin2000}.
In the present formulation,
$\mathcal G[\boldsymbol{\mathcal{V}}]$
measures the negative sensitivity of the total
potential energy to the virtual crack-extension
parameter $a$ for the prescribed field
$\boldsymbol{\mathcal{V}}$.
It therefore characterizes the energetic driving
tendency for the selected crack extension, rather
than a physical force acting on the crack tip.
This quantity is evaluated at the prescribed
fracture state without additional loading,
crack evolution, or re-equilibration.

Integration by parts, together with the compact support of \(\boldsymbol{\mathcal V}\), gives the equivalent divergence representation
%--------------------------------------------------;
%  Equation: Crack driving force, divergence form  ;
%--------------------------------------------------;
\begin{equation}
    \mathcal G[\boldsymbol{\mathcal V}]
    =
    \int_\Omega
    \left(
        \mathrm{div}[\mathbf P]
        +
        \mathbf f
    \right)
    \bullet
    \boldsymbol{\mathcal V}
    \,\mathrm d\Omega
    \label{Eqn:Residual_regularized_crack_driving_force_definition_div_form}
\end{equation}

%===================================;
%  Subsubsection: Noether identity  ;
%-----------------------------------;
\subsubsection{Noether identity and configurational balance.}
The divergence representation of the configurational driving force in Eq.~\eqref{Eqn:Residual_regularized_crack_driving_force_definition_div_form} admits a natural interpretation through Noether's theorem, which relates continuous variational symmetries to conservation laws \citep{Noether1971,Olver1993}. In configurational mechanics, invariance under material translations gives rise to the Eshelby energy--momentum tensor and its associated conservation law for materially homogeneous systems at stationarity. Prescribed material inhomogeneities break this
symmetry, introducing configurational source terms, while departures from the Euler--Lagrange equations contribute additional terms to the corresponding local identity \citep{Maugin1993,Gurtin2000}.

In the present formulation, the constitutive properties and fracture parameters are spatially uniform, but the prescribed eigenstrain varies with material position. Because the eigenstrain is held fixed in the reference configuration during the material variation, its spatial gradient breaks material translational
invariance and generates a configurational source. The resulting identity therefore accounts for both this source and departures from stationarity of the displacement and phase fields. For sufficiently smooth fields, it takes the form
%-----------------------------------;
%  Equation: Noether-type identity  ;
%-----------------------------------;
\begin{equation}
    \mathrm{div}[\mathbf P]
    +
    \mathbf f
    =
    -
    \mathrm{grad}[\mathbf u]^{\mathsf T}
    \mathbf R_u
    -
    R_\phi\,\mathrm{grad}[\phi]
    \label{Eqn:Residual_Noether_identity}
\end{equation}
where
\begin{subequations}
\label{Eqn:Residual_Noether_residuals}
\begin{align}
    \mathbf R_u
    &:=
    -
    \mathrm{div}[\mathbf T]
    \\
    R_\phi
    &:=
    \frac{\partial\Psi_\ell}{\partial\phi}
    -
    \mathrm{div}
    \left[
        \frac{\partial\Psi_\ell}{\partial\mathbf g}
    \right]
\end{align}
\end{subequations}
are the displacement and phase-field Euler--Lagrange residuals, respectively. Equation~
\eqref{Eqn:Residual_Noether_identity} is an identity that holds independently of whether the fields satisfy their Euler--Lagrange equations. It separates the configurational source arising from the prescribed
eigenstrain from the contributions associated with nonstationary displacement and phase fields.

When both Euler--Lagrange residuals vanish, the identity reduces to the configurational balance
%-------------------------------------;
%  Equation: Configurational balance  ;
%-------------------------------------;
\begin{equation}
    \mathrm{div}[\mathbf P]
    +
    \mathbf f
    =
    \mathbf 0
    \label{Eqn:Residual_Noether_balance}
\end{equation}
Thus, even at a stationary state, the energy--momentum
tensor is not generally divergence-free in the presence
of a spatially varying eigenstrain. Instead, its
divergence balances the configurational source
associated with the prescribed material inhomogeneity.

For irreversible fracture, the phase-field
Euler--Lagrange equation is replaced by a variational
inequality wherever the irreversibility constraint
is active. Consequently, the phase-field residual
need not vanish in those regions, and the
source-balanced configurational equilibrium equation
cannot be imposed there without additional
conditions. The general Noether identity remains
applicable and provides the appropriate basis for
evaluating configurational sensitivities at a
prescribed fracture state without further crack
evolution or re-equilibration.

%====================================;
%  Subsection: Residual interaction  ;
%====================================;
\subsection{Residual interaction at a fixed fracture state}
\label{Sec:Residual_Interaction_Functional}

At the computed fracture state, we seek the change in configurational
sensitivity relative to a zero-eigenstrain evaluation at the same
displacement increment. The phase field and virtual extension are
retained in common, so the comparison concerns the existing diffuse
crack rather than independently evolved fracture histories.
Let \(\mathbf u_{\mathrm{res}}\) be the undamaged residual displacement
from Section~\ref{Sec:Residual_Equilibration}, with its representative
fixed there. The displacement increment of
Section~\ref{Sec:Residual_Phase_field_model} satisfies
%------------------------------------------------------------;
%  Equations: Displacement increment and total displacement  ;
%------------------------------------------------------------;
\begin{subequations}
\label{Eqn:Residual_displacements_R_and_F}
\begin{align}
    \widetilde{\mathbf u}
    &:=
    \mathbf u-\mathbf u_{\mathrm{res}}
    \label{Eqn:Residual_displacement_F_state}
    \\
    \mathbf u
    &=
    \mathbf u_{\mathrm{res}}+\widetilde{\mathbf u}
    \label{Eqn:Residual_total_displacement_R_state}
\end{align}
\end{subequations}
Unmarked quantities refer to the residually stressed evaluation;
a tilde denotes the zero-eigenstrain comparison. Their elastic
strains are
%------------------------------------;
%  Equations: Elastic-strain inputs  ;
%------------------------------------;
\begin{subequations}
\label{Eqn:Residual_elastic_strains_R_and_F}
\begin{align}
    \bm{\varepsilon}
    &=
    \mathbf E[\mathbf u]-\bm{\mathcal E}
    \label{Eqn:Residual_elastic_strain_R_state}
    \\
    \widetilde{\bm{\varepsilon}}
    &:=
    \mathbf E[\widetilde{\mathbf u}]
    \label{Eqn:Residual_elastic_strain_F_state}
\end{align}
\end{subequations}
By linearity of \(\mathbf E\), their difference is the residual
elastic strain defined in Eq.~\eqref{eq:residual_strain}.
This is a kinematic decomposition, not a superposition of
equilibrated stresses. With the same normalized field \(\boldsymbol{\mathcal V}\), the
configurational sensitivities are
%-----------------------------------------------------------;
%  Equations: Residual and residual-free force evaluations  ;
%-----------------------------------------------------------;
\begin{subequations}
\label{Eqn:Residual_driving_forces_R_and_F}
\begin{align}
    \mathcal G[\boldsymbol{\mathcal V}]
    &=
    -D_{\boldsymbol{\mathcal V}} \Pi_{\mathrm{int}}
        [\mathbf u,\phi;\bm{\mathcal E}]
    \label{Eqn:Residual_total_crack_driving_force_R}
    \\
    \widetilde{\mathcal G}[\boldsymbol{\mathcal V}]
    &:=
    -D_{\boldsymbol{\mathcal V}} \Pi_{\mathrm{int}}
        [\widetilde{\mathbf u},\phi;\mathbf0]
    \label{Eqn:Residual_total_crack_driving_force_F}
\end{align}
\end{subequations}
The residual interaction is defined by
%----------------------------------;
%  Equation: Residual interaction  ;
%----------------------------------;
\begin{equation}
    \mathcal I[\boldsymbol{\mathcal V}]
    :=
    \mathcal G[\boldsymbol{\mathcal V}]
    -\widetilde{\mathcal G}[\boldsymbol{\mathcal V}]
    \label{Eqn:Residual_interaction_functional_definition}
\end{equation}
Equivalently,
%----------------------------------------------;
%  Equation: Energy-difference representation  ;
%----------------------------------------------;
\begin{equation}
\begin{aligned}
    \mathcal I[\boldsymbol{\mathcal V}]
    =-\mathrm D_{\boldsymbol{\mathcal V}}
    \Big(&
        \Pi_{\mathrm{int}}
        [\mathbf u,\phi;\bm{\mathcal E}] -
        \Pi_{\mathrm{int}}
        [\widetilde{\mathbf u},\phi;\mathbf0]
    \Big)
\end{aligned}
    \label{Eqn:Residual_interaction_functional_energy_difference}
\end{equation}
%
% POINT 2, MATHEMATICAL CONSEQUENCE AND LIMIT: cancellation and inherited state dependence
Because the phase field, its transport, and the fracture-energy
coefficients are common, the regularized crack-surface energies
coincide throughout the perturbation and their derivatives cancel.
Thus, \(\mathcal I\) is the negative inner derivative of the
elastic-energy difference for the prescribed pair. The inherited
fields \(\widetilde{\mathbf u}\) and \(\phi\) retain their dependence
on the residually stressed calculation; the comparison does not
isolate a quantity determined by the initial residual stress alone.

%========================================;
%  Subsection: Shielding classification  ;
%========================================;
\subsection{Shielding criterion and virtual crack-extension dependence}
\label{Sec:Residual_Shielding_Classification}

Relative to the fixed-state comparison of
Section~\ref{Sec:Residual_Interaction_Functional}, the sign of
the residual interaction defines
%--------------------------------------;
%  Equation: Shielding classification  ;
%--------------------------------------;
\begin{equation}
\begin{aligned}
    \mathcal I[\boldsymbol{\mathcal V}]<0
    &\quad\Longleftrightarrow\quad\text{shielding}
    \\
    \mathcal I[\boldsymbol{\mathcal V}]=0
    &\quad\Longleftrightarrow\quad\text{neutrality}
    \\
    \mathcal I[\boldsymbol{\mathcal V}]>0
    &\quad\Longleftrightarrow\quad\text{anti-shielding}
\end{aligned}
    \label{Eqn:Residual_shielding_classification}
\end{equation}
A negative interaction means that the residually stressed evaluation
has the smaller configurational force for the selected virtual
extension; a positive interaction means that it has the larger
force. These statements refer to the prescribed energetic comparison,
not to a comparison of independently equilibrated fracture histories. For a bounded representation, define
%-------------------------------------;
%  Equation: Bounded shielding index  ;
%-------------------------------------;
\begin{equation}
    \boxed{
        S[\boldsymbol{\mathcal V}]
        :=
        \frac{
            \mathcal I[\boldsymbol{\mathcal V}]
        }{
            \Big|
                \widetilde{\mathcal G}[\boldsymbol{\mathcal V}]
            \Big|
            +
            \Big|\mathcal I[\boldsymbol{\mathcal V}]\Big|
            +\varsigma
        }
    }
    \label{Eqn:Residual_bounded_shielding_index}
\end{equation}
Here \(\varsigma\) is a fixed positive scalar with the units of
configurational force.
%-----------------------------------;
%  Equation: Index bounds and sign  ;
%-----------------------------------;
\begin{equation}
    -1<S[\boldsymbol{\mathcal V}]<1
    \qquad
    \operatorname{sign}\big(S[\boldsymbol{\mathcal V}]\big)
    =
    \operatorname{sign}\big(\mathcal I[\boldsymbol{\mathcal V}]\big)
    \label{Eqn:Residual_bounded_index_properties}
\end{equation}

%*********************************************;
%                                             ;
%  NAME                                       ;
%    S4_Residual_Implementation.tex           ;
%                                             ;
%*********************************************;
\section{NUMERICAL IMPLEMENTATION}
\label{Sec:Residual_Implementation}

The numerical procedure mirrors the analytical construction. The residual potential introduced in Section~\ref{Sec:Residual_Phase_field_model} is
minimized once to determine the residual-equilibrium displacement
\(\mathbf{u}_{\mathrm{res}}\), from which the residual stress \(\mathbf{T}_{\mathrm{res}}\) is evaluated. The incremental fracture problem is then solved at successive loading parameters to obtain \((\mathbf{u}_n,\phi_n)\), with the history field
\(\mathcal{H}_n\) updated accordingly. The configurational derivative developed in Section~\ref{Sec:Residual_Configurational} is evaluated only after the state at each loading step has converged. It therefore serves as a diagnostic of the computed fracture state and does not modify the evolution equations.

The subscript \(n\) labels loading steps, and the superscript \(k\)
labels staggered iterations. We write \(\Pi_n\) for the total
potential at loading step \(n\); the fixed dependence on \(\ell\)
is suppressed in the potential and configurational quantities.

Continuous finite-element spaces on a common conforming mesh are used
throughout, with local refinement employed to resolve the regularization length \(\ell\). The complete computational sequence is
\begin{equation}
    \bm{\mathcal E}
    \xrightarrow{\Pi_{\mathrm{res}}}
    \left(
    \mathbf{u}_{\mathrm{res}},
    \mathbf{T}_{\mathrm{res}}
    \right)
    \xrightarrow{\Pi_n}
    \left(\mathbf{u}_n,\phi_n,
    \mathcal{H}_n \right)
    \xrightarrow{\boldsymbol{\mathcal V}_n}
    \left(
    \mathcal G_n,
    \widetilde{\mathcal G}_n,
    \mathcal I_n,
    S_n
    \right)
    \label{Eqn:Residual_computational_sequence}
\end{equation}

%==================================;
%  Subsection: Staggered solution  ;
%==================================;
\subsection{Staggered solution of the fracture problem}
\label{Subsec:Residual_staggered_solution}

The fracture calculation is initialized by
\(\mathbf{u}_0=\mathbf{u}_{\mathrm{res}}\), the prescribed phase field \(\phi_0\), and the
history field defined in
Eq.~\eqref{Eqn:Residual_history_initialization}. At each subsequent loading
step, the staggered iteration is initialized using
\begin{equation}
    \mathbf{u}_{n+1}^{0}=\mathbf{u}_n
    \qquad
    \phi_{n+1}^{0}=\phi_n
    \qquad
    \mathcal{H}_{n+1}^{0}=\mathcal{H}_n
    \label{Eqn:Residual_staggered_initialization}
\end{equation}
At loading step \(n+1\), the mechanical equation is first solved for
\(\mathbf{u}_{n+1}^{k+1}\) at fixed \(\phi_{n+1}^{k}\). The tensile history is
then updated, after which the phase-field equation is solved for
\(\phi_{n+1}^{k+1}\) at fixed \(\mathbf{u}_{n+1}^{k+1}\). At each staggered
iteration, the history field is updated pointwise according to
\begin{equation}
    \mathcal{H}_{n+1}^{k+1}
    = \max \left\{
    \mathcal{H}_n,\psi^{+}
    \left(\mathbf{E}[\mathbf{u}_{n+1}^{k+1}]
    - \bm{\mathcal E} \right)
    \right\}
    \label{Eqn:Residual_history_update_impl}
\end{equation}

The staggered iterations are continued until the relative changes in the displacement and phase-field iterates satisfy
\begin{equation}
\max
\left\{
\frac{
\left\|
\mathbf{u}_{n+1}^{k+1}-\mathbf{u}_{n+1}^{k}
\right\|
}{
\left\|
\mathbf{u}_{n+1}^{k+1}
\right\|+u_{\mathrm{sc}}
},
\frac{
\left\|
\phi_{n+1}^{k+1}-\phi_{n+1}^{k}
\right\|
}{
\left\|
\phi_{n+1}^{k+1}
\right\|+1
}
\right\}
\leq
\varepsilon_{\mathrm{stag}}
\label{Eqn:Residual_staggered_convergence}
\end{equation}
where \(\|\cdot\|\) denotes the discrete \(L^2\) norm and \(u_{\mathrm{sc}}>0\) is a fixed displacement scale introduced to avoid normalization by a small displacement norm. If convergence is not achieved within \(k_{\max}\) staggered iterations, the loading increment is reduced and the step is repeated.
%=====================================================;
%  Subsection: Acceleration of staggered iteration    ;
%=====================================================;
\subsection{Acceleration of the staggered iteration}
\label{Subsec:Residual_staggered_acceleration}

\begin{figure}
    \centering
    \includegraphics[width=0.95\linewidth]{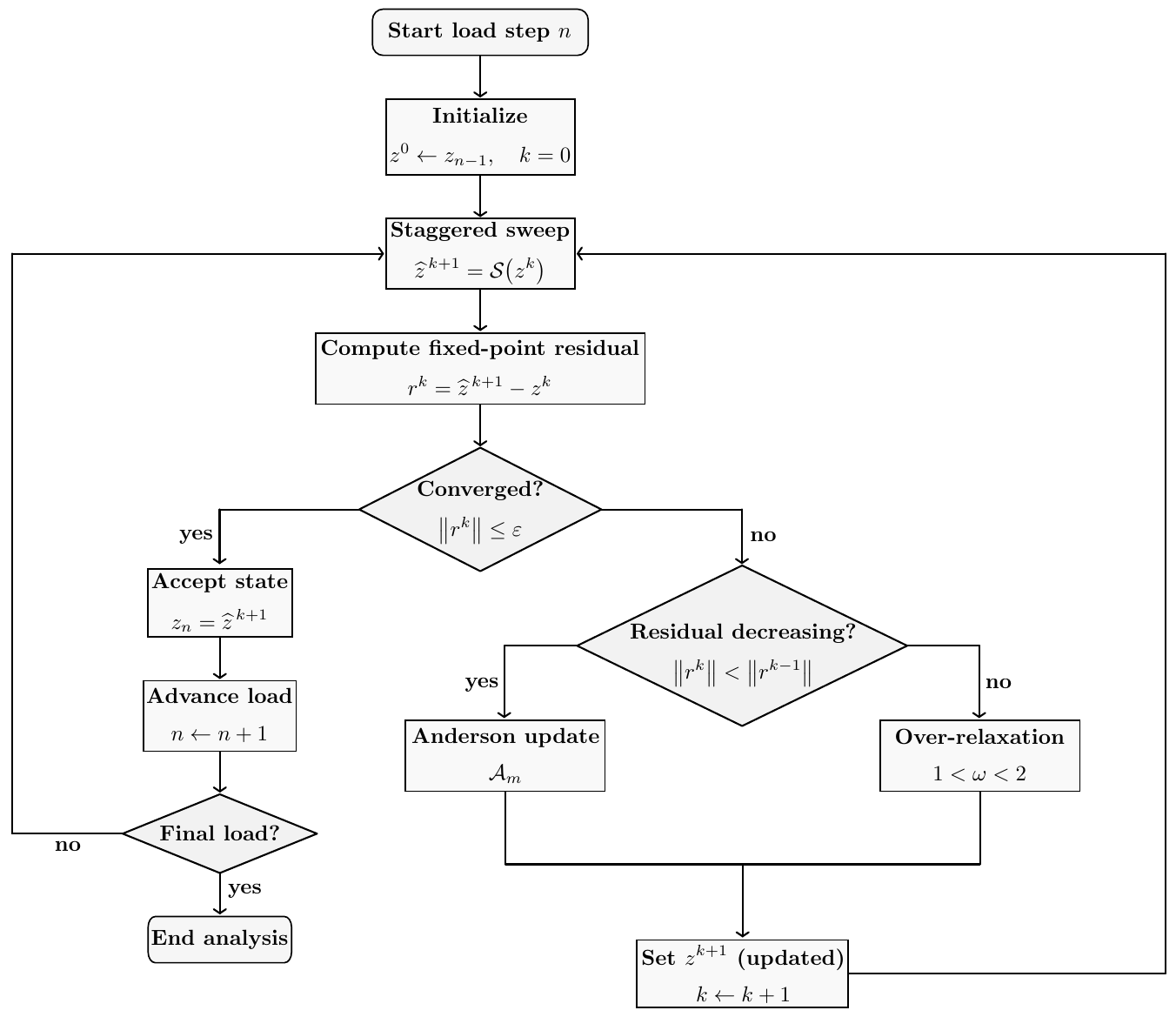}
    \caption{Residual-controlled acceleration of the staggered phase-field solve. Anderson acceleration is retained while the staggered residual decreases; loss of this trend activates over-relaxation. Anderson acceleration is restarted once monotone residual decay is recovered.}
    \label{Fig03:Residual_Accelerated_scheme}
\end{figure}

The staggered scheme of
Section~\ref{Subsec:Residual_staggered_solution} generates a sequence of
displacement iterates
\(\{\mathbf u_{n+1}^{k}\}_{k\geq0}\) at each loading step. Let
\begin{equation}
    \mathbf u_{n+1}^{\,k+1,\star}
    :=
    \mathcal S
    \left[
        \mathbf u_{n+1}^{k}
    \right]
\end{equation}
denote the unaccelerated displacement obtained after one complete
staggered sweep. The superscript \(\star\) distinguishes this sweep
output from the displacement increment used in the configurational
comparison. Here \(\mathcal S\) represents the successive mechanical solve, history update,
and phase-field solve described in
Section~\ref{Subsec:Residual_staggered_solution}. The corresponding
fixed-point residual is
\begin{equation}
    \mathbf r^{k}
    :=
    \mathbf u_{n+1}^{\,k+1,\star}
    -
    \mathbf u_{n+1}^{k}
\end{equation}
and \(\|\mathbf r^{k}\|\) denotes its discrete \(L^2\) norm. The fixed-point sequence is accelerated using the residual-controlled
Anderson/over-relaxation strategy of
\citet{StorvikBothSargadoNordbottenRadu2021}. Anderson acceleration is used
initially. Its depth \(m\in\mathbb N\) is the maximum number of preceding
fixed-point residuals retained in constructing the accelerated iterate. If
\(\|\mathbf r^{k}\|\) fails to decrease relative to the preceding iteration,
the algorithm switches to over-relaxation with relaxation factor
\begin{equation}
    1<\omega<2
\end{equation}
While over-relaxation is active, the number of consecutive iterations
satisfying
\begin{equation}
    \|\mathbf r^{k}\|
    <
    \|\mathbf r^{k-1}\|
\end{equation}
is counted. The count is reset to zero whenever this inequality is violated.
Anderson acceleration is restarted when the count reaches
\(N_{\omega\rightarrow A}\in\mathbb N\), where
\(N_{\omega\rightarrow A}\) denotes the prescribed number of consecutive
residual decreases required to switch from over-relaxation
\(\omega\) back to Anderson acceleration. The acceleration modifies only the sequence of staggered iterates and does
not alter the discrete finite-element equations. The switching procedure is
summarized in
\textbf{Fig.~\ref{Fig03:Residual_Accelerated_scheme}}.

\subsection{Evaluation of the configurational diagnostic}
\label{Subsec:Residual_evaluation_configurational_diagnostic}
After convergence at loading step \(n\), the configurational diagnostic of
Section~\ref{Sec:Residual_Configurational} is evaluated as a post-processing
operation on the fixed fracture state \((\mathbf u_n,\phi_n)\).
Section~\ref{Sec:Residual_Configurational} leaves the virtual-extension
field arbitrary within its admissible space. For the present computations,
we select fields of the form
\begin{equation}
    \boldsymbol{\mathcal V}_n(\mathbf x)
    =
    \alpha_n
    \zeta_n(\mathbf x)
    \mathbf d_n
    \label{Eqn:Residual_computational_virtual_extension_form}
\end{equation}
where \(\mathbf d_n\) is a spatially constant unit vector,
\(\zeta_n\in C_c^1(\Omega_{\mathrm{cz}})\) is a nonnegative scalar cutoff,
and \(\alpha_n>0\) is an amplitude factor. The direction and localization
are selected from the converged fracture state, and the amplitude is
fixed by the crack-density-weighted normalization specified below.

%==========================================================;
%  Subsubsection: Selection of the crack-advance direction ;
%----------------------------------------------------------;
\subsubsection{Selection of the crack-advance direction}
The vector \(\mathbf d_n\) specifies the local direction of virtual advance
probed by the diagnostic. It is prescribed for post-processing and does
not determine the crack path selected by the phase-field evolution.
When the geometry, loading, and crack configuration uniquely constrain
the direction of advance, \(\mathbf d_n\) is taken along that
symmetry-selected direction. Otherwise, when a sufficiently developed
diffuse crack is available, \(\mathbf d_n\) is obtained from the local
unit tangent to the resolved crack path at its active tip, oriented in
the forward direction of advance.

When the local direction of advance is not sufficiently resolved, no
single direction is prescribed. Instead, an admissible angular
neighborhood \(\Theta_n\) is considered, with candidate unit vectors
\(\mathbf d_n(\theta)\). The diagnostic is evaluated for the family
\begin{equation}
    \left\{
        \boldsymbol{\mathcal V}_n(\theta)
        =
        \alpha_n
        \zeta_n
        \mathbf d_n(\theta)
    \right\}_{\theta\in\Theta_n}
    \label{Eqn:Residual_computational_directional_family}
\end{equation}
The cutoff and crack-density-weighted amplitude factor are held fixed
across the candidate directions. The corresponding shielding indices
\(S_n[\boldsymbol{\mathcal V}_n(\theta)]\), evaluated using
Eq.~\eqref{Eqn:Residual_bounded_shielding_index}, indicate whether the
shielding classification is robust or sensitive to uncertainty in the
local crack-advance direction.

One may alternatively define a preferred direction by maximizing the
total configurational driving force
\begin{equation}
    \theta_n^{\star}
    \in
    \operatorname*{arg\,max}_{\theta\in\Theta_n}
    \;
    \mathcal G_n
    \left[
        \boldsymbol{\mathcal V}_n(\theta)
    \right]
    \label{Eqn:Residual_energetically_selected_direction}
\end{equation}
with the same amplitude convention for all candidate fields.
Such a construction would use the configurational force as a predictive
crack-direction criterion. The present formulation instead retains the
configurational construction as a diagnostic of the fracture state
already selected by the phase-field evolution, and therefore does not
invoke Eq.~\eqref{Eqn:Residual_energetically_selected_direction} in the
computations.

%=======================================;
%  Subsubsection: Spatial localization  ;
%---------------------------------------;
\subsubsection{Spatial localization}
Let \(\mathbf x_{\mathrm{tip},n}\) denote the active diffuse crack-tip
location at loading step \(n\). The distance from this point is
\begin{equation}
    r_n(\mathbf x)
    :=
    \left\|
        \mathbf x
        -
        \mathbf x_{\mathrm{tip},n}
    \right\|
    \label{Eqn:Residual_virtual_extension_distance}
\end{equation}
The virtual extension is localized through the nonnegative cutoff
\begin{equation}
    \zeta_n(\mathbf x)
    :=
    \begin{cases}
        \displaystyle
        \left[
            1
            -
            \left(
                \frac{r_n(\mathbf x)}
                {R_{\mathcal V}}
            \right)^2
        \right]^2
        &
        r_n(\mathbf x)
        <
        R_{\mathcal V}
        \\[3mm]
        0
        &
        r_n(\mathbf x)
        \geq
        R_{\mathcal V}
    \end{cases}
    \label{Eqn:Residual_virtual_extension_cutoff}
\end{equation}
where
\begin{equation}
    R_{\mathcal V}
    =
    c_{\mathcal V}\ell
    \label{Eqn:Residual_virtual_extension_radius}
\end{equation}
is the support radius measured relative to the phase-field regularization
length. The constant \(c_{\mathcal V}>0\) is chosen so that the support
of \(\zeta_n\) lies strictly inside \(\Omega_{\mathrm{cz}}\).
The cutoff equals unity at the tip and vanishes continuously together
with its first derivatives at \(r_n=R_{\mathcal V}\), giving
\(\zeta_n\in C_c^1(\Omega_{\mathrm{cz}})\).

%============================================================;
%  Subsubsection: Crack-density weighting and normalization  ;
%------------------------------------------------------------;
\subsubsection{Crack-density weighting and normalization}
A common positive rescaling of the virtual extension rescales the paired
configurational forces and their interaction without changing the sign
of the interaction. To fix the scale of the reported force magnitudes,
we adopt a crack-density-weighted amplitude convention.

The averaging weight is defined by
\begin{equation}
    \varpi_n
    =
    \frac{
        \zeta_n
        \gamma
        \left(
            \phi_n,
            \mathrm{grad}[\phi_n]
        \right)
    }{
        \displaystyle
        \int_{\Omega}
            \zeta_n
            \gamma
            \left(
                \phi_n,
                \mathrm{grad}[\phi_n]
            \right)
        \,\mathrm{d}\Omega
    }
    \label{Eqn:Residual_computational_weight}
\end{equation}
This weight is nonnegative, has unit integral, and is supported within
the localized region. It specifies the measure used to average the
virtual advance. The amplitude factor in
Eq.~\eqref{Eqn:Residual_computational_virtual_extension_form} is fixed
by the reciprocal of the weighted mean of \(\zeta_n\), giving
\begin{equation}
    \boldsymbol{\mathcal V}_n
    =
    \frac{
        \zeta_n\mathbf d_n
    }{
        \displaystyle
        \int_{\Omega}
            \varpi_n\zeta_n
        \,\mathrm{d}\Omega
    }
    \label{Eqn:Residual_computational_virtual_extension}
\end{equation}
Both normalization denominators are required to be strictly positive.
Since \(\mathbf d_n\) is a unit vector, this construction gives
\begin{equation}
    \int_{\Omega}
        \varpi_n
        \boldsymbol{\mathcal V}_n
        \bullet
        \mathbf d_n
    \,\mathrm{d}\Omega
    =
    1
    \label{Eqn:Residual_computational_normalization_check}
\end{equation}
Under the material map
\(\boldsymbol\chi_a(\mathbf x)
=\mathbf x+a\boldsymbol{\mathcal V}_n(\mathbf x)\),
the parameter \(a\) therefore represents the weighted mean virtual
advance along \(\mathbf d_n\), rather than a prescribed pointwise
crack-tip displacement. The normalization fixes only the scalar
amplitude; the spatial profile remains determined by \(\zeta_n\).

Once constructed from the converged state, the direction, cutoff, weight,
and normalized virtual-extension field remain fixed during the material
variation. The weight is therefore not recomputed from the transported
phase field. The same \(\boldsymbol{\mathcal V}_n\) is used in the residual and
residual-free fixed-state evaluations.

%=======================================;
%  Subsection: Parallel implementation  ;
%=======================================;
\subsection{Parallel implementation} 
Phase-field fracture computations are particularly demanding because resolving
the regularized crack zone requires fine spatial discretization, while crack
initiation and propagation may substantially increase the number of staggered
iterations. To reduce this computational cost, the finite-element systems are
assembled in DOLFINx and solved with PETSc using device-resident sparse linear
algebra. 

%---------------------------------------------------;
%  Figure 3: Accelerated staggered solution scheme  ;
%---------------------------------------------------;
%*********************************************;
%                                             ;
%  NAME                                       ;
%    S5_Residual_NR.tex                       ;
%                                             ;
%*********************************************;
\section{REPRESENTATIVE NUMERICAL EXAMPLES}
\label{Sec:Residual_Numerical_examples}

This section presents numerical evidence for the configurational classification developed in this paper. Three boundary-value problems are used, each chosen to examine a distinct consequence of the theory rather than to furnish an undifferentiated collection of phase-field benchmarks. 
\begin{itemize}
    \item The single-edge-cracked square plate examines residual-stress effects under nominal mode-I crack growth.
    \item The L-shaped panel examines mixed-mode and directional effects.
    \item The notched beam in bending examines crack growth through a spatially varying self-equilibrated residual field.
\end{itemize}

Throughout, the computed crack response is interpreted through the pair of fixed-state configurational forces \(\mathcal G[\boldsymbol{\mathcal V}]\) and \(\widetilde{\mathcal G}[\boldsymbol{\mathcal V}]\), their difference \(\mathcal I[\boldsymbol{\mathcal V}]\), and the bounded index \(S[\boldsymbol{\mathcal V}]\). The residual-free simulations used as global fracture references are distinguished from the residual-free fixed-state evaluations entering \(\widetilde{\mathcal G}[\boldsymbol{\mathcal V}]\).

%=============================================================;
%  Subsection: Problem #1 (single-edge-cracked square plate)  ;
%=============================================================;
\subsection{Problem \#1: Single-edge-cracked plate under mode-I loading}
\label{Subsec:Residual_Problem_1_Square_plate}

The first problem isolates residual-stress effects from crack-path competition. Symmetric geometry, material response, and loading, together with a single active crack tip, produce nominal mode-I propagation along the horizontal symmetry line in the residual-free case. This setting addresses two questions:
\begin{quote}
    \emph{[Q1] How does reversing the prescribed eigenstrain alter the crack-driving force?}
\end{quote}

\begin{quote}
    \emph{[Q2] How does translating the same eigenstrain alter its interaction with the advancing crack?}
\end{quote}

\begin{figure}
    \centering
    \includegraphics[width=0.75\linewidth]{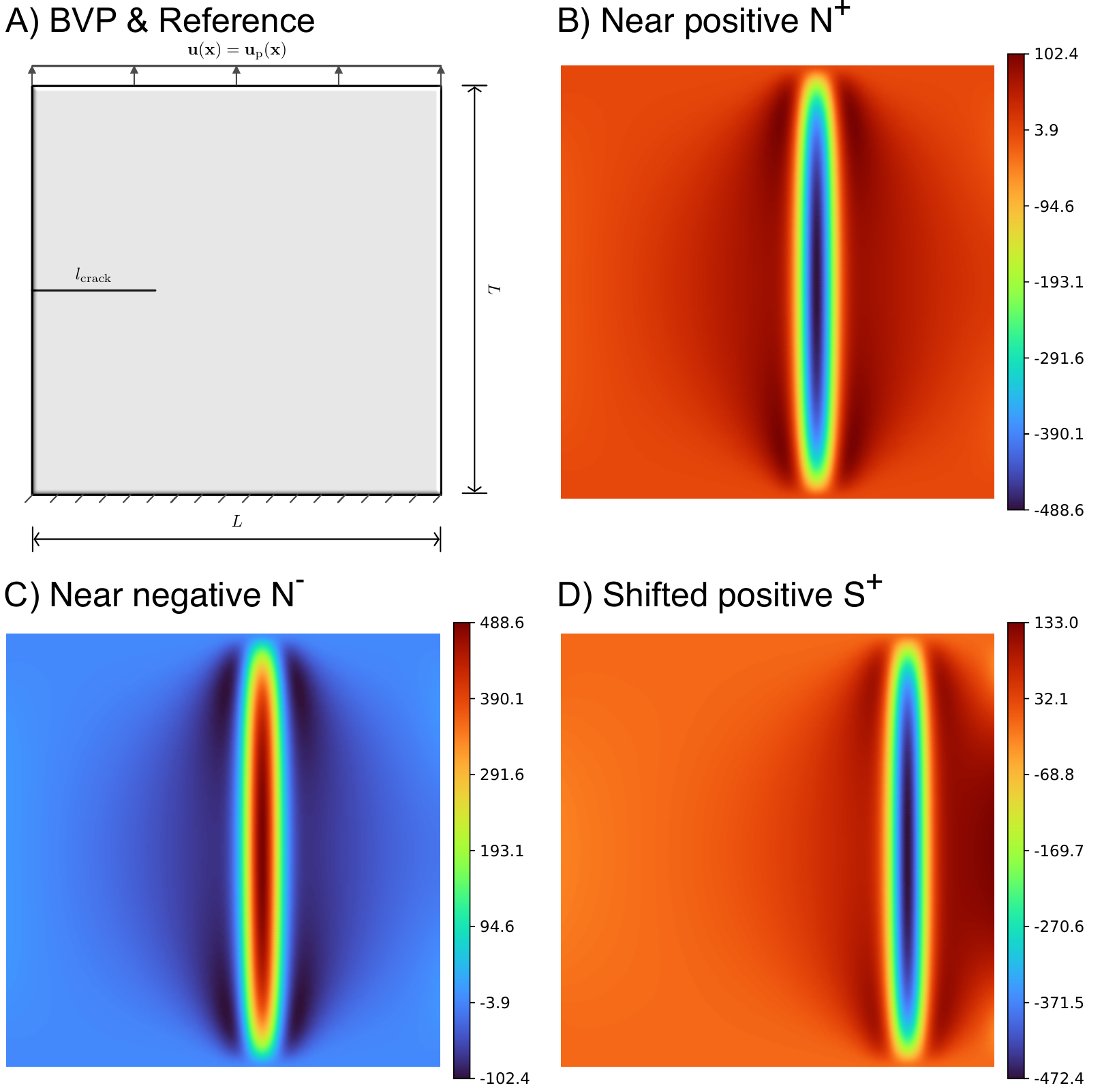}
    \caption{\textsf{Problem \#1: Single-edge-cracked plate under mode-I loading.} A) Geometry and boundary conditions. The square specimen has side length \(L\) and contains a horizontal edge crack of length \(l_{\mathrm{crack}}\). During external loading, the bottom edge is fixed, while a spatially uniform vertical displacement is prescribed on the top edge; the horizontal displacement of the top edge is left free, and the lateral boundaries are traction free. B)--D) Equilibrated residual-stress fields for the three residual-stress configurations considered prior to external loading: B) near positive residual-stress state, C) near negative residual-stress state, and D) shifted positive residual-stress state. The near configurations place the dominant residual-stress zone close to the initial crack-extension region, whereas the shifted configuration places the corresponding residual-stress zone farther from the crack. Each field is obtained by mechanical equilibration in the absence of external loading and is subsequently carried into the fracture calculation.}
    \label{Fig04:Residual_P1_Square_plate_BVP}
\end{figure}

The unit-square geometry is shown in \textbf{Fig.}~\ref{Fig04:Residual_P1_Square_plate_BVP}, and the material and geometric parameters and residual-eigenstrain data are summarized in  Table~\ref{Tab1:Residual_P1_Square_plate_material}.

%---------------------------------;
%  Figure 4: P1 Square plate BVP  ;
%---------------------------------;

%===============================================;
%  Table: Problem 1 model and parameter summary ;
%-----------------------------------------------;
\begin{table}[htbp]
\centering
\caption{\textsf{Problem \#1:} Geometry, material, phase-field, loading, and residual-eigenstrain parameters.}
\label{Tab1:Residual_P1_Square_plate_material}

\footnotesize
\renewcommand{\arraystretch}{1.08}
\setlength{\tabcolsep}{5pt}

\begin{tabular}{@{}lll@{}}
\toprule
\textbf{Quantity} & \textbf{Symbol} & \textbf{Value} \\
\midrule

\multicolumn{3}{c}{\emph{Geometry and loading}} \\
\midrule

Domain
& $\Omega$
& $[-0.5,0.5]^2\ \mathrm{mm}^2$ \\

Plate side length
& $L$
& $1.0\ \mathrm{mm}$ \\

Thickness
& $B$
& $1.0\ \mathrm{mm}$ \\

Initial crack
& $\Gamma_0$
& $-0.5\leq x_1\leq 0,\quad x_2=0$ \\

Initial crack length
& $l_{\mathrm{crack}}$
& $0.5\ \mathrm{mm}$ \\

Initial crack-tip position
& $\mathbf{x}_{\mathrm{tip},0}$
& $(0,0)\ \mathrm{mm}$ \\

Maximum applied displacement
& $\bar{u}_{\max}$
& $7.0\times10^{-3}\ \mathrm{mm}$ \\

Nominal crack-extension direction
& $\mathbf{d}$
& $\mathbf{e}_1$ \\

\midrule
\multicolumn{3}{c}{\emph{Material and phase-field model}} \\
\midrule

Young's modulus
& $E$
& $210\times10^{3}\ \mathrm{MPa}$ \\

Poisson's ratio
& $\nu$
& $0.30$ \\

Critical energy-release rate
& $G_c$
& $2.7\ \mathrm{N/mm}$ \\

Regularization length
& $\ell$
& $0.015\ \mathrm{mm}$ \\

Residual-stiffness parameter
& $\eta$
& $10^{-8}$ \\

Phase-field model
& ---
& AT2 with spectral split \\

\midrule
\multicolumn{3}{c}{\emph{Residual eigenstrain}} \\
\midrule

Eigenstrain-band width
& $w$
& $3\ell=0.045\ \mathrm{mm}$ \\

Virtual-extension support radius
& $R_{\mathcal V}$
& $4\ell=0.060\ \mathrm{mm}$ \\

Near-band center
& $x_c^{\mathrm N}$
& $6\ell=0.09\ \mathrm{mm}$ \\

Shifted-band center
& $x_c^{\mathrm S}$
& $20\ell=0.30\ \mathrm{mm}$ \\

Reference case
& $\mathsf{R}$
& $\alpha=0$ \\

Near positive case
& $\mathsf{N}^{+}$
& $\alpha=+2.5\times10^{-3},\quad x_c=0.09\ \mathrm{mm}$ \\

Near negative case
& $\mathsf{N}^{-}$
& $\alpha=-2.5\times10^{-3},\quad x_c=0.09\ \mathrm{mm}$ \\

Shifted positive case
& $\mathsf{S}^{+}$
& $\alpha=+2.5\times10^{-3},\quad x_c=0.30\ \mathrm{mm}$ \\

\midrule
\multicolumn{3}{c}{\emph{Boundary conditions}} \\
\midrule

Bottom boundary
& $\Gamma_{\mathrm{bot}}$
& $\mathbf{u}=\mathbf{0}$ \\

Top boundary
& $\Gamma_{\mathrm{top}}$
& $\mathbf{u}\cdot\widehat{\mathbf{e}}_2=\bar{u}$ \\

Lateral boundaries
& $\Gamma_{\mathrm{lat}}$
& $\mathbf{T}\widehat{\mathbf{n}}=\mathbf{0}$ \\

Initial crack
& $\Gamma_0$
& $\phi=1$ \\

External phase-field boundary
& $\partial\Omega$
& $\mathrm{grad}[\phi]\bullet\widehat{\mathbf{n}}=0$ \\

\bottomrule
\end{tabular}
\end{table}

%======================================================;
%  Subsubsection: Residual-eigenstrain configurations  ;
%------------------------------------------------------;
\subsubsection{Residual-eigenstrain configurations}

The residual fields are generated from a smooth vertical eigenstrain band
\begin{equation}
    \bm{\mathcal E}^{(\alpha,x_{c})}(\mathbf{x})
    = \alpha \exp
    \left[
        -\left(\frac{x_{1}-x_{c}}{w}\right)^{2}
    \right]
    \widehat{\mathbf{e}}_{2} \otimes 
    \widehat{\mathbf{e}}_{2}
    \qquad
    w = 3\ell
    \label{Eqn:Residual_square_plate_eigenstrain_family}
\end{equation}

The four configurations in Table~\ref{Tab1:Residual_P1_Square_plate_material} isolate the effects of eigenstrain sign and placement. The states \(\mathsf{N}^{+}\) and \(\mathsf{N}^{-}\) share the same location, width, and magnitude and differ only in the sign of \(\alpha\), while \(\mathsf{S}^{+}\) is obtained by translating \(\mathsf{N}^{+}\) farther along the nominal crack path. The superscripts \(+\) and \(-\) denote only the prescribed eigenstrain amplitude; the equilibrated stress field follows from mechanical equilibration. The eigenstrain is first equilibrated in the intact plate, after which the initial crack is introduced and the specimen is relaxed at zero external displacement.
 
%=======================================================;
%  Subsubsection: Fracture response and classification  ;
%-------------------------------------------------------;
\subsubsection{Fracture response and configurational classification}

The preceding construction isolates two changes to the residual state: reversal of the prescribed eigenstrain and translation of the same eigenstrain along the nominal crack path. The fracture calculations now determine whether these changes alter the response in the manner predicted by the configurational interaction.

%-----------------------------------------;
%  Figure 5: Load--displacement response  ;
%-----------------------------------------;
\begin{figure}[htbp]
    \centering
    \includegraphics[width=0.6\textwidth]
    {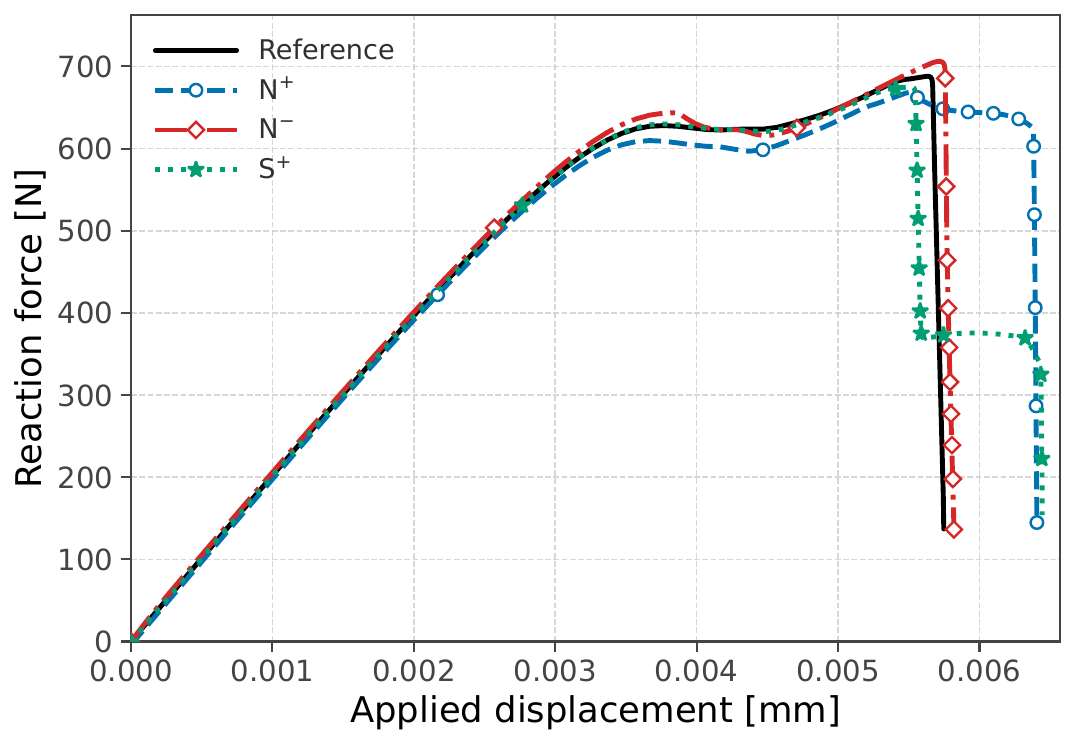}
    \caption{\textsf{Problem \#1: Load--displacement response.}
    Reaction force versus prescribed displacement for the residual-free reference
    \(\mathsf{R}\), the near positive-eigenstrain state \(\mathsf{N}^{+}\),
    the sign-reversed state \(\mathsf{N}^{-}\), and the translated state
    \(\mathsf{S}^{+}\).}
    \label{Fig05:Residual_P1_Square_plate_PD}
\end{figure}

\textbf{Figure~\ref{Fig05:Residual_P1_Square_plate_PD}} shows that the four responses are nearly indistinguishable while the specimen remains predominantly elastic. Their separation begins with crack advance. Relative to the residual-free reference, \(\mathsf{N}^{+}\) promotes an earlier loss of load-carrying capacity, whereas \(\mathsf{N}^{-}\) delays it. Since these two cases differ only by the sign of the prescribed eigenstrain, the reversal of their macroscopic ordering cannot be attributed to geometry, loading, fracture resistance, or residual-field placement. It is a consequence of the change in the residual state itself. The translated state \(\mathsf{S}^{+}\) exhibits a different character. Its response remains close to the reference through the earlier stage of fracture and separates only after further propagation. Translation therefore does not act as a simple weakening or strengthening operation. It changes the stage of crack evolution at which the residual state becomes mechanically relevant.

%----------------------------------------------;
%  Figure 6: Final phase-field configurations  ;
%----------------------------------------------;
\begin{figure}[htbp]
    \centering
    \includegraphics[width=0.78\textwidth]
    {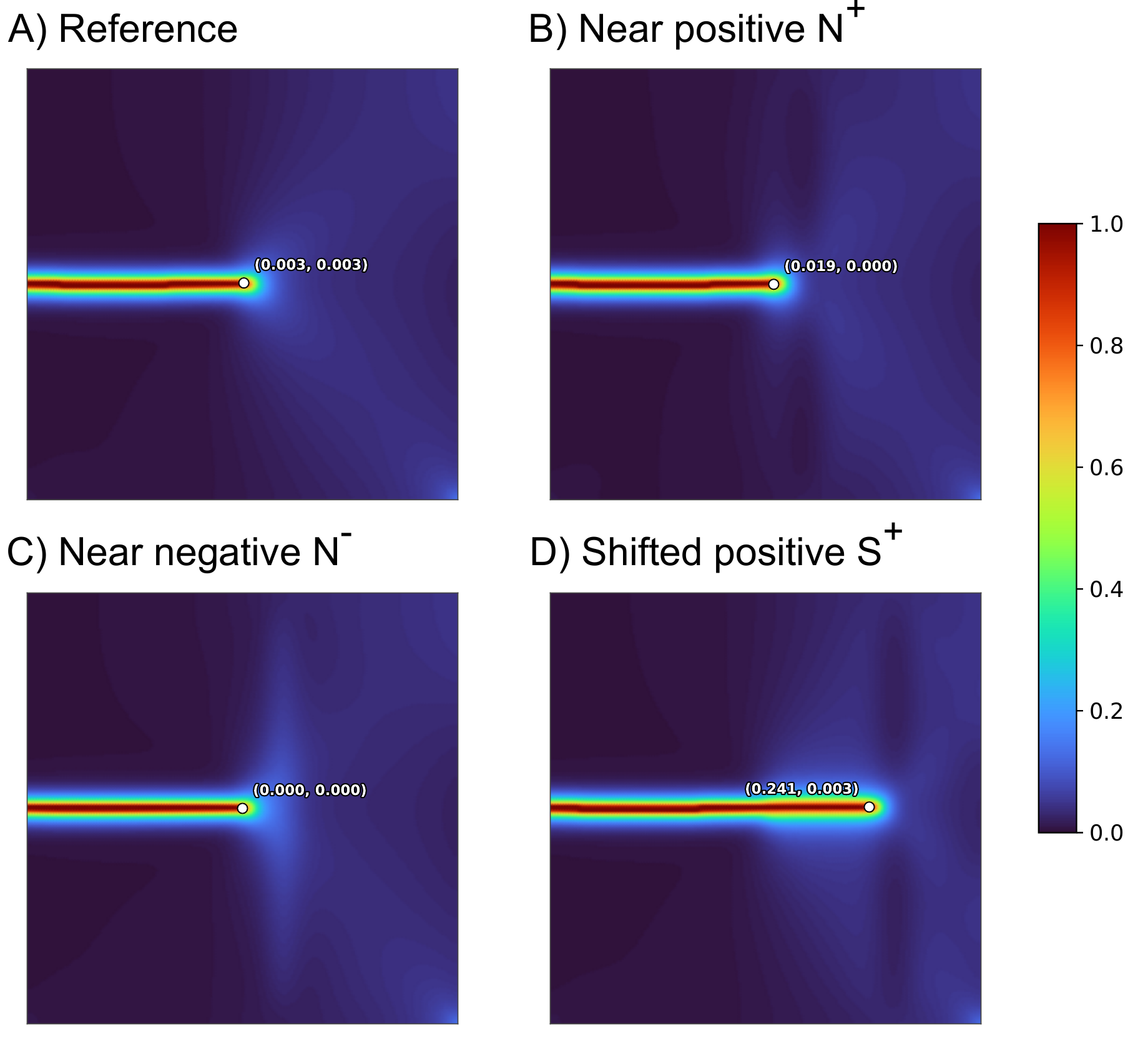}
    \caption{\textsf{Problem \#1: Phase-field configurations.} Phase-field distributions for A) the residual-free reference $\mathsf{R}$, B) the near positive eigenstrain state $\mathsf{N}^{+}$, C) the near negative eigenstrain state $\mathsf{N}^{-}$, and D) the shifted positive eigenstrain state $\mathsf{S}^{+}$, evaluated at $\bar{u}=5.60\times10^{-3}\,\mathrm{mm}$. The marked coordinates denote the corresponding crack-tip positions.}
    \label{Fig06:Residual_P1_Square_plate_final_phi}
\end{figure}

The phase fields in \textbf{Fig.~\ref{Fig06:Residual_P1_Square_plate_final_phi}} clarify the nature of this change. In every case the crack remains confined to the horizontal symmetry line selected by the geometry and loading. The residual fields therefore modify the advance of a common mode-I crack rather than selecting competing trajectories. This permits the configurational interaction to be examined directly as the crack advances through the prescribed residual field.

\begin{figure}[htbp]
    \centering
    \includegraphics[width=0.95\textwidth]
    {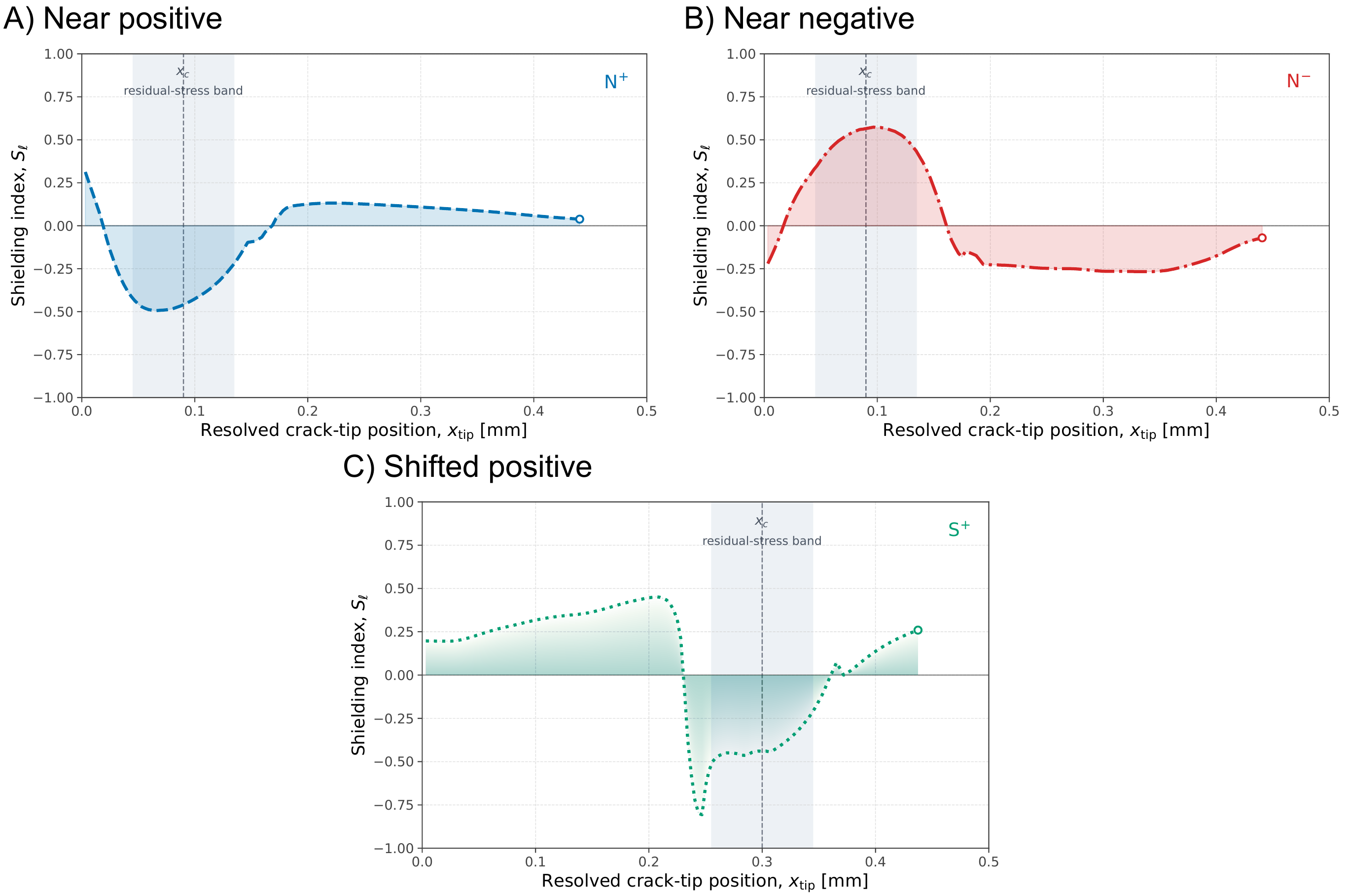}
    \caption{\textsf{Problem \#1: Evolution of the shielding index.}
    Shielding index \(S\) as a function of resolved crack-tip position
    for A) the near positive  state \(\mathsf{N}^{+}\),
    B) the near negative state \(\mathsf{N}^{-}\), and
    C) the shifted positive state \(\mathsf{S}^{+}\).
    The shaded intervals denote the characteristic residual-stress bands and
    the vertical dashed lines their centers. Negative values of \(S\)
    indicate shielding and positive values anti-shielding for the prescribed
    horizontal virtual crack extension.}
    \label{Fig07:Residual_P1_Square_plate_configurational_comparison}
\end{figure}

The shielding index is evaluated after the onset of resolved crack extension,
identified by
\begin{equation}
    \Delta a_{\ell}
    \geq
    \frac{\ell}{2}
    \label{Eqn:Residual_square_plate_initiation}
\end{equation}
and is plotted in
\textbf{Fig.~\ref{Fig07:Residual_P1_Square_plate_configurational_comparison}}
against the resolved crack-tip position. The resulting curves show that the
configurational action of a residual state is not of fixed sign throughout
propagation. For the two near configurations, reversal of the prescribed
eigenstrain produces approximately opposite interaction trends as the crack
approaches and traverses the same residual-stress band. The state
\(\mathsf{N}^{+}\) develops a pronounced shielding interval within the band
and becomes weakly anti-shielding farther downstream, whereas
\(\mathsf{N}^{-}\) exhibits the corresponding anti-shielding interval near the
band and becomes shielding after further advance.

Translation produces a different effect. For
\(\mathsf{S}^{+}\), the dominant change in \(S\) is displaced farther
along the crack path, consistent with the translated location of the
residual-stress band. The interaction changes sign as the crack approaches,
traverses, and leaves that region. Thus, translation does not assign a
different fixed shielding character to the eigenstrain field; it changes
where along the crack path the residual interaction becomes significant.

%-------------------------------------------;
%  Figure 7: P1 Configurational comparison  ;
%-------------------------------------------;

These observations answer the two questions posed at the outset. Reversal of the prescribed eigenstrain changes the sign and evolution of the
residual configurational interaction: the near states
\(\mathsf{N}^{+}\) and \(\mathsf{N}^{-}\) exhibit approximately opposite
shielding trends as the crack traverses the same residual-stress region.
Translation, by contrast, shifts the dominant interaction along the crack
path without changing the eigenstrain magnitude or sign. The state
\(\mathsf{S}^{+}\) therefore becomes strongly coupled only when the advancing
crack approaches the translated residual field. These results show that
shielding is not an intrinsic label attached to an eigenstrain configuration;
it is a state-dependent configurational interaction between the equilibrated
residual field and the current virtual crack extension.

%===========================================;
%  Subsection: Problem #2 (L-shaped panel)  ;
%===========================================;
\subsection{Problem \#2: L-shaped panel subjected to displacement loading}
\label{Subsec:Residual_Problem_2_L_shaped_panel}

The L-shaped panel serves two purposes. First, it provides a phase-field fracture test in which the crack path is not prescribed in advance. The re-entrant corner produces a strong stress concentration, and the resulting crack growth is \emph{mixed-mode}, curved, and path-dependent. This makes the problem useful for assessing whether the residual-stress interaction functional and the shielding index remain meaningful along an evolving crack path, rather than only for nominally straight mode-I extension \citep{WinklerHofstetterNiederwanger2001,MangWallothWickWollner2020,MieheHofackerWelschinger2010,AmbatiGerasimovDeLorenzis2015}.

Second, the geometry represents a practical setting in which such residual fields can arise. Fillet welding at a plate or stiffener junction produces localized heating, constrained thermal expansion, and elevated-temperature plastic deformation. During solidification and cooling, the weld metal and heat-affected zone contract against the restraint of the adjoining legs, leaving high longitudinal tensile residual stresses near the weld and balancing compressive stresses in the surrounding material. Full-field contour-method measurements on welded structural-steel T-joints have reported this self-equilibrated pattern, with local tensile peaks near fillet welds approaching or exceeding the nominal yield strength \citep{Bayraktar2008ResidualStressTJoint,KollarVolgyiJoo2023,KollarHorvathKovesdiJooVolgyi2025}. Thus, the L-shaped panel connects a demanding mixed-mode fracture benchmark with a realistic mechanism for generating nonuniform, self-equilibrated residual stress.

These two features motivate the questions addressed by the present example:
\begin{quote}
    \emph{[Q3] How does a weld-induced self-equilibrated residual state alter the global fracture response and the trajectory of a mixed-mode crack?}
\end{quote}

\begin{quote}
    \emph{[Q4] Does the configurational interaction identify when the residual
    state assists or opposes the evolving local virtual crack extension?}
\end{quote}

%----------------------------------------;
%  Figure 8: Problem #2: L-shaped panel  ;
%----------------------------------------;
\begin{figure}
    \centering
    \includegraphics[width=0.75\linewidth]{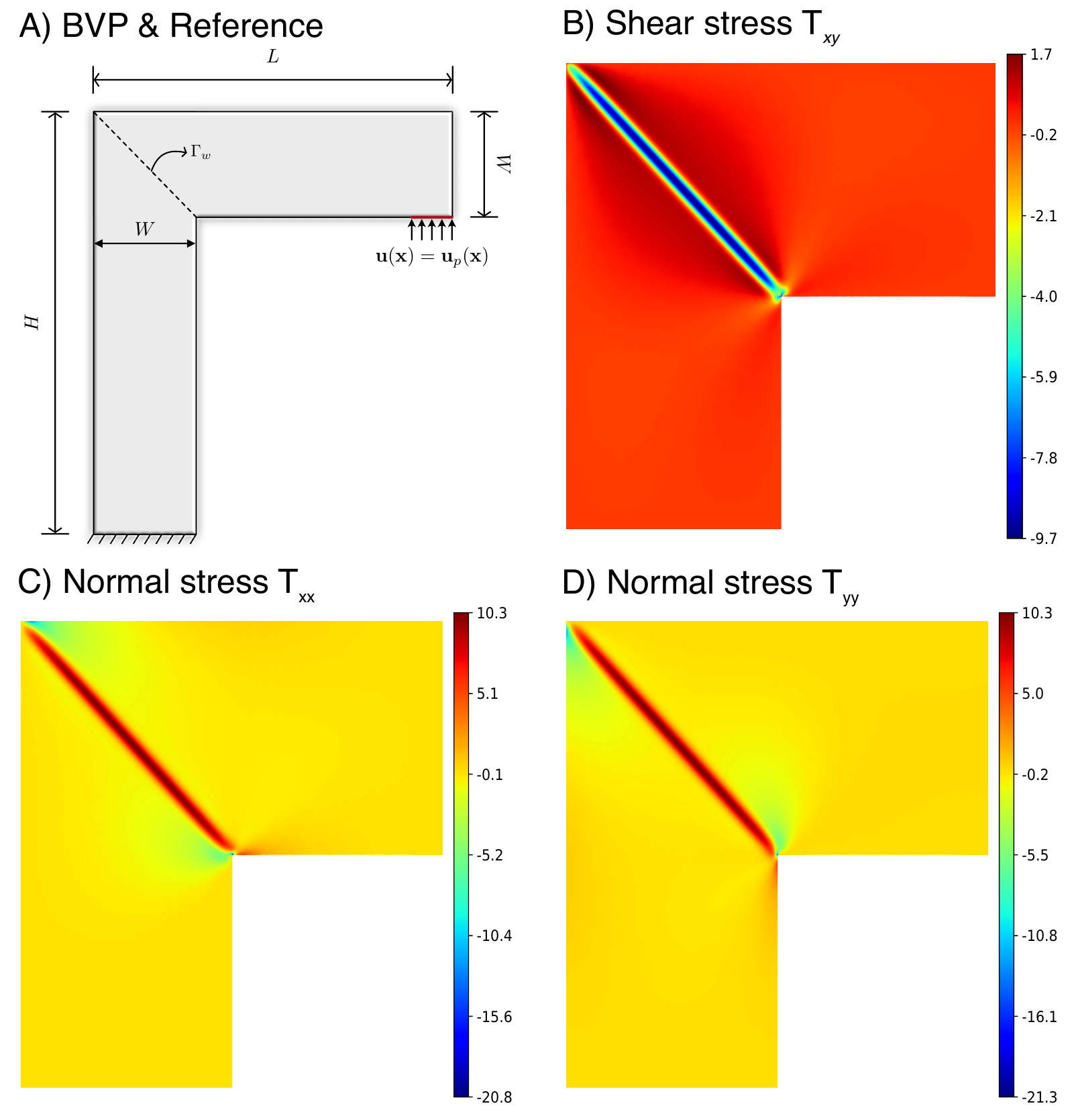}
    \caption{\textsf{Problem \#2: L-shaped panel subjected to displacement loading.} A) Geometry and boundary conditions. The panel has overall width \(L\), overall height \(H\), and uniform limb thickness \(W\). The lower boundary of the vertical limb is fixed, while a spatially uniform upward displacement is prescribed on the indicated segment along the lower boundary of the horizontal limb; all remaining exterior boundaries are traction free. The dashed line \(\Gamma_w\) marks the prescribed residual-eigenstrain region. The remaining panels show the equilibrated residual-stress components for the combined residual-eigenstrain configuration prior to external loading: B) shear stress \((\mathbf{T}_{\mathrm{res}})_{12}\), C) normal stress \((\mathbf{T}_{\mathrm{res}})_{11}\), and D) normal stress \((\mathbf{T}_{\mathrm{res}})_{22}\). Color bars indicate stress in MPa.}
    \label{Fig08:Residual_P2_L_shaped_panel_BVP}
\end{figure}

The geometry and boundary conditions are shown in
\textbf{Fig.~\ref{Fig08:Residual_P2_L_shaped_panel_BVP}}. The dashed diagonal segment is taken as the idealized
weld centerline. It joins the upper-left exterior corner to the re-entrant corner and is denoted by \(\Gamma_{w}\). The segment is not a crack, an internal boundary, or a material interface; it serves only to locate the permanent contraction left by the welding process. Let
\(\{\widehat{\mathbf{e}}_{1},\widehat{\mathbf{e}}_{2}\}\) denote the fixed orthonormal basis, with
\(\widehat{\mathbf{e}}_{1}\) directed along the horizontal limb and
\(\widehat{\mathbf{e}}_{2}\) directed upward. The endpoints, midpoint, and length of the
weld are
\begin{subequations}
\begin{align}
    \mathbf{x}_{w}^{-}
    &=
    -W\widehat{\mathbf{e}}_{1}
    +
    W\widehat{\mathbf{e}}_{2}
    \\
    \mathbf{x}_{w}^{+}
    &=
    \mathbf{0}
    \\
    \mathbf{x}_{w}
    &=
    \frac{1}{2}
    \left(
        \mathbf{x}_{w}^{-}
        +
        \mathbf{x}_{w}^{+}
    \right)
    \\
    L_{w}
    &=
    \left\|
        \mathbf{x}_{w}^{+}
        -
        \mathbf{x}_{w}^{-}
    \right\|
    =
    \sqrt{2}\,W
\end{align}
\label{Eqn:Residual_L_panel_weld_geometry}
\end{subequations}
Accordingly
\begin{equation}
    \Gamma_{w}
    =
    \left\{
        \mathbf{x}_{w}
        +
        s\widehat{\mathbf{t}}_{w}
        \;:\;
        -\frac{L_{w}}{2}
        \leq
        s
        \leq
        \frac{L_{w}}{2}
    \right\}
    \label{Eqn:Residual_L_panel_weld_centerline}
\end{equation}
where the in-plane longitudinal and transverse directions are
\begin{equation}
    \widehat{\mathbf{t}}_{w}
    =
    \frac{
        \widehat{\mathbf{e}}_{1}
        -
        \widehat{\mathbf{e}}_{2}
    }{
        \sqrt{2}
    }
    \qquad
    \widehat{\mathbf{n}}_{w}
    =
    \frac{
        \widehat{\mathbf{e}}_{1}
        +
        \widehat{\mathbf{e}}_{2}
    }{
        \sqrt{2}
    }
    \label{Eqn:Residual_L_panel_weld_directions}
\end{equation}
Thus, longitudinal shrinkage acts along the dashed weld line, whereas
transverse shrinkage acts normal to it. Let \(d_{w}(\mathbf{x})\) denote a smooth regularization of the Euclidean
distance from \(\mathbf{x}\) to \(\Gamma_{w}\). The spatial extent of the weld
metal and heat-affected zone is represented by
\begin{equation}
    f_{w}(\mathbf{x})
    =
    \exp
    \left[
        -
        \left(
            \frac{
                d_{w}(\mathbf{x})
            }{
                \delta_{w}
            }
        \right)^{2}
    \right]
    \label{Eqn:Residual_L_panel_weld_localization}
\end{equation}
where \(\delta_{w}>0\) is the effective half-width of the weld-affected zone.
The field \(f_{w}\) attains its maximum on \(\Gamma_{w}\) and decays smoothly
into the adjoining material. The permanent welding contraction is prescribed through the eigenstrain as follows:
\begin{equation}
    \bm{\mathcal E}^{w}(\mathbf{x})
    =
    -
    f_{w}(\mathbf{x})
    \left[
        \alpha_{\parallel}
        \widehat{\mathbf{t}}_{w}\otimes\widehat{\mathbf{t}}_{w}
        +
        \alpha_{\perp}
        \widehat{\mathbf{n}}_{w}\otimes\widehat{\mathbf{n}}_{w}
    \right]
    \label{Eqn:Residual_L_panel_weld_eigenstrain}
\end{equation}
where
\(\alpha_{\parallel}\geq0\) and
\(\alpha_{\perp}\geq0\) are the longitudinal and transverse shrinkage
amplitudes. The negative sign denotes permanent contraction. The longitudinal contribution is
\begin{equation}
    \bm{\mathcal E}^{\parallel}(\mathbf{x})
    =
    -
    \alpha_{\parallel}
    f_{w}(\mathbf{x})\, \widehat{\mathbf{t}}_{w}\otimes\widehat{\mathbf{t}}_{w}
    \label{Eqn:Residual_L_panel_longitudinal_eigenstrain}
\end{equation}
and the transverse contribution is
\begin{equation}
    \bm{\mathcal E}^{\perp}(\mathbf{x})
    =
    -
    \alpha_{\perp}
    f_{w}(\mathbf{x})\,
    \widehat{\mathbf{n}}_{w}\otimes\widehat{\mathbf{n}}_{w}
    \label{Eqn:Residual_L_panel_transverse_eigenstrain}
\end{equation}
Their sum gives the combined weld-induced eigenstrain
\begin{equation}
    \bm{\mathcal E}^{w}
    =
    \bm{\mathcal E}^{\parallel}
    +
    \bm{\mathcal E}^{\perp}
    \label{Eqn:Residual_L_panel_combined_eigenstrain}
\end{equation}
Two configurations are considered
\begin{equation}
\begin{aligned}
    \mathsf{R}
    &:\
    \left(
        \alpha_{\parallel},
        \alpha_{\perp}
    \right)
    =
    \left(
        0,
        0
    \right)
    \\
    \mathsf{W}^{\parallel\perp}
    &:\
    \left(
        \alpha_{\parallel},
        \alpha_{\perp}
    \right)
    =
    \left(
        \alpha_{w},
        \kappa_{w}\alpha_{w}
    \right)
\end{aligned}
\label{Eqn:Residual_L_panel_weld_cases}
\end{equation}
Here, \(\alpha_{w}>0\) fixes the longitudinal shrinkage scale and
\(\kappa_{w}\geq0\) denotes the transverse-to-longitudinal shrinkage ratio.
The state \(\mathsf{R}\) is the residual-free reference  while
\(\mathsf{W}^{\parallel\perp}\) retains both contraction mechanisms.

The geometric and material property details used to instantiate the preceding construction are collected in Table~\ref{Tab:Residual_P2_L_panel}.

%=======================================================
%  Problem #2: L-shaped panel parameters and cases
%=======================================================
\begin{table}[htbp]
\centering
\caption{\textsf{Problem \#2:} Geometry, material, phase-field, loading, and residual-eigenstrain parameters.}
\label{Tab:Residual_P2_L_panel}

\footnotesize
\renewcommand{\arraystretch}{1.08}
\setlength{\tabcolsep}{5pt}

\begin{tabular}{@{}lll@{}}
\toprule
\textbf{Quantity} & \textbf{Symbol} & \textbf{Value} \\
\midrule

\multicolumn{3}{c}{\emph{Geometry and loading}} \\
\midrule

Overall width
& $L$
& $500\ \mathrm{mm}$ \\

Overall height
& $H$
& $500\ \mathrm{mm}$ \\

Limb width
& $W$
& $250\ \mathrm{mm}$ \\

Thickness
& $B$
& $100\ \mathrm{mm}$ \\

Loading-segment length
& $L_{\mathrm p}$
& $30\ \mathrm{mm}$ \\

Maximum applied displacement
& $\bar{u}_{\max}$
& $0.60\ \mathrm{mm}$ \\

Initial crack or notch
& ---
& None \\

\midrule
\multicolumn{3}{c}{\emph{Material and phase-field model}} \\
\midrule

Young's modulus
& $E$
& $21.85\times10^{3}\ \mathrm{MPa}$ \\

Poisson's ratio
& $\nu$
& $0.18$ \\

Critical energy-release rate
& $G_c$
& $0.095\ \mathrm{N/mm}$ \\

Regularization length
& $\ell$
& $3.125\ \mathrm{mm}$ \\

Residual-stiffness parameter
& $\eta$
& $10^{-8}$ \\

Stress state
& ---
& Plane stress \\

Phase-field model
& ---
& AT2 with spectral split \\

Virtual-extension support radius
& $R_{\mathcal V}$
& $4\ell=12.5\ \mathrm{mm}$ \\

\midrule
\multicolumn{3}{c}{\emph{Residual eigenstrain}} \\
\midrule

Reference case
& $\mathsf{R}$
& $\alpha_{\parallel}=\alpha_{\perp}=0$ \\

Combined contraction case
& $\mathsf{W}^{\parallel\perp}$
& $\alpha_{\parallel}=\alpha_w,\quad
   \alpha_{\perp}=\kappa_w\alpha_w$ \\

Longitudinal shrinkage amplitude
& $\alpha_w$
& $10^{-3}$ \\

Transverse-to-longitudinal ratio
& $\kappa_w$
& $0.25$ \\

Weld-affected-zone half-width
& $\delta_w$
& $2\ell=6.25\ \mathrm{mm}$ \\

\midrule
\multicolumn{3}{c}{\emph{Boundary conditions}} \\
\midrule

Fixed boundary
& $x_2=0$
& $\mathbf{u}=\mathbf{0},
   \quad 0\leq x_1\leq W$ \\

Loading segment
& $x_2=H-W$
& $\mathbf{u}\bullet\widehat{\mathbf{e}}_2=\bar{u},
   \quad L-L_{\mathrm p}\leq x_1\leq L$ \\

Traction-free boundary
& Remaining $\partial\Omega$
& $\mathbf{T}\widehat{\mathbf{n}}=\mathbf{0}$ \\

Phase-field boundary
& $\partial\Omega$
& $\mathrm{grad}[\phi]\bullet\widehat{\mathbf{n}}=0$ \\

\bottomrule
\end{tabular}
\end{table}

%===============================================================;
%  Subsubsection: Fracture response and configurational effect  ;
%---------------------------------------------------------------;
\subsubsection{Fracture response and configurational effect}

\begin{figure}
    \centering
    \includegraphics[width=0.6\textwidth]
    {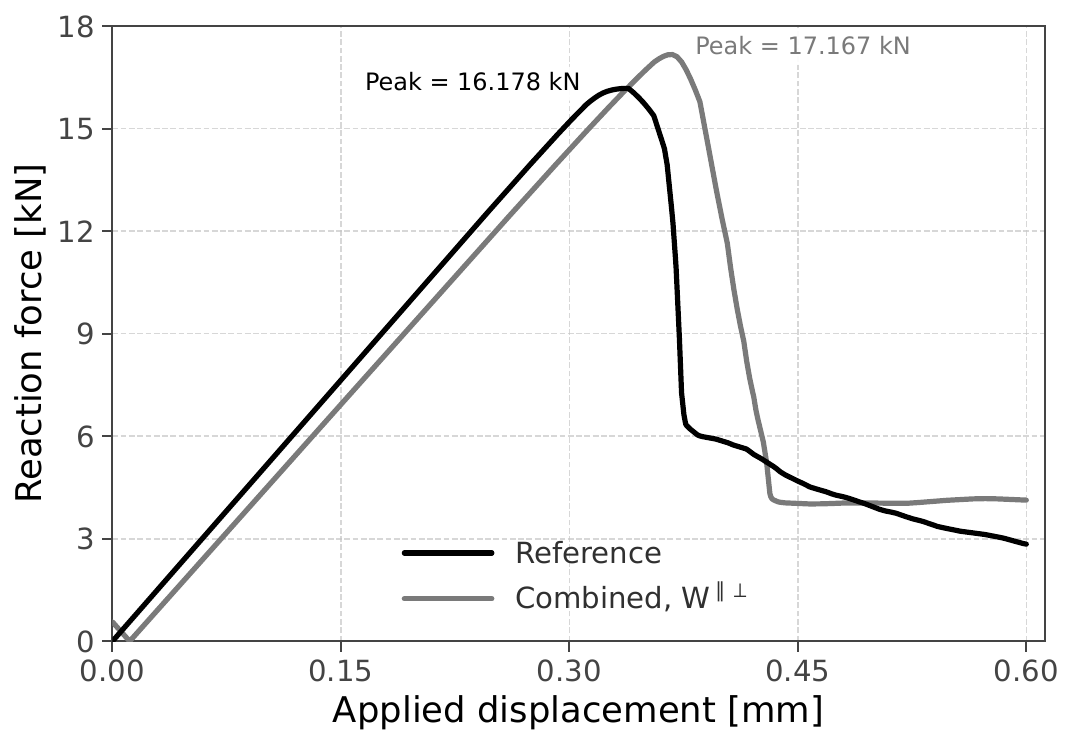}
    \caption{\textsf{Problem \#2: Load--displacement response.}
    Reaction force versus prescribed displacement for the residual-free reference \(\mathsf{R}\) and the combined weld-induced residual state \(\mathsf{W}^{\parallel\perp}\).}
    \label{Fig09:Residual_P2_L_panel_PD}
\end{figure}

\textbf{Figure~\ref{Fig09:Residual_P2_L_panel_PD}} shows that the weld-induced state changes the global equilibrium path before and during fracture. This response should not itself be interpreted as a shielding measure: the reaction force contains the combined consequences of residual preload, elastic redistribution, and crack evolution. Its role here is to establish the structural consequence of the residual state; the fracture-specific contribution is identified configurationally below.

%--------------------------------------------------;
%  Figure 9: L-shaped load--displacement response  ;
%--------------------------------------------------;

\begin{figure}
    \centering
    \includegraphics[width=0.88\textwidth]
    {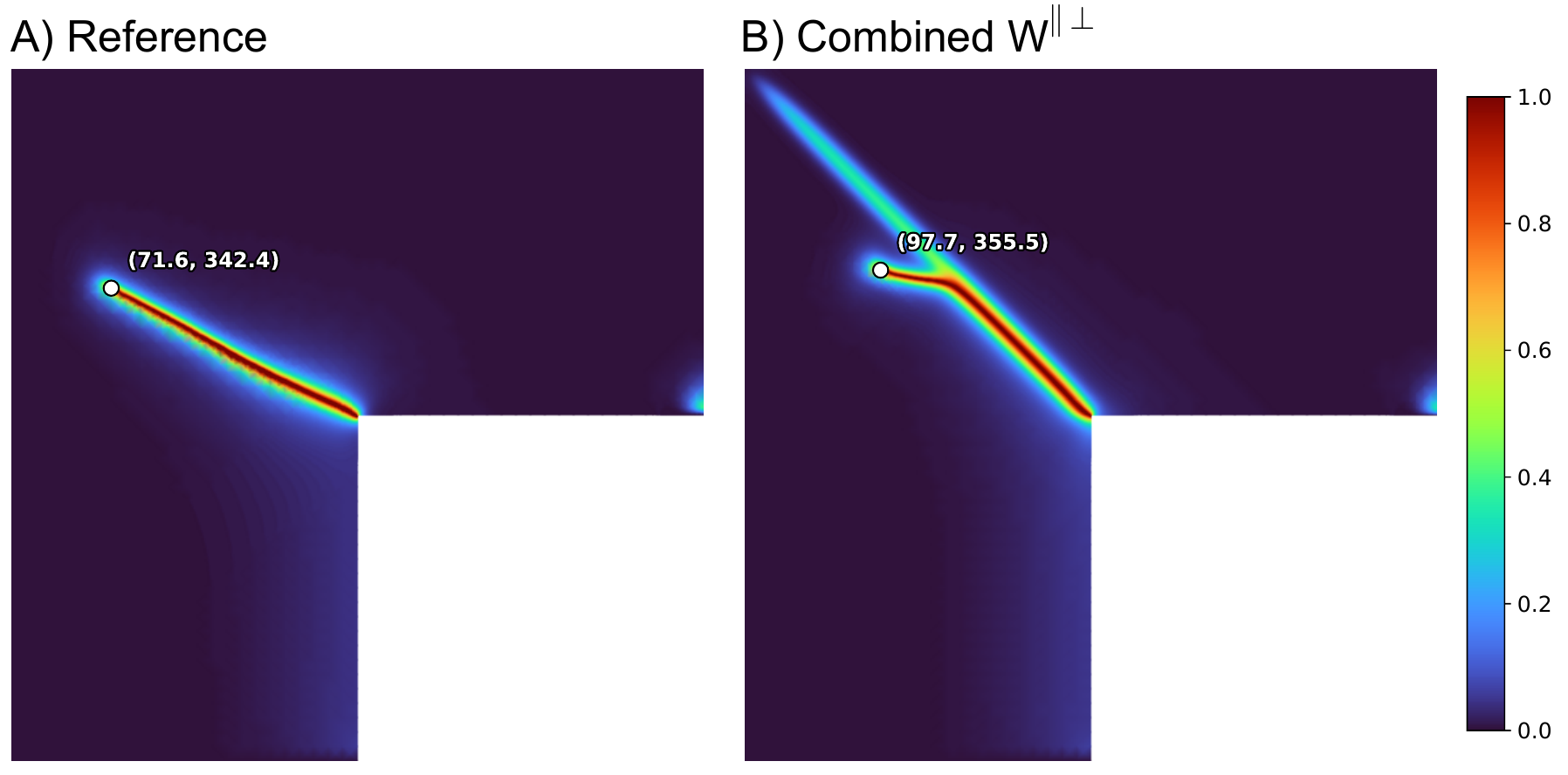}
    \caption{\textsf{Problem \#2: Phase-field response at a common applied displacement.} A) Residual-stress-free reference configuration $\mathsf{R}$. B) Combined residual-stress configuration $\mathsf{W}^{\parallel\perp}$. Both phase-field distributions are evaluated at the same prescribed displacement. The markers identify the corresponding crack-tip positions.}
    \label{Fig10:Residual_P2_L_panel_phase_field}
\end{figure}

\begin{figure}[htbp]
    \centering
    \includegraphics[width=0.7\textwidth]
    {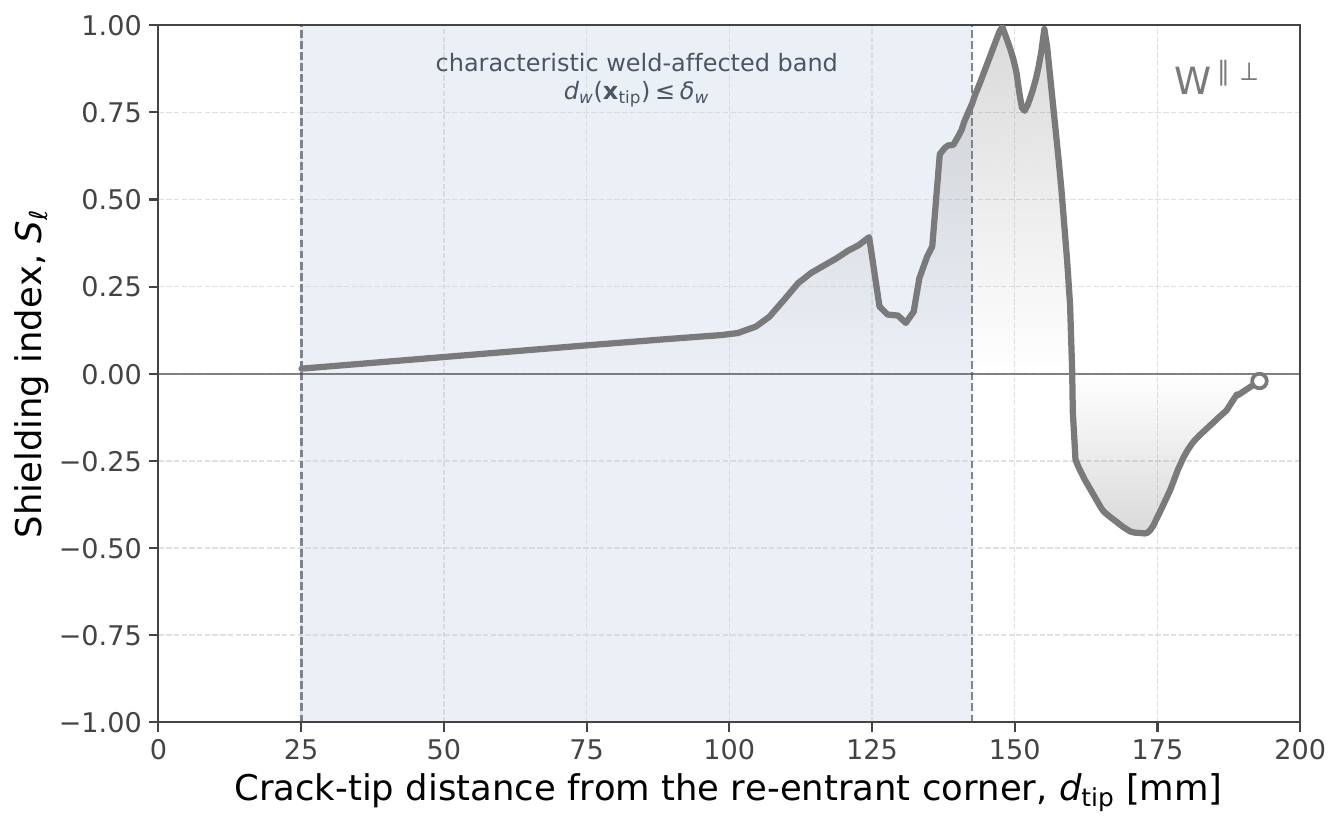}
    \caption{\textsf{Problem \#2: Evolution of the shielding index.}
    Shielding index \(S\) as a function of crack-tip distance from the
    re-entrant corner for the combined weld-induced residual state
    \(\mathsf{W}^{\parallel\perp}\). The shaded interval denotes the
    characteristic weld-affected region
    \(d_w(\mathbf{x}_{\mathrm{tip}})\leq\delta_w\).
    Negative values of \(S\) indicate shielding and positive values
    anti-shielding for the locally selected virtual crack extension.}
    \label{Fig11:Residual_P2_L_panel_configurational_comparison}
\end{figure}

At the common loading state in \textbf{Fig.~\ref{Fig10:Residual_P2_L_panel_phase_field}}, both cracks originate from the re-entrant corner but occupy different positions and possess different local directions. Since geometry, constitutive response, fracture resistance, and external loading are unchanged, the difference is produced by the equilibrated weld-induced residual state. The residual state therefore alters not only the extent of fracture, but also the local direction of crack advance selected by the evolving phase-field
solution.
%----------------------------------------------;
%  Figure 10: L-shaped phase-field comparison  ;
%----------------------------------------------;
The configurational character of this response is resolved in
\textbf{Fig.~\ref{Fig11:Residual_P2_L_panel_configurational_comparison}},
which traces the shielding index along the evolving crack path using the
crack-tip distance from the re-entrant corner as the progression variable.
Once the diffuse crack front is sufficiently resolved for the virtual-extension
field to be defined, \(S\) remains positive through most of the
characteristic weld-affected region and increases markedly as the crack
approaches its far side. The weld-induced residual state therefore raises the
configurational driving force over this portion of the crack path.

After further crack advance, \(S\) crosses zero and becomes negative.
The weld-induced residual state is predominantly anti-shielding as the crack
traverses the characteristic weld-affected region, whereas the residual
interaction changes sign after further crack advance. The classification is
therefore associated with the current crack state and prescribed local virtual
crack extension, rather than with the residual field in isolation.
%--------------------------------------------;
%  Figure 11: Shielding-index evolution      ;
%--------------------------------------------;

The two questions posed at the outset can therefore be answered directly.
The weld-induced residual state alters both the global equilibrium path and
the evolving crack trajectory, thereby answering Q3. More importantly, the
continuous evolution of \(S\) answers Q4 by identifying where along
that trajectory the residual state assists or opposes the current virtual
crack extension. The positive interaction through much of the weld-affected
region is followed by a sign reversal after further crack advance, showing
that the configurational classification evolves with the crack state even
though the underlying residual-eigenstrain field is unchanged.

%================================================;
%  Subsection: Problem #3 (Three-point bending)  ;
%================================================;
\subsection{Problem \#3: Mid-span edge-notched beam under three-point bending}
\label{Subsec:Residual_Problem_3_Three_point_bending}

The mid-span edge-notched beam serves two purposes. First, it provides a controlled nominally mode-I fracture problem that complements the mixed-mode L-shaped panel. Symmetry fixes the expected crack-initiation site and removes any prescribed lateral bias, while the phase-field solution determines the subsequent crack evolution. The configuration therefore permits a direct comparison among the residual-stress interaction, crack-initiation load, peak reaction, and load--displacement response \citep{MieheHofackerWelschinger2010,AmbatiGerasimovDeLorenzis2015}.

Second, the problem translates the composite mechanisms discussed in Section~\ref{Sec:S1_Residual_Intro} into a controlled residual-stress experiment. Motivated by the use of embedded secondary phases and interlayers to modify fracture behavior in fiber-reinforced composites \citep{TuricekKamalaNakshatralaHaikalPatrick2025}, a finite embedded region is represented through a smooth process-mismatch eigenstrain. The beam is treated as a homogenized effective composite, and the stiffness, fracture resistance, and interface properties of the embedded region are held fixed so that only the residual-stress contribution is examined. Cases with greater and smaller free contraction at the same location isolate the effect of mismatch sign, whereas a shifted case isolates the effect of spatial overlap with the advancing crack. Mechanical equilibration converts each prescribed eigenstrain into the self-equilibrated residual state used in the subsequent fracture calculation.

These features motivate the questions addressed by the present example:
\begin{quote}
    \emph{[Q5] How does a localized inclusion-induced residual state alter the global response and nominally mode-I crack propagation of a notched composite beam under three-point bending?}
\end{quote}

\begin{quote}
    \emph{[Q6] Does the configurational interaction distinguish the effects of
    mismatch sign and spatial placement as the crack approaches and traverses
    the embedded region?}
\end{quote}

The present problem represents the embedded region only through this effective mismatch eigenstrain. Let \(\mathbf{e}_{1}\) denote the longitudinal direction of the beam and let \(\mathbf{e}_{2}\) denote its transverse direction. The signed process mismatch in either material direction may be written as
\begin{equation}
    \varepsilon_{\beta}^{\star}
    = \left(\alpha_{\beta}^{\mathrm{I}} - \alpha_{\beta}^{\mathrm{H}} \right)
    \left(\vartheta_{\mathrm{s}} - \vartheta_{\mathrm{p}} \right)
    + \Delta\varepsilon_{\beta}^{\mathrm{sh}}
    + \Delta\varepsilon_{\beta}^{\mathrm{tr}}
    \qquad \beta\in\{\parallel,\perp\}
    \label{Eqn:Composite_process_mismatch}
\end{equation}
where the superscripts \(\mathrm{I}\) and \(\mathrm{H}\) identify the embedded region and surrounding host, respectively; \(\vartheta_{\mathrm{p}}\) and \(\vartheta_{\mathrm{s}}\) are the processing and service temperatures; and \(\Delta\varepsilon_{\beta}^{\mathrm{sh}}\) and \(\Delta\varepsilon_{\beta}^{\mathrm{tr}}\) denote differential shrinkage and transformation strains. Under the convention adopted in Section~\ref{Sec:Residual_Phase_field_model}, \(\varepsilon_{\beta}^{\star}<0\) means that the embedded region undergoes greater free contraction than the surrounding composite, whereas \(\varepsilon_{\beta}^{\star}>0\) represents smaller contraction or an effective expansion relative to the host.

Let \(a_{0}\) denote the notch length and define two inclusion centers on the nominal crack path by
\begin{equation}
    \label{Eqn:Composite_inclusion_centers}
    \mathbf{x}_{\mathrm{N}}
    =
    \frac{L}{2}\widehat{\mathbf{e}}_{1}
    +
    \left(a_{0}+d_{\mathrm{N}}\right)\widehat{\mathbf{e}}_{2} 
    \qquad
    \mathbf{x}_{\mathrm{S}}
    =
    \frac{L}{2}\widehat{\mathbf{e}}_{1}
    +
    \left(a_{0}+d_{\mathrm{S}}\right)\widehat{\mathbf{e}}_{2}
    \qquad
    0<d_{\mathrm{N}}<d_{\mathrm{S}}
\end{equation}
where \(\mathbf{x}_{\mathrm{N}}\) lies near the notch tip and \(\mathbf{x}_{\mathrm{S}}\) is shifted farther along the nominal crack path. For \(q\in\{\mathrm{N},\mathrm{S}\}\), introduce the local coordinates
\begin{alignat}{2}
    s_{q}(\mathbf{x})
    &:=
    \left(
        \mathbf{x}-\mathbf{x}_{q}
    \right)\mathbin{\bullet}\widehat{\mathbf{e}}_{1}
    \\
    \rho_{q}(\mathbf{x})
    &:=
    \left(
        \mathbf{x}-\mathbf{x}_{q}
    \right)\mathbin{\bullet}\widehat{\mathbf{e}}_{2}
\end{alignat}
and the smooth localization function
\begin{equation}
    f_{q}(\mathbf{x})
    :=
    \exp\!\left[
        -
        \left(
            \frac{2s_{q}(\mathbf{x})}{L_{\mathrm{I}}}
        \right)^{4}
        -
        \left(
            \frac{\rho_{q}(\mathbf{x})}{\delta_{\mathrm{I}}}
        \right)^{2}
    \right]
    \label{Eqn:Composite_inclusion_localization}
\end{equation}
where \(L_{\mathrm{I}}\) specifies the longitudinal extent of the embedded region and \(\delta_{\mathrm{I}}\) controls its transverse thickness. This super-Gaussian representation gives a nearly uniform central region while allowing the eigenstrain to decay smoothly into the surrounding composite.

Let \(\varepsilon_{0}>0\) denote the reference mismatch magnitude and let \(\kappa_{\mathrm{I}}>0\) describe the ratio between transverse and longitudinal mismatch. Define
\begin{equation}
    \mathbf{M}_{\mathrm{I}}
    :=
    \widehat{\mathbf{e}}_{1}\otimes\widehat{\mathbf{e}}_{1}
    +
    \kappa_{\mathrm{I}}\,
    \widehat{\mathbf{e}}_{2}\otimes\widehat{\mathbf{e}}_{2}
    \label{Eqn:Composite_mismatch_tensor}
\end{equation}
The following four cases are considered:
\begin{subequations}
    \label{Eqn:Composite_eigenstrain_cases}
    \begin{alignat}{3}
        \mathcal{C}_{0}:
        \qquad&
        \bm{\mathcal E}^{0}(\mathbf{x})
        =
        \mathbf{0}
        &&
        \quad\text{residual-free reference}
        \\
        \mathcal{C}_{\mathrm{N}}^{-}:
        \qquad&
        \bm{\mathcal E}^{\mathrm{N}-}(\mathbf{x})
        =
        -\varepsilon_{0}
        f_{\mathrm{N}}(\mathbf{x})
        \mathbf{M}_{\mathrm{I}}
        &&
        \quad\text{near extra-shrinkage region}
        \\
        \mathcal{C}_{\mathrm{N}}^{+}:
        \qquad&
        \bm{\mathcal E}^{\mathrm{N}+}(\mathbf{x})
        =
        +\varepsilon_{0}
        f_{\mathrm{N}}(\mathbf{x})
        \mathbf{M}_{\mathrm{I}}
        &&
        \quad\text{near lower-shrinkage region}
        \\
        \mathcal{C}_{\mathrm{S}}^{-}:
        \qquad&
        \bm{\mathcal E}^{\mathrm{S}-}(\mathbf{x})
        =
        -\varepsilon_{0}
        f_{\mathrm{S}}(\mathbf{x})
        \mathbf{M}_{\mathrm{I}}
        &&
        \quad\text{shifted extra-shrinkage region}
    \end{alignat}
\end{subequations}

The two near-inclusion cases isolate the effect of reversing the signed process mismatch while keeping its magnitude, shape, and position fixed. The shifted case retains the same extra-shrinkage eigenstrain as \(\mathcal{C}_{\mathrm{N}}^{-}\) but places it farther ahead of the notch, thereby testing how the residual interaction changes as the crack-extension sensitivity field approaches and traverses the embedded region. Because every localization function remains symmetric about the beam mid-span, the residual eigenstrain introduces no prescribed lateral bias and the nominal crack extension remains mode I.

\begin{figure}
    \centering
    \includegraphics[width=0.65\linewidth]{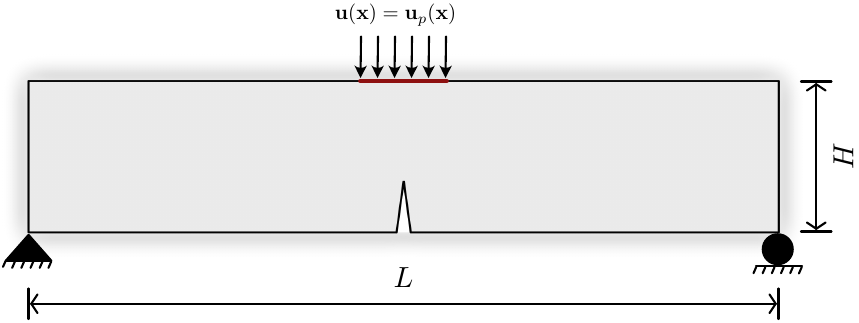}
    \caption{\textsf{Problem \#3: Mid-span edge-notched beam under three-point bending.} The beam has span \(L\), height \(H\), and a mid-span edge notch extending upward from the lower surface. The left support constrains both components of the externally induced displacement, whereas the right roller constrains only the vertical component and permits horizontal motion. A spatially uniform downward displacement, \(\mathbf{u}(\mathbf{x})=\mathbf{u}_{\mathrm{p}}(\mathbf{x})\), is prescribed on the finite loading segment centered on the upper surface; the horizontal displacement on this segment is left unconstrained. All remaining exterior boundaries are traction free. The symmetry of the geometry and loading produces a nominally mode-I crack extension from the notch, enabling a controlled assessment of how the residual interaction evolves as the crack traverses a nonuniform self-equilibrated residual field.}
    \label{Fig12:Residual_P3_Three_point_bending_BVP}
\end{figure}

The boundary-value problem for the three-point-bending specimen, including the geometry, support conditions, and applied displacement loading, is shown in \textbf{Fig.~\ref{Fig12:Residual_P3_Three_point_bending_BVP}}. The corresponding geometric and material parameters, together with the residual-eigenstrain configurations used in the calculations, are summarized in Table~\ref{Tab:Residual_P3_TPB}.

%======================================================
%  Problem #3: TPB model parameters and residual cases
%======================================================
\begin{table}[htbp]
\centering
\caption{\textsf{Problem \#3:} Geometry, material, phase-field, loading, and residual-eigenstrain parameters.}
\label{Tab:Residual_P3_TPB}

\footnotesize
\renewcommand{\arraystretch}{1.08}
\setlength{\tabcolsep}{5pt}

\begin{tabular}{@{}lll@{}}
\toprule
\textbf{Quantity} & \textbf{Symbol} & \textbf{Value} \\
\midrule

\multicolumn{3}{c}{\emph{Geometry and loading}} \\
\midrule

Beam length
& $L$
& $12.60\ \mathrm{mm}$ \\

Beam height
& $H$
& $2.80\ \mathrm{mm}$ \\

Thickness
& $B$
& $2.00\ \mathrm{mm}$ \\

Support span
& $L_{\mathrm s}$
& $11.20\ \mathrm{mm}$ \\

Support width
& $w_{\mathrm s}$
& $0.28\ \mathrm{mm}$ \\

Loading-segment width
& $w_{\mathrm p}$
& $0.28\ \mathrm{mm}$ \\

Notch length
& $a_0$
& $0.60\ \mathrm{mm}$ \\

Notch-mouth width
& $w_0$
& $0.05\ \mathrm{mm}$ \\

Maximum applied displacement
& $\bar{u}_{\max}$
& $0.060\ \mathrm{mm}$ \\

\midrule
\multicolumn{3}{c}{\emph{Material and phase-field model}} \\
\midrule

Young's modulus
& $E$
& $21.45\times10^{3}\ \mathrm{MPa}$ \\

Poisson's ratio
& $\nu$
& $0.11$ \\

Critical energy-release rate
& $G_c$
& $0.390\ \mathrm{N/mm}$ \\

Regularization length
& $\ell$
& $0.007\ \mathrm{mm}$ \\

Residual-stiffness parameter
& $\eta$
& $10^{-8}$ \\

Stress state
& ---
& Plane stress \\

Phase-field model
& ---
& AT2 with spectral split \\

\midrule
\multicolumn{3}{c}{\emph{Residual eigenstrain}} \\
\midrule

Reference case
& $\mathcal{C}_{0}$
& $\varepsilon^{\star}=0$ \\

Near contraction case
& $\mathcal{C}_{\mathrm N}^{-}$
& $\varepsilon^{\star}=-2.5\times10^{-3},
   \quad \mathbf{x}_{c}=(0,0.83)\ \mathrm{mm}$ \\

Far contraction case
& $\mathcal{C}_{\mathrm S}^{-}$
& $\varepsilon^{\star}=-2.5\times10^{-3},
   \quad \mathbf{x}_{c}=(0,1.18)\ \mathrm{mm}$ \\

Near expansion case
& $\mathcal{C}_{\mathrm N}^{+}$
& $\varepsilon^{\star}=+2.5\times10^{-3},
   \quad \mathbf{x}_{c}=(0,0.83)\ \mathrm{mm}$ \\

\midrule
\multicolumn{3}{c}{\emph{Boundary conditions}} \\
\midrule

Left support
& $x_2=0$
& $\mathbf{u}=\mathbf{0},
\quad
\left|x_1-\dfrac{L-L_{\mathrm s}}{2}\right|
\leq\dfrac{w_{\mathrm s}}{2}$ \\

Right support
& $x_2=0$
& $\mathbf{u}\bullet\widehat{\mathbf{e}}_2=0,
\quad
\left|x_1-\dfrac{L+L_{\mathrm s}}{2}\right|
\leq\dfrac{w_{\mathrm s}}{2}$ \\

Loading segment
& $x_2=H$
& $\mathbf{u}\bullet\widehat{\mathbf{e}}_2=-\bar{u},
\quad
\left|x_1-\dfrac{L}{2}\right|
\leq\dfrac{w_{\mathrm p}}{2}$ \\

Traction-free boundary
& Remaining $\partial\Omega$
& $\mathbf{T}\widehat{\mathbf{n}}=\mathbf{0}$ \\

Phase-field boundary
& $\partial\Omega$
& $\mathrm{grad}[\phi]\bullet\widehat{\mathbf{n}}=0$ \\

\bottomrule
\end{tabular}
\end{table}
%-----------------------------------------;
%  Figure 12: P3 Three-point bending BVP  ;
%-----------------------------------------;

%=======================================================;
%  Subsubsection: Fracture response and classification  ;
%-------------------------------------------------------;
\subsubsection{Fracture response and configurational classification}

The symmetry of the beam and of the prescribed mismatch fields restricts the fracture response to a nominally mode-I extension from the notch. The numerical experiment therefore separates two effects of the residual
state: its influence on the structural equilibrium path and its
configurational contribution to the same symmetry-selected crack extension.

\begin{figure}[htbp]
    \centering
    \includegraphics[width=0.6\textwidth]
    {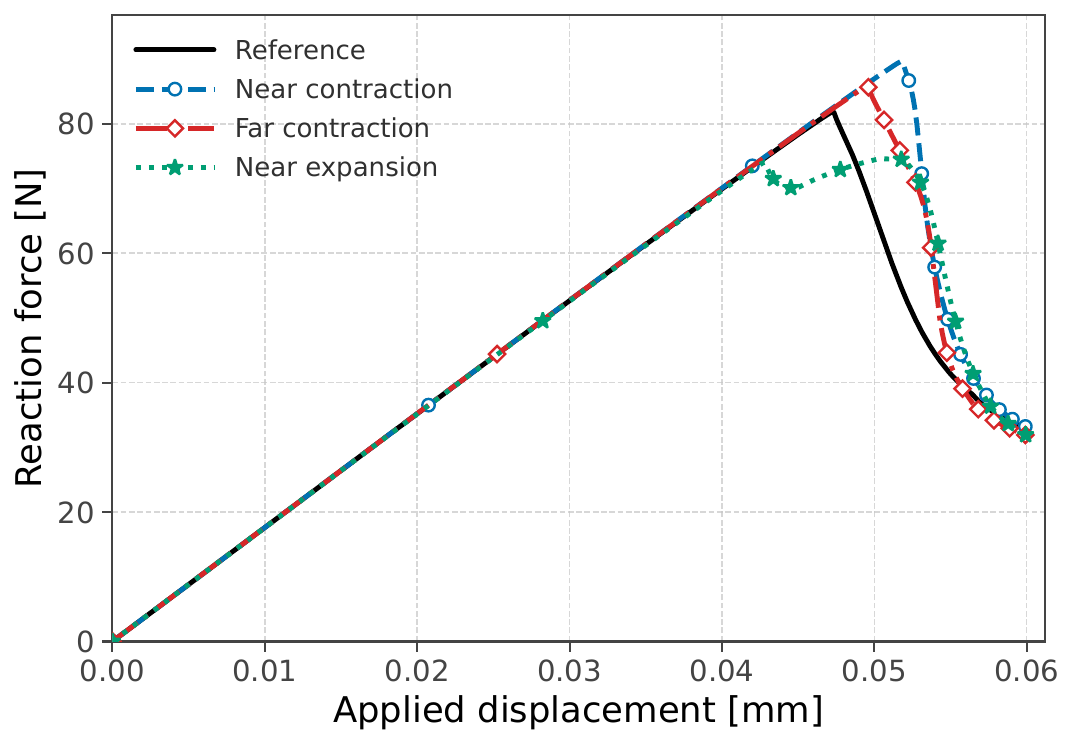}
    \caption{\textsf{Problem \#3: Load--displacement response.}
    Reaction force versus prescribed displacement for the residual-free
    reference, the near and far contraction states, and the near expansion
    state.}
    \label{Fig:Residual_TPB_PD}
\end{figure}

The nearly coincident initial branches in \textbf{Fig.~\ref{Fig:Residual_TPB_PD}} reflect the common elastic stiffness of the four problems. Their subsequent separation occurs with the development of fracture and therefore records the manner in which the equilibrated residual state modifies the energetic path followed under external loading. Contraction near the notch sustains the load-carrying response, whereas sign reversal changes that response qualitatively; translating the same contraction changes the stage at which its influence becomes pronounced. These curves establish the structural consequence of residual stress, but not its configurational sign.

%---------------------------------------------;
%  Figure 13: P3 Load--displacement response  ;
%---------------------------------------------;

\begin{figure}[h!]
    \centering
    \includegraphics[width=1.0\textwidth]
    {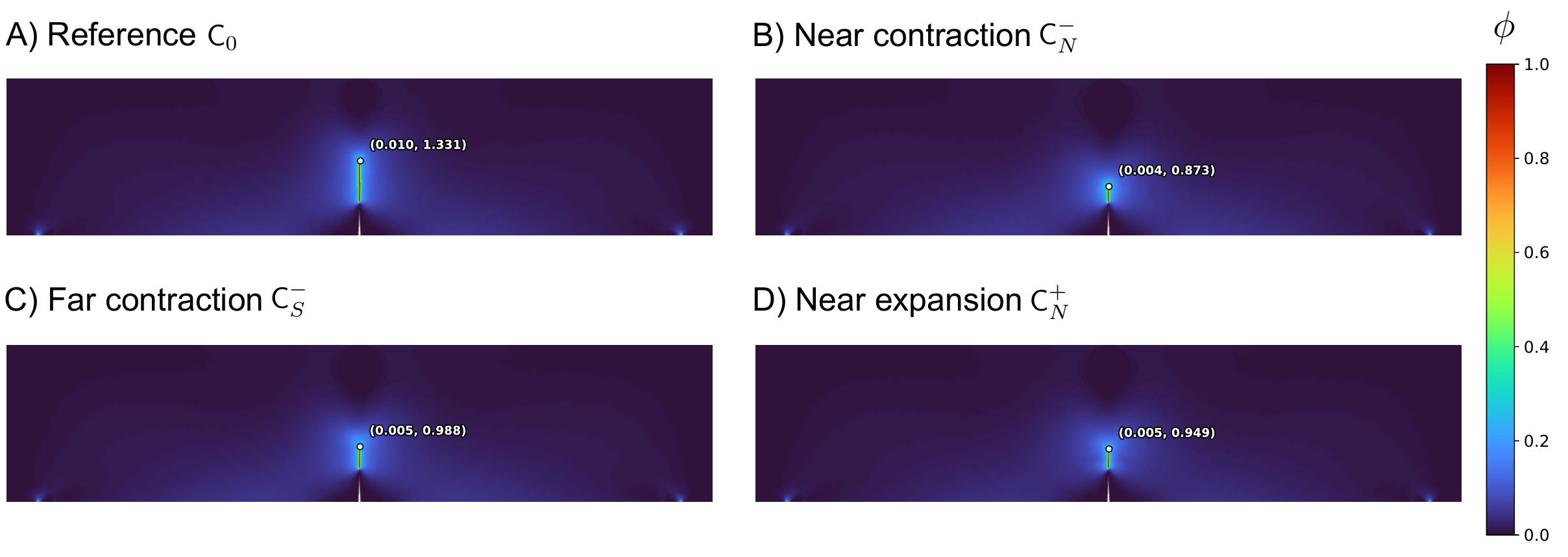}
    \caption{\textsf{Problem \#3: Phase-field response at a common applied displacement.} Phase-field distributions for the four cases shown, evaluated at the same prescribed displacement $\bar{u}=5.30\times10^{-2} \; \mathrm{mm}$. The markers indicate the corresponding crack-tip positions.}
    \label{Fig:Residual_TPB_phase_field}
\end{figure}

The phase fields in
\textbf{Fig.~\ref{Fig:Residual_TPB_phase_field}}
remain confined to the mid-span ligament. The residual states therefore alter
the extent of fracture without introducing a competing propagation direction.
The same symmetry-selected crack extension is examined in every case, while
the crack fronts occupy different positions as a consequence of their
different residual-stress-modified fracture histories.

%-----------------------------;
%  Figure 14: P3 Phase field  ;
%-----------------------------;

\begin{figure}[htbp]
    \centering
    \includegraphics[width=0.95\textwidth]
    {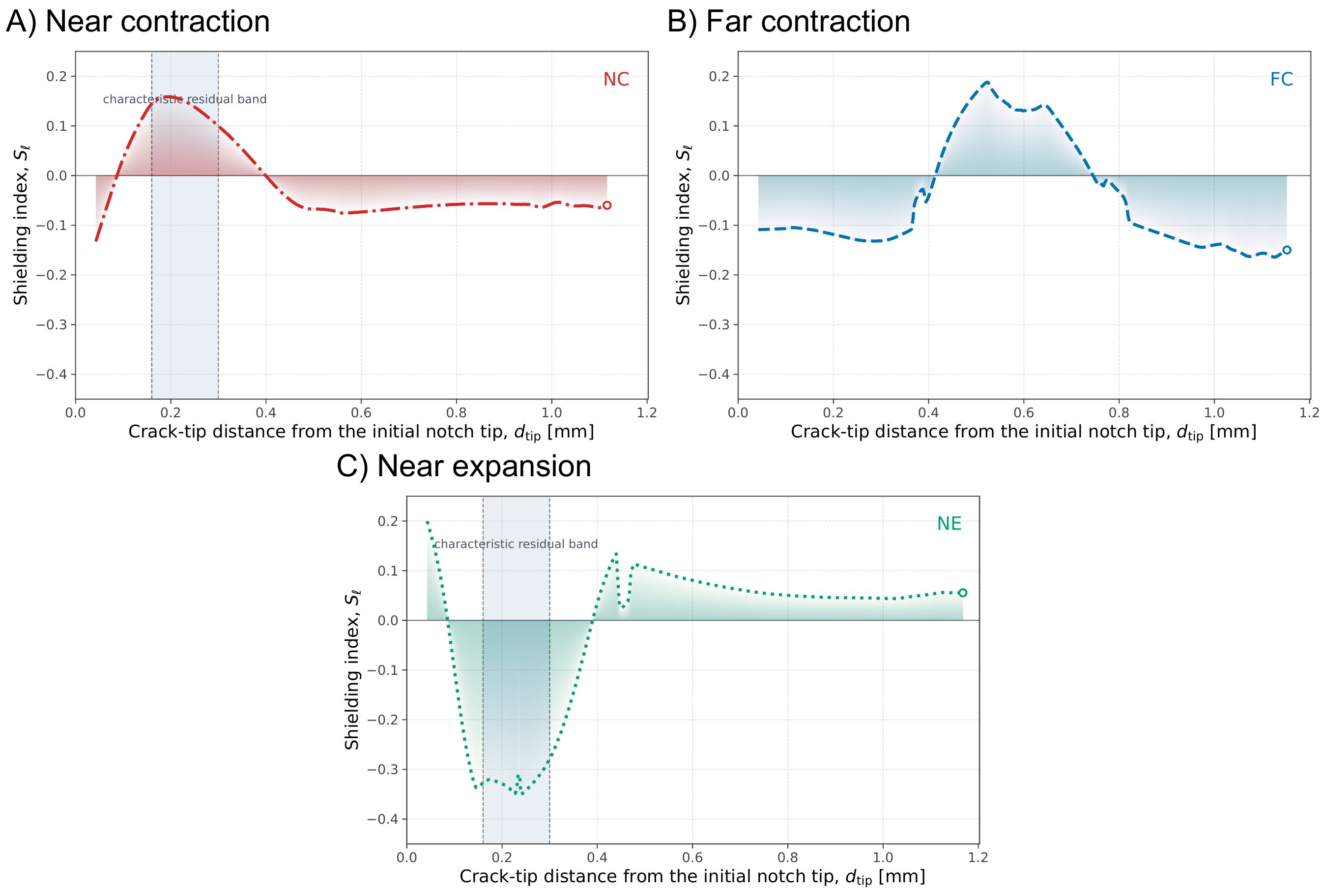}
    \caption{\textsf{Problem \#3: Evolution of the shielding index.}
    Shielding index \(S\) as a function of crack-tip distance from the
    initial notch for A) the near-contraction state
    \(\mathcal{C}_{\mathrm N}^{-}\), B) the far-contraction state
    \(\mathcal{C}_{\mathrm S}^{-}\), and C) the near-expansion state
    \(\mathcal{C}_{\mathrm N}^{+}\). The shaded intervals denote the
    characteristic residual regions. Negative values of \(S\) indicate
    shielding and positive values anti-shielding for the symmetry-selected
    virtual crack extension.}
    \label{Fig:Residual_TPB_configurational_comparison}
\end{figure}

The configurational response is resolved in
\textbf{Fig.~\ref{Fig:Residual_TPB_configurational_comparison}},
which shows \(S\) as a function of crack-tip distance from the initial
notch. For the two near configurations, reversal of the prescribed mismatch
produces opposite interaction signs over the principal interval associated
with the near residual region. The near-contraction state
\(\mathcal{C}_{\mathrm N}^{-}\) becomes anti-shielding as the crack traverses
this region and returns to shielding after further advance, whereas the
near-expansion state \(\mathcal{C}_{\mathrm N}^{+}\) exhibits the opposite
classification over the same principal interaction interval.

Translation of the contraction field produces a different effect. For
\(\mathcal{C}_{\mathrm S}^{-}\), the principal positive interaction occurs at
a larger crack-tip distance than for
\(\mathcal{C}_{\mathrm N}^{-}\), consistent with the downstream placement of
the residual-eigenstrain region. The configurational interaction therefore
distinguishes mismatch reversal through its sign and spatial translation
through the crack position at which the dominant interaction occurs.

%--------------------------------------------;
%  Figure 15: Shielding-index evolution      ;
%--------------------------------------------;

The shielding index is a configurational quantity associated with the current
fracture state and prescribed virtual crack extension; it is neither a
cumulative fracture measure nor an intrinsic label of the eigenstrain field.
Accordingly, the crack length at a prescribed displacement need not be ordered
by the instantaneous value of \(S\), since the observed crack
configuration results from the preceding equilibrium and fracture evolution.

The two questions posed at the outset can therefore be answered directly.
The localized residual states alter the global load--displacement response
and the extent of nominally mode-I fracture while preserving the
symmetry-selected crack path, thereby answering Q5. The evolution of
\(S\) answers Q6: reversal of the near-field mismatch produces
opposite configurational classifications over the principal interaction
interval associated with the same residual region, whereas translation of
the contraction field shifts that interaction to a larger crack-tip
distance. Thus, mismatch sign controls the sign of the local residual
interaction, while spatial placement controls where along the advancing
crack that interaction becomes dominant.
%*********************************************;
%                                             ;
%  NAME                                       ;
%    S6_Residual_Conclusions.tex              ;
%                                             ;
%*********************************************;
\section{CONCLUSIONS}
\label{Sec:Residual_Conclusions}

This work establishes a configurational phase-field framework for determining whether a self-equilibrated residual-stress field shields, neutralizes, or anti-shields a selected crack extension. The principal contributions are:
%---------------------------------------;
%  Enumerate: Principal contributions  ;
%---------------------------------------;
\begin{enumerate}
    \item[\textbf{C1.}] \textbf{Energetic decomposition of crack driving.}
    A diffuse virtual crack-extension construction separates the phase-field crack-driving force into external-loading and residual-stress contributions.
    %%%
    \item[\textbf{C2.}] \textbf{A computable shielding index.}
    The residual contribution defines an interaction functional whose normalized form classifies a selected crack extension as shielding, neutral, or anti-shielding.
    %%%
    \item[\textbf{C3.}] \textbf{A configurational interpretation of shielding.}
    Shielding is governed by the spatial interaction between the self-equilibrated residual field and the crack-extension sensitivity field, rather than by the local sign or magnitude of stress alone.
    %%%
    \item[\textbf{C4.}] \textbf{A mechanics-based design principle.}
    The framework recasts residual-stress design as a problem of placing self-equilibrated stress fields relative to likely crack extensions.
\end{enumerate}

The central physical implication is that compression is not intrinsically beneficial and tension is not intrinsically detrimental. A compressive region may contribute little to fracture resistance if it lies outside an energetically active crack-extension region, whereas the tensile compensation required by self-equilibration may promote anti-shielding when it overlaps regions that strongly contribute to energy release. Residual-stress effectiveness is therefore controlled by where the stress field is placed relative to the crack extension under consideration.

The framework also has broader significance for fracture analysis in heterogeneous materials. By isolating the residual-stress contribution to crack driving, it could facilitate distinguishing deterministic residual-stress effects from other sources of fracture variability when interpreting differences between numerical predictions and experimental observations. Such variability may arise from microcracks, tow waviness, voids, interface imperfections, and other microstructural heterogeneities that influence fracture independently of the residual field.

A natural next step is to move from classification to design. The key inverse problem is to determine what self-equilibrated residual-stress distribution most effectively suppresses a prescribed crack extension. Extending this idea to evolving or competing crack paths would provide a direct route toward residual-stress architectures designed for fracture resistance. 

%=================================;
%  Include all appendix sections  ;
%---------------------------------;
\appendix 
%*********************************************;
%                                             ;
%  NAME                                       ;
%    APP_INNER_VARIATION.tex                  ;  
%                                             ;
%*********************************************;
\section{Inner Variation Induced By Material Diffeomorphisms}
\label{Sec:Residual_Inner_variation}

Inner variations arise from one-parameter families of diffeomorphisms that perturb the independent variable. In configurational mechanics, the independent variable represents the material coordinates, so these diffeomorphisms describe virtual rearrangements of material points within the reference configuration. They are therefore referred to as \emph{material diffeomorphisms}.

The associated calculus proceeds at two levels:
\begin{enumerate}
    \item \textbf{Field level.} The construction involves three steps:
    \begin{enumerate}
        \item \emph{Transport.} Fields are transported from the original domain to the perturbed domain, preserving their values at corresponding material points.
        \item \emph{Pullback.} The transported fields and their spatial derivatives are expressed in terms of the original material coordinates.
        \item \emph{Differentiation.} The pulled-back quantities are differentiated with respect to the perturbation parameter to determine their variations.
    \end{enumerate}
    \item \textbf{Functional level.} The construction likewise involves three steps:
    \begin{enumerate}
        \item \emph{Transport.} The transported fields are incorporated into the functional defined over the perturbed domain.
        \item \emph{Pullback.} The perturbed functional is expressed over the original domain, accounting for the transformations of field gradients and the integration measure.
        \item \emph{Differentiation.} The pulled-back functional is differentiated with respect to the perturbation parameter at zero to obtain its inner variation.
    \end{enumerate}
\end{enumerate}

The distinction between the two levels is fundamental: the pulled-back derivative characterizes the variation of an individual field or its spatial derivatives, whereas the inner variation measures the response of the functional as a whole. Both are induced by the same material diffeomorphism but act on different mathematical objects.

This appendix develops the associated calculus, beginning with the kinematics of material diffeomorphisms, followed by field transport and the evaluation of Eulerian and pulled-back derivatives, and culminating in the inner variation of an integral functional. 

%========================================;
%  Subsection: Material diffeomorphisms  ;
%========================================;
\subsection{Material diffeomorphisms and their kinematics}
\label{Subsec:Residual_Domain_diffeomorphisms}

Let \(a\in(-a_0,a_0)\) denote a scalar perturbation parameter. Consider a smooth one-parameter family of orientation-preserving diffeomorphisms
%----------------------------------;
%  Equation: One-parameter family  ;
%----------------------------------;
\begin{equation}
    \boldsymbol{\chi}_a:
    \Omega\rightarrow\Omega_a
    \qquad
    \mathbf{x}_a
    =
    \boldsymbol{\chi}_a(\mathbf{x})
    \qquad
    \boldsymbol{\chi}_0
    =
    \operatorname{id}_{\Omega}
    \label{Eqn:Residual_one_parameter_family}
\end{equation}
where \(\Omega_a:=\boldsymbol{\chi}_a(\Omega)\) is the perturbed domain, \(\mathbf{x}_a\in\Omega_a\) is the image of \(\mathbf{x}\in\Omega\), and \(\operatorname{id}_{\Omega}\) denotes the identity mapping on \(\Omega\). Unlike a physical deformation, \(\boldsymbol{\chi}_a\) represents a virtual rearrangement of material coordinates used to evaluate configurational variations.

The associated material-variation field, or infinitesimal generator, is defined by
%--------------------------------------;
%  Equation: Material variation field  ;
%--------------------------------------;
\begin{equation}
    \boldsymbol{\mathcal V}(\mathbf x)
    :=
    \left.
        \frac{\partial
        \boldsymbol{\chi}_a(\mathbf x)}
        {\partial a}
    \right|_{a=0}
    \label{Eqn:Residual_infinitesimal_generator}
\end{equation}
and is interpreted as a virtual configurational velocity field.\footnote{The term ``velocity'' refers to differentiation with respect to the virtual parameter \(a\), not physical time.} For the virtual crack-extension construction adopted here, \(a\) has units of length and \(\boldsymbol{\mathcal V}\) is dimensionless.

A sufficiently smooth family admits the first-order expansion
%---------------------------------;
%  Equation: Local map expansion  ;
%---------------------------------;
\begin{equation}
    \boldsymbol{\chi}_{a}(\mathbf x)
    =
    \mathbf x
    +
    a\boldsymbol{\mathcal V}(\mathbf x)
    +
    o(a)
    \qquad \text{as } a\rightarrow 0
    \label{Eqn:Residual_general_map_expansion}
\end{equation}
which characterizes the local perturbation to first order in \(a\).

%===============================================;
%  Subsubsection: Perturbation of the identity  ;
%===============================================;
\subsubsection{Perturbation of the identity}
\label{Subsec:Residual_Perturbation_identity}

Throughout this work, we adopt the exact perturbation of the identity
%------------------------------;
%  Equation: Perturbation map  ;
%------------------------------;
\begin{equation}
    \boldsymbol{\chi}_{a}(\mathbf x)
    :=
    \mathbf x
    +
    a\boldsymbol{\mathcal V}(\mathbf x)
    \label{Eqn:Residual_inner_map}
\end{equation}
with
%-----------------------------;
%  Equation: Compact support  ;
%-----------------------------;
\begin{equation}
    \boldsymbol{\mathcal V}
    \in
    \left[C_{c}^{1}(\Omega)\right]^{d}
    \label{Eqn:Residual_virtual_field_space}
\end{equation}
The compact support of \(\boldsymbol{\mathcal V}\) ensures that \(\boldsymbol{\chi}_{a}\) coincides with the identity near \(\partial\Omega\). For sufficiently small \(\lvert a\rvert\), the map is an orientation-preserving diffeomorphism of \(\Omega\) onto itself, so that
%--------------------------;
%  Equation: Fixed domain  ;
%--------------------------;
\begin{equation}
    \boldsymbol{\chi}_{a}(\Omega)
    =
    \Omega_{a}
    =
    \Omega
    \label{Eqn:Residual_fixed_external_domain}
\end{equation}
The gradient and Jacobian determinant of the material-perturbation map are
%-----------------------------------------;
%  Equation: Perturbation map kinematics  ;
%-----------------------------------------;
\begin{subequations}
\label{Eqn:Residual_perturbation_kinematics}
\begin{align}
    \mathbf G_a
    &:=
    \mathrm{grad}
    \big[
        \boldsymbol{\chi}_a
    \big]
    =
    \mathbf I
    +
    a\mathbf L
    \label{Eqn:Residual_perturbation_gradient}
    \\
    \mathbf L
    &:=
    \mathrm{grad}
    \big[
        \boldsymbol{\mathcal V}
    \big]
    \label{Eqn:Residual_virtual_gradient}
    \\
    J_a
    &:=
    \det
    \big[
        \mathbf G_a
    \big]
    >0
    \qquad \text{in }\Omega
    \label{Eqn:Residual_perturbation_jacobian}
\end{align}
\end{subequations}
Although \(\Omega_a=\Omega\), the Jacobian \(J_a\) need not equal unity pointwise and must therefore be retained when pulling integrals back to the reference domain.

For sufficiently small \(\lvert a\rvert\), the inverse perturbation gradient, its transpose, and the Jacobian determinant admit the first-order expansions
%----------------------------------;
%  Equation: Kinematic expansions  ;
%----------------------------------;
\begin{subequations}
\label{Eqn:Residual_kinematic_expansions}
\begin{align}
    \mathbf G_a^{-1}
    &=
    \mathbf I-a\mathbf L+o(a)
    \label{Eqn:Residual_inverse_gradient_expansion}
    \\
    \mathbf G_a^{-\mathsf T}
    &=
    \mathbf I-a\mathbf L^{\mathsf T}+o(a)
    \label{Eqn:Residual_inverse_transpose_expansion}
    \\
    J_a
    &=
    1
    +
    a\,\mathrm{div}
    \big[
        \boldsymbol{\mathcal V}
    \big]
    +o(a)
    \label{Eqn:Residual_jacobian_expansion}
\end{align}
\end{subequations}
The corresponding geometric derivatives at \(a=0\) are
%-----------------------------------;
%  Equation: Kinematic derivatives  ;
%-----------------------------------;
\begin{subequations}
\label{Eqn:Residual_kinematic_derivatives}
\begin{align}
    \left.
        \frac{\mathrm d\mathbf G_a}{\mathrm da}
    \right|_{a=0}
    &=
    \mathbf L
    \label{Eqn:Residual_gradient_derivative}
    \\
    \left.
        \frac{\mathrm d\mathbf G_a^{-1}}{\mathrm da}
    \right|_{a=0}
    &=
    -\mathbf L
    \label{Eqn:Residual_inverse_gradient_derivative}
    \\
    \left.
        \frac{\mathrm d\mathbf G_a^{-\mathsf T}}{\mathrm da}
    \right|_{a=0}
    &=
    -\mathbf L^{\mathsf T}
    \label{Eqn:Residual_inverse_transpose_derivative}
    \\
    \left.
        \frac{\mathrm dJ_a}{\mathrm da}
    \right|_{a=0}
    &=
    \operatorname{tr}[\mathbf L]
    =
    \mathrm{div}
    \big[
        \boldsymbol{\mathcal V}
    \big]
    \label{Eqn:Residual_jacobian_derivative}
\end{align}
\end{subequations}
These identities provide the geometric derivatives needed for the subsequent inner-variation analysis.

%==================================================================;
%  Subsection: Transport, pullback, and differentiation of fields  ;
%==================================================================;
\subsection{Transport, pullback, and differentiation of fields}
\label{Subsec:Residual_Field_transport}

We establish the transport and pullback relations for scalar and vector fields and their spatial derivatives. 

For a scalar-, vector-, or tensor-valued quantity \(\mathsf A_a\) defined on \(\Omega_a\), the derivative of its composition pullback is denoted by
%------------------------------------------;
%  Equation: Pullback derivative notation  ;
%------------------------------------------;
\begin{equation}
    \delta_{\boldsymbol{\mathcal V}}^{\mathrm P}\mathsf A
    :=
    \left.
        \frac{\mathrm d}{\mathrm da}
        \left(
            \mathsf A_a\circ\boldsymbol{\chi}_a
        \right)
    \right|_{a=0}
    \qquad \text{with} \qquad 
    \mathsf A=\mathsf A_0
    \label{Eqn:Residual_pullback_derivative_definition}
\end{equation}
The superscript \(\mathrm P\) distinguishes this pulled-back derivative from two other concepts introduced later: the Eulerian derivative of a field at fixed coordinates and the inner variation of a functional.

%================================;
%  Subsubsection: Scalar fields  ;
%================================;
\subsubsection{Scalar fields and their gradients}
\label{Subsubsec:Residual_Scalar_field_transport}

Let \(\phi:\Omega\rightarrow\mathbb R\) be a scalar field. Its transported counterpart \(\phi_a:\Omega_a\rightarrow\mathbb R\) satisfies
%------------------------------------;
%  Equation: Scalar-field transport  ;
%------------------------------------;
\begin{equation}
    \phi_a
    \circ
    \boldsymbol{\chi}_a
    =
    \phi
    \qquad
    \phi_a
    =
    \phi
    \circ
    \boldsymbol{\chi}_a^{-1}
    \label{Eqn:Residual_phase_field_transport}
\end{equation}
Thus, \(\phi_a(\mathbf x_a)=\phi(\mathbf x)\) at corresponding material points. The composition pullback is
%-----------------------------------;
%  Equation: Scalar-field pullback  ;
%-----------------------------------;
\begin{equation}
    \widehat{\phi}_a
    :=
    \phi_a
    \circ
    \boldsymbol{\chi}_a
    =
    \phi
    \label{Eqn:Residual_scalar_field_pullback}
\end{equation}
Let \(\mathrm{grad}\) and \(\mathrm{grad}_a\) denote differentiation with respect to \(\mathbf x\) and \(\mathbf x_a\), respectively, and define
%------------------------------;
%  Equation: Scalar gradients  ;
%------------------------------;
\begin{subequations}
\label{Eqn:Residual_scalar_gradients}
\begin{align}
    \mathbf g
    &:=
    \mathrm{grad}[\phi]
    &&\text{in }\Omega
    \label{Eqn:Residual_original_scalar_gradient}
    \\
    \mathbf g_a
    &:=
    \mathrm{grad}_a[\phi_a]
    &&\text{in }\Omega_a
    \label{Eqn:Residual_perturbed_scalar_gradient}
\end{align}
\end{subequations}
Applying the chain rule to Eq.~\eqref{Eqn:Residual_phase_field_transport} gives
%-------------------------------;
%  Equation: Scalar chain rule  ;
%-------------------------------;
\begin{equation}
    \mathbf g
    =
    \mathbf G_a^{\mathsf T}
    \left(
        \mathbf g_a
        \circ
        \boldsymbol{\chi}_a
    \right)
    \label{Eqn:Residual_scalar_chain_rule}
\end{equation}
Hence, the composition pullback of the perturbed spatial gradient is
%--------------------------------------------;
%  Equation: Scalar-gradient representation  ;
%--------------------------------------------;
\begin{equation}
    \widehat{\mathbf g}_a
    :=
    \mathbf g_a
    \circ
    \boldsymbol{\chi}_a
    =
    \mathbf G_a^{-\mathsf T}
    \mathbf g
    \label{Eqn:Residual_phase_field_gradient_transport}
\end{equation}
Differentiating the pullback relations (i.e., Eqs.~\eqref{Eqn:Residual_phase_field_transport} and \eqref{Eqn:Residual_phase_field_gradient_transport}) at \(a=0\) yields
%-----------------------------------------;
%  Equation: Scalar pullback derivatives  ;
%-----------------------------------------;
\begin{subequations}
\label{Eqn:Residual_scalar_pullback_derivatives}
\begin{align}
    \delta_{\boldsymbol{\mathcal V}}^{\mathrm P}\phi
    &=
    \left.
        \frac{\mathrm d\widehat{\phi}_a}{\mathrm da}
    \right|_{a=0}
    =
    0
    \label{Eqn:Residual_scalar_field_pullback_derivative}
    \\
    \delta_{\boldsymbol{\mathcal V}}^{\mathrm P}\mathbf g
    &=
    \left.
        \frac{\mathrm d\widehat{\mathbf g}_a}{\mathrm da}
    \right|_{a=0}
    =
    \left.
        \frac{\mathrm d\mathbf G_a^{-\mathsf T}}
        {\mathrm da}
    \right|_{a=0}
    \mathbf g
    =
    -\mathbf L^{\mathsf T}\mathbf g
    \label{Eqn:Residual_scalar_gradient_pullback_derivative}
\end{align}
\end{subequations}
Thus, the pulled-back primitive field is invariant, while the composition pullback of its spatial gradient generally varies with \(a\).

%=======================================;
%  Subsubsection: Vector-valued fields  ;
%=======================================;
\subsubsection{Vector fields, gradients, and divergences}
\label{Subsubsec:Residual_Vector_field_transport}

Let \(\mathbf q:\Omega\rightarrow\mathbb R^d\) be a vector field whose components are transported as scalar fields. Its transported counterpart \(\mathbf q_a:\Omega_a\rightarrow\mathbb R^d\) satisfies
%------------------------------;
%  Equation: Vector transport  ;
%------------------------------;
\begin{equation}
    \mathbf q_a
    \circ
    \boldsymbol{\chi}_a
    =
    \mathbf q
    \label{Eqn:Residual_field_transport}
\end{equation}
The corresponding composition pullback is
%-----------------------------------;
%  Equation: Vector-field pullback  ;
%-----------------------------------;
\begin{equation}
    \widehat{\mathbf q}_a
    :=
    \mathbf q_a
    \circ
    \boldsymbol{\chi}_a
    =
    \mathbf q
    \label{Eqn:Residual_vector_field_pullback}
\end{equation}
Define the original and perturbed vector-field gradients by
%------------------------------------;
%  Equation: Vector-field gradients  ;
%------------------------------------;
\begin{subequations}
\label{Eqn:Residual_vector_gradients}
\begin{align}
    \mathbf H
    &:=
    \mathrm{grad}[\mathbf q]
    &&\text{in }\Omega
    \label{Eqn:Residual_original_vector_gradient}
    \\
    \mathbf H_a
    &:=
    \mathrm{grad}_a[\mathbf q_a]
    &&\text{in }\Omega_a
    \label{Eqn:Residual_perturbed_vector_gradient}
\end{align}
\end{subequations}
The chain rule gives
%-------------------------------;
%  Equation: Vector chain rule  ;
%-------------------------------;
\begin{equation}
    \mathbf H
    =
    \left(
        \mathbf H_a
        \circ
        \boldsymbol{\chi}_a
    \right)
    \mathbf G_a
    \label{Eqn:Residual_vector_chain_rule}
\end{equation}
Hence, the composition pullback of the perturbed gradient is
%--------------------------------------------;
%  Equation: Vector-gradient representation  ;
%--------------------------------------------;
\begin{equation}
    \widehat{\mathbf H}_a
    :=
    \mathbf H_a
    \circ
    \boldsymbol{\chi}_a
    =
    \mathbf H
    \mathbf G_a^{-1}
    \label{Eqn:Residual_field_gradient_transport}
\end{equation}
The original and perturbed divergences are
%--------------------------------;
%  Equation: Vector divergences  ;
%--------------------------------;
\begin{subequations}
\label{Eqn:Residual_vector_divergences}
\begin{align}
    \vartheta
    &:=
    \mathrm{div}[\mathbf q]
    =
    \operatorname{tr}[\mathbf H]
    &&\text{in }\Omega
    \label{Eqn:Residual_original_vector_divergence}
    \\
    \vartheta_a
    &:=
    \mathrm{div}_a[\mathbf q_a]
    =
    \operatorname{tr}[\mathbf H_a]
    &&\text{in }\Omega_a
    \label{Eqn:Residual_perturbed_vector_divergence}
\end{align}
\end{subequations}
Their pullback follows from the gradient transformation:
%---------------------------------;
%  Equation: Divergence pullback  ;
%---------------------------------;
\begin{equation}
    \widehat{\vartheta}_a
    :=
    \vartheta_a
    \circ
    \boldsymbol{\chi}_a
    =
    \operatorname{tr}
    \left[
        \mathbf H
        \mathbf G_a^{-1}
    \right]
    \label{Eqn:Residual_field_divergence_transport}
\end{equation}
Differentiating at \(a=0\) gives
%-----------------------------------------;
%  Equation: Vector pullback derivatives  ;
%-----------------------------------------;
\begin{subequations}
\label{Eqn:Residual_vector_pullback_derivatives}
\begin{align}
    \delta_{\boldsymbol{\mathcal V}}^{\mathrm P}\mathbf q
    &=
    \left.
        \frac{\mathrm d\widehat{\mathbf q}_a}{\mathrm da}
    \right|_{a=0}
    =
    \mathbf 0
    \label{Eqn:Residual_vector_field_pullback_derivative}
    \\
    \delta_{\boldsymbol{\mathcal V}}^{\mathrm P}\mathbf H
    &=
    \left.
        \frac{\mathrm d\widehat{\mathbf H}_a}{\mathrm da}
    \right|_{a=0}
    =
    -\mathbf H\mathbf L
    \label{Eqn:Residual_vector_gradient_pullback_derivative}
    \\
    \delta_{\boldsymbol{\mathcal V}}^{\mathrm P}\vartheta
    &=
    \left.
        \frac{\mathrm d\widehat{\vartheta}_a}{\mathrm da}
    \right|_{a=0}
    =
    -
    \operatorname{tr}
    \left[
        \mathbf H\mathbf L
    \right]
    =
    -
    \mathbf H^{\mathsf T}
    \bullet
    \mathbf L
    \label{Eqn:Residual_divergence_pullback_derivative}
\end{align}
\end{subequations}

%=======================================;
%  Subsubsection: Eulerian derivatives  ;
%---------------------------------------;
\subsubsection{Eulerian and pulled-back derivatives}
\label{Subsubsec:Residual_Field_derivatives}

The Eulerian and pulled-back derivatives differ in how the material coordinates are treated during differentiation. The Eulerian derivative compares transported fields at a fixed coordinate location, whereas the pulled-back derivative follows corresponding material points through \(\boldsymbol{\chi}_a\).

Although \(\phi_a\) and \(\mathbf q_a\) are defined on the perturbed domain \(\Omega_a\), the compact-support condition ensures that \(\Omega_a=\Omega\). Their values can therefore be compared at the same coordinate \(\mathbf x\), held fixed as \(a\) varies. This fixed-coordinate comparison is distinct from evaluating the fields at the corresponding perturbed point \(\mathbf x_a=\boldsymbol{\chi}_a(\mathbf x)\).

For a transported quantity \(f_a\), with \(f=f_0\), the Eulerian derivative is defined by
%--------------------------------------------;
%  Equation: Eulerian derivative definition  ;
%--------------------------------------------;
\begin{equation}
    \delta_{\boldsymbol{\mathcal V}}^{\mathrm E}f(\mathbf x)
    :=
    \left.
        \frac{\partial f_a(\mathbf x)}{\partial a}
    \right|_{a=0}
    =
    \lim_{a\rightarrow0}
    \frac{
        f_a(\mathbf x)-f(\mathbf x)
    }{a}
    \label{Eqn:Residual_Eulerian_derivative_definition}
\end{equation}
Here, \(f_a(\mathbf x)\) denotes evaluation of the transported field at the fixed coordinate \(\mathbf x\), rather than at the corresponding point \(\boldsymbol{\chi}_a(\mathbf x)\).

Differentiating the scalar and vector transport relations at \(a=0\) gives
%----------------------------------;
%  Equation: Eulerian derivatives  ;
%----------------------------------;
\begin{subequations}
\label{Eqn:Residual_Eulerian_field_derivatives}
\begin{align}
    \delta_{\boldsymbol{\mathcal V}}^{\mathrm E}\phi
    &=
    -
    \mathrm{grad}[\phi]
    \bullet
    \boldsymbol{\mathcal V}
    \label{Eqn:Residual_scalar_Eulerian_derivative}
    \\
    \delta_{\boldsymbol{\mathcal V}}^{\mathrm E}\mathbf q
    &=
    -
    \mathrm{grad}[\mathbf q]
    \boldsymbol{\mathcal V}
    \label{Eqn:Residual_vector_Eulerian_derivative}
\end{align}
\end{subequations}
By contrast, the pulled-back derivative introduced in Eq.~\eqref{Eqn:Residual_pullback_derivative_definition} follows corresponding material points. For a transported quantity \(f_a\), the chain rule relates the two derivatives:
%-------------------------------------;
%  Equation: Derivative relationship  ;
%-------------------------------------;
\begin{equation}
    \delta_{\boldsymbol{\mathcal V}}^{\mathrm P}f
    =
    \delta_{\boldsymbol{\mathcal V}}^{\mathrm E}f
    +
    \mathrm{grad}[f]\,
    \boldsymbol{\mathcal V}
    \label{Eqn:Residual_general_derivative_relationship}
\end{equation}
Here, \(\mathrm{grad}[f]\boldsymbol{\mathcal V}\) denotes the directional derivative of \(f\) along \(\boldsymbol{\mathcal V}\). For a scalar field, it is understood as the inner product \(\mathrm{grad}[f]\bullet\boldsymbol{\mathcal V}\); for vector- and tensor-valued fields, the contraction is taken over the spatial derivative index. Under the prescribed transport, the pulled-back derivatives of the primitive fields vanish.

Applying Eq.~\eqref{Eqn:Residual_general_derivative_relationship} to the spatial gradients and divergence, together with their previously derived pulled-back derivatives, yields
%------------------------------------------;
%  Equation: Eulerian spatial derivatives  ;
%------------------------------------------;
\begin{subequations}
\label{Eqn:Residual_Eulerian_spatial_derivatives}
\begin{align}
    \delta_{\boldsymbol{\mathcal V}}^{\mathrm E}\mathbf g
    &=
    -
    \mathrm{grad}[\mathbf g]
    \boldsymbol{\mathcal V}
    -
    \mathbf L^{\mathsf T}\mathbf g
    \label{Eqn:Residual_scalar_gradient_Eulerian_derivative}
    \\
    \delta_{\boldsymbol{\mathcal V}}^{\mathrm E}\mathbf H
    &=
    -
    \mathrm{grad}[\mathbf H]
    \boldsymbol{\mathcal V}
    -
    \mathbf H\mathbf L
    \label{Eqn:Residual_vector_gradient_Eulerian_derivative}
    \\
    \delta_{\boldsymbol{\mathcal V}}^{\mathrm E}\vartheta
    &=
    -
    \mathrm{grad}[\vartheta]
    \bullet
    \boldsymbol{\mathcal V}
    -
    \operatorname{tr}
    \left[
        \mathbf H\mathbf L
    \right]
    \label{Eqn:Residual_divergence_Eulerian_derivative}
\end{align}
\end{subequations}
Here, \(\mathrm{grad}[\mathbf H]\boldsymbol{\mathcal V}\) denotes the directional derivative of \(\mathbf H\) along \(\boldsymbol{\mathcal V}\). The corresponding pulled-back derivatives are given in Eqs.~\eqref{Eqn:Residual_scalar_pullback_derivatives} and \eqref{Eqn:Residual_vector_pullback_derivatives}.

\begin{figure}
    \centering
    \includegraphics[
        width=1\linewidth
    ]{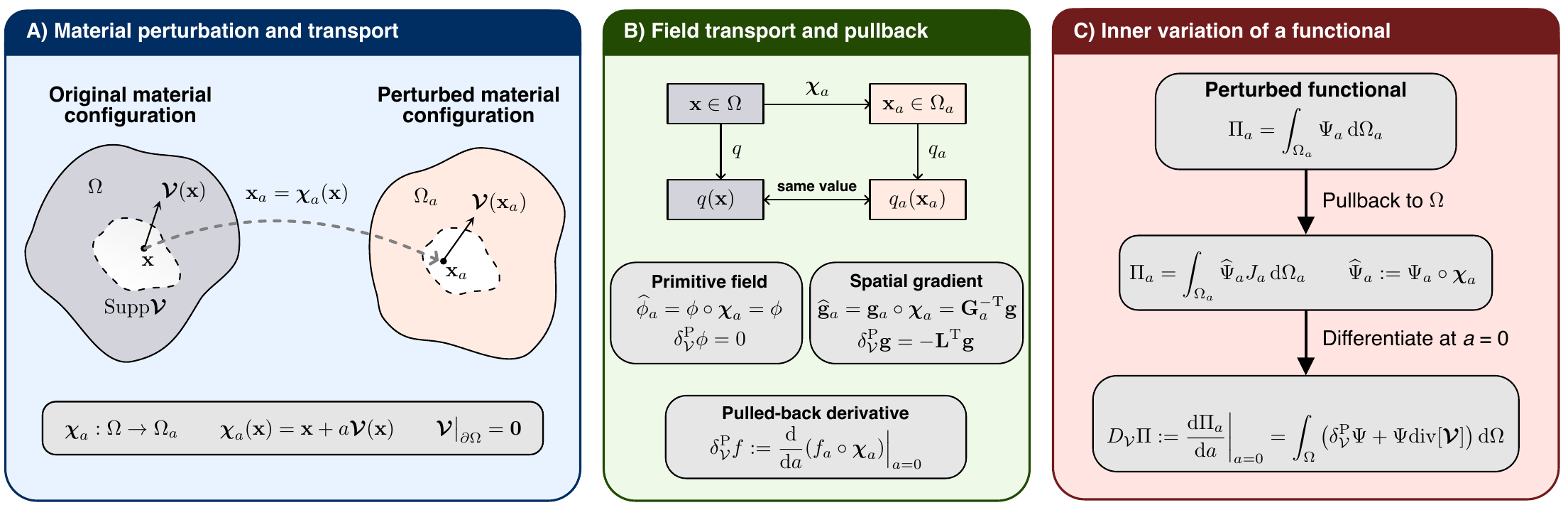}
    \caption{Schematic illustration of inner variations induced by material diffeomorphisms. (A) A compactly supported material perturbation virtually rearranges interior material points while preserving the external boundary. Transport preserves field values at corresponding points. (B) Pullback expresses transported quantities in the original material coordinates; differentiation yields the pulled-back field derivatives, which may be nonzero for spatial gradients even when the primitive fields are invariant. (C) At the functional level, the perturbed integral is pulled back to the reference domain and differentiated to obtain the inner variation, incorporating both the pulled-back density derivative and the Jacobian contribution.}
    \label{Fig:Appendix_inner_variation}
\end{figure}

The pulled-back derivatives enter the fixed-domain evaluation of the inner variation of a functional. The geometric interpretation of the material perturbation and field transport is illustrated in Fig.~\ref{Fig:Appendix_inner_variation}.

%-----------------------------------------------;
%  Figure: Material perturbation and transport  ;
%-----------------------------------------------;

%=====================================;
%  Subsection: Illustrative examples  ;
%=====================================;
\subsection{Illustrative examples}
Because pulled-back derivatives are less familiar in engineering mechanics, two illustrative examples are presented. The first considers a uniform translation, for which the Eulerian derivative is nonzero while the pulled-back derivatives of both the scalar field and its spatial gradient vanish. The second introduces a nonuniform material perturbation, demonstrating that the pulled-back derivative of the spatial gradient can be nonzero even though the scalar field remains invariant.

%============================;
%  Subsubsection: Example 1  ;
%----------------------------;
\subsubsection{Example 1: Uniform translation}
Consider the one-dimensional scalar field \(\phi(x)=x^2\) under the material perturbation \(\chi_a(x)=x+a\), generated by \(\mathcal V=1\). The transported field satisfies
%-------------------------------;
%  Equation: Transported field  ;
%-------------------------------;
\begin{equation}
    \phi_a\circ\chi_a=\phi
    \qquad
    \phi_a(x_a)=(x_a-a)^2
\end{equation}
The Eulerian derivative is evaluated at a fixed coordinate \(x\):
%---------------------------------;
%  Equation: Eulerian derivative  ;
%---------------------------------;
\begin{equation}
    \delta_{\mathcal V}^{\mathrm E}\phi
    =
    \left.
        \frac{\partial\phi_a(x)}
        {\partial a}
    \right|_{a=0}
    =
    -2x
\end{equation}
In contrast, the pulled-back field satisfies
%-------------------------------;
%  Equation: Pulled-back field  ;
%-------------------------------;
\begin{equation}
    \widehat{\phi}_a(x)
    =
    \phi_a(\chi_a(x))
    =
    \phi_a(x+a)
    =
    x^2
\end{equation}
Its derivative with respect to the perturbation parameter therefore vanishes:
%------------------------------------;
%  Equation: Pulled-back derivative  ;
%------------------------------------;
\begin{equation}
    \delta_{\mathcal V}^{\mathrm P}\phi
    =
    \left.
        \frac{\mathrm d\widehat{\phi}_a(x)}
        {\mathrm da}
    \right|_{a=0}
    =
    0
\end{equation}
The relationship between the two derivatives is verified directly:
%----------------------------------------------;
%  Equation: Relationship between derivatives  ;
%----------------------------------------------;
\begin{equation}
    \delta_{\mathcal V}^{\mathrm P}\phi
    =
    \delta_{\mathcal V}^{\mathrm E}\phi
    +
    \frac{\mathrm d\phi}{\mathrm dx}\mathcal V
    =
    -2x+2x
    =
    0
\end{equation}
Thus, the Eulerian derivative measures the change at a fixed coordinate, whereas the pulled-back derivative follows the corresponding material point.

We next consider the spatial gradient
\(g=\mathrm d\phi/\mathrm dx\), which, for the chosen field, reduces to \(g=2x\). The gradient of the transported field is
%--------------------------------;
%  Equation: Transported gradient  ;
%--------------------------------;
\begin{equation}
    g_a(x_a)
    :=
    \frac{\mathrm d\phi_a}{\mathrm dx_a}
    =
    2(x_a-a)
\end{equation}
Its composition pullback is
%--------------------------------;
%  Equation: Pulled-back gradient  ;
%--------------------------------;
\begin{equation}
    \widehat g_a(x)
    :=
    g_a(\chi_a(x))
    =
    2x
\end{equation}
Consequently,
%------------------------------------------;
%  Equation: Pulled-back gradient derivative ;
%------------------------------------------;
\begin{equation}
    \delta_{\mathcal V}^{\mathrm P}g
    =
    \left.
        \frac{\mathrm d\widehat g_a(x)}
        {\mathrm da}
    \right|_{a=0}
    =
    0
    =
    -Lg
\end{equation}
since \(L=\mathrm d\mathcal V/\mathrm dx=0\) for a uniform translation.

Thus, although the Eulerian derivative of the scalar field is nonzero, the pulled-back derivatives of both the scalar field and its spatial gradient vanish under uniform translation.

%============================;
%  Subsubsection: Example 2  ;
%----------------------------;
\subsubsection{Example 2: Nonuniform material perturbation}
Consider the same scalar field \(\phi(x)=x^2\), but now with
\begin{equation}
    \chi_a(x)
    = (1+a)x
\end{equation}
In this example, 
\begin{equation}
    \mathcal V(x)=x
    \qquad
    L = \frac{\mathrm{d}\mathcal{V}}{\mathrm{d}x} = 1
\end{equation}
The transported field is
\begin{equation}
    \phi_a(x_a)
    =
    \phi\big(\chi_a^{-1}(x_a)\big)
    =
    \frac{x_a^2}{(1+a)^2}
\end{equation}
The mapping is an orientation-preserving diffeomorphism for \(a>-1\), and the transport relation is exact. Evaluating the Eulerian and pulled-back derivatives at \(a=0\) gives
\begin{equation}
    \delta_{\mathcal V}^{\mathrm E}\phi
    =
    -2x^2
    \qquad
    \delta_{\mathcal V}^{\mathrm P}\phi
    =
    0
\end{equation}

We next consider the spatial gradient \(g=\mathrm d\phi/\mathrm dx\), which remains \(g=2x\) for the chosen scalar field. The gradient of the transported field is
\begin{equation}
    g_a(x_a)
    :=
    \frac{\mathrm d\phi_a}{\mathrm dx_a}
    =
    \frac{2x_a}{(1+a)^2}
\end{equation}
Its composition pullback is
\begin{equation}
    \widehat g_a(x)
    :=
    g_a(\chi_a(x))
    =
    \frac{2x}{1+a}
\end{equation}
Differentiating with respect to \(a\) at \(a=0\) gives
\begin{equation}
    \delta_{\mathcal V}^{\mathrm P}g
    =
    \left.
        \frac{\mathrm d\widehat g_a(x)}
        {\mathrm da}
    \right|_{a=0}
    =
    -2x
    =
    -Lg
\end{equation}
Thus, although the pulled-back scalar field remains invariant, the composition pullback of its spatial gradient varies under the nonuniform material perturbation.

Both examples use elementary mappings to illustrate the derivative concepts, although neither satisfies the compact-support condition imposed on the virtual crack-extension field in the fracture analysis.

%=========================================================;
%  Subsection: Inner variation of an integral functional  ;
%=========================================================;
\subsection{Inner variation of an integral functional}
\label{Subsec:Residual_IV_functional}

Having established the transport and pullback derivatives of fields, we now consider the inner variation of an integral functional. Let
%----------------------------------;
%  Equation: Perturbed functional  ;
%----------------------------------;
\begin{equation}
    \Pi_a
    =
    \int_{\Omega_a}
        \Psi_a
    \,\mathrm d\Omega_a
    \label{Eqn:Residual_perturbed_functional}
\end{equation}
where \(\Psi_a\) denotes the density evaluated using the transported fields and their spatial derivatives on \(\Omega_a\).

The composition pullback of the density is
%----------------------------------;
%  Equation: Pulled-back density   ;
%----------------------------------;
\begin{equation}
    \widehat{\Psi}_a
    :=
    \Psi_a
    \circ
    \boldsymbol{\chi}_a
    \label{Eqn:Residual_pulled_back_density}
\end{equation}
Using the change of variables
\(\mathbf x_a=\boldsymbol{\chi}_a(\mathbf x)\),
the functional becomes
%------------------------------------;
%  Equation: Pulled-back functional  ;
%------------------------------------;
\begin{equation}
    \Pi_a
    =
    \int_{\Omega}
        \widehat{\Psi}_a J_a
    \,\mathrm d\Omega
    \label{Eqn:Residual_pulled_back_functional}
\end{equation}
The inner variation of the functional induced by the material-variation field \(\boldsymbol{\mathcal V}\) is defined as the directional derivative
%-----------------------------;
%  Equation: Inner variation  ;
%-----------------------------;
\begin{align}
    D_{\boldsymbol{\mathcal V}}\Pi
    :=
    \left.
    \frac{\mathrm d\Pi_a}{\mathrm da}
    \right|_{a=0}
    \label{Eqn:Residual_inner_variation_definition}
\end{align}

%=========================================================;
%  Subsubsection: Inner variation of fracture functional  ;
%---------------------------------------------------------;
\subsubsection{Inner variation of the regularized fracture-energy functional}
\label{Subsubsec:APP_Inner_fracture_energy}

As an application of the preceding calculus, consider the regularized fracture-energy functional
\begin{equation}
    \Pi_{\ell}^{\mathrm{frac}}[\phi]
    =
    \int_{\Omega}
    G_c
    \left[
        \frac{w(\phi)}{\ell}
        +
        \frac{\ell}{2}
        \big\|
            \mathrm{grad}[\phi]
        \big\|^2
    \right]
    \,\mathrm{d}\Omega
    \label{Eqn:APP_Inner_fracture_functional}
\end{equation}
where \(0\leq\phi\leq1\), \(\ell>0\) is a spatially uniform regularization length, \(G_c\) is a positive, continuously differentiable toughness field, and \(w(\phi)\) specifies the local crack-density contribution.

Under material transport, the perturbed functional is
\begin{equation}
    \Pi_{\ell,a}^{\mathrm{frac}}
    =
    \int_{\Omega_a}
    G_{c,a}
    \left[
        \frac{w(\phi_a)}{\ell}
        +
        \frac{\ell}{2}
        \big\|
            \mathrm{grad}_a[\phi_a]
        \big\|^2
    \right]
    \,\mathrm{d}\Omega_a
    \label{Eqn:APP_Inner_perturbed_fracture_functional}
\end{equation}
We adopt the composition transport
\begin{equation}
    G_{c,a}
    \circ
    \boldsymbol{\chi}_a
    =
    G_c
    \label{Eqn:APP_Inner_toughness_transport}
\end{equation}
so that the toughness is fixed at corresponding material points. Using the field-transport relations and the change of variables, the functional pulls back to
\begin{equation}
    \Pi_{\ell,a}^{\mathrm{frac}}
    =
    \int_{\Omega}
    G_c
    \left[
        \frac{w(\phi)}{\ell}
        +
        \frac{\ell}{2}
        \left\|
            \mathbf G_a^{-\mathsf T}
            \mathrm{grad}[\phi]
        \right\|^2
    \right]
    J_a
    \,\mathrm{d}\Omega
    \label{eq:pulled_back_fracture_energy}
\end{equation}
Let \(\mathbf g:=\mathrm{grad}[\phi]\). The pulled-back derivative of the gradient is
\begin{equation}
    \delta_{\boldsymbol{\mathcal V}}^{\mathrm P}\mathbf g
    =
    -\mathbf L^{\mathsf T}\mathbf g
    \label{Eqn:APP_Inner_g_derivative}
\end{equation}
whereas the pulled-back derivatives of \(G_c\) and \(w(\phi)\) vanish under the prescribed transport. Consequently, the derivative of the pulled-back fracture-energy density is
\begin{equation}
    \delta_{\boldsymbol{\mathcal V}}^{\mathrm P}
    \psi_\ell^{\mathrm{frac}}
    =
    -
    G_c\ell\,
    \mathbf g
    \bullet
    \big(
        \mathbf L^{\mathsf T}\mathbf g
    \big)
    \label{Eqn:APP_Inner_fracture_density_derivative}
\end{equation}
The inner variation of the functional therefore follows from the general inner-variation formula:
\begin{equation}
\begin{aligned}
    D_{\boldsymbol{\mathcal V}}
    \Pi_\ell^{\mathrm{frac}}
    =
    \int_\Omega G_c
    \Bigg\{
        \left[
            \frac{w(\phi)}{\ell}
            +
            \frac{\ell}{2}\|\mathbf g\|^2
        \right]
        \mathrm{div}[\boldsymbol{\mathcal V}]
        -
        \ell\,
        \mathbf g\bullet
        \big(
            \mathbf L^{\mathsf T}\mathbf g
        \big)
    \Bigg\}
    \,\mathrm d\Omega
\end{aligned}
    \label{Eqn:APP_Inner_fracture_energy_derivative}
\end{equation}
To express this result in energy--momentum form, define
\begin{subequations}
\label{Eqn:APP_Inner_fracture_energy_momentum}
\begin{align}
    \psi_\ell^{\mathrm{frac}}
    &:=
    G_c
    \left[
        \frac{w(\phi)}{\ell}
        +
        \frac{\ell}{2}
        \|\mathbf g\|^2
    \right]
    \label{Eqn:APP_Inner_fracture_density}
    \\
    \mathbf P_\ell^{\mathrm{frac}}
    &:=
    \psi_\ell^{\mathrm{frac}}\mathbf I
    -
    G_c\ell\,
    \mathbf g\otimes\mathbf g
    \label{Eqn:APP_Inner_fracture_tensor}
\end{align}
\end{subequations}
Using
\(\mathbf I\bullet\mathbf L
=\mathrm{div}[\boldsymbol{\mathcal V}]\)
and
\((\mathbf g\otimes\mathbf g)\bullet\mathbf L
=\mathbf g\bullet(\mathbf L^{\mathsf T}\mathbf g)\),
the inner variation becomes
\begin{equation}
    \boxed{
        D_{\boldsymbol{\mathcal V}}
        \Pi_\ell^{\mathrm{frac}}
        =
        \int_\Omega
        \mathbf P_\ell^{\mathrm{frac}}
        \bullet
        \mathrm{grad}[\boldsymbol{\mathcal V}]
        \,\mathrm d\Omega
    }
    \label{Eqn:APP_Inner_fracture_tensor_form}
\end{equation}
For the AT2 choice \(w(\phi)=\phi^2/2\) and homogeneous toughness \(G_c=G_{c0}\), the tensor \(\mathbf P_\ell^{\mathrm{frac}}\) recovers the fracture-energy contribution to the energy--momentum tensor used in the main text. The derivation does not require the phase-field equilibrium equation.

\section{AT2 phase-field formulation}
\label{Sec:APP_Residual_Phase_field}

This appendix specifies the constitutive functions and incremental equations
completing Section~\ref{Sec:Residual_Phase_field_model}. The prescribed
eigenstrain enters through the elastic strain
\(\bm{\varepsilon}=\mathbf E[\mathbf u]-\bm{\mathcal E}\).

\subsection{Constitutive specification}
\label{Sec:APP_Residual_Constitutive}

We adopt the spectral split of \citet{MieheWelschingerHofacker2010},
evaluated at the elastic strain. Let \(\varepsilon_\alpha\) and
\(\widehat{\mathbf n}_\alpha\) be its principal values and orthonormal
principal directions. With \(\langle a\rangle_\pm=(a\pm|a|)/2\), define
\begin{equation}
    \bm{\varepsilon}^{\pm}
    =\sum_{\alpha=1}^{d}\langle\varepsilon_\alpha\rangle_\pm
    \widehat{\mathbf n}_\alpha\otimes\widehat{\mathbf n}_\alpha
    \label{Eqn:Residual_positive_negative_strains}
\end{equation}
The active and passive elastic energies are
\begin{equation}
    \psi^{\pm}(\bm{\varepsilon})
    =\frac{\lambda}{2}
    \langle\operatorname{tr}[\bm{\varepsilon}]\rangle_\pm^{2}
    +\mu\,\bm{\varepsilon}^{\pm}\bullet\bm{\varepsilon}^{\pm}
    \label{Eqn:Residual_spectral_split_energy}
\end{equation}
Only the active part is degraded:
\begin{align}
    &g(\phi)=(1-\eta)(1-\phi)^2+\eta
    \qquad 0<\eta\ll1
    \label{Eqn:Residual_degradation_function}\\
    &\psi(\bm{\varepsilon},\phi)
    =g(\phi)\psi^+(\bm{\varepsilon})+\psi^-(\bm{\varepsilon})
    \label{eq:degraded_elastic_energy}
\end{align}
The isotropic AT2 crack density is
\citep{BourdinFrancfortMarigo2000}
\begin{equation}
    \gamma\big(\phi,\mathrm{grad}[\phi]\big)
    =\frac{\phi^2}{2\ell}
    +\frac{\ell}{2}\mathrm{grad}[\phi]\bullet\mathrm{grad}[\phi]
    \label{Eqn:Residual_crack_density_isotropic}
\end{equation}
Here \(G>0\) and \(\ell>0\) are the spatially constant critical
energy-release rate and regularization length. The current stress is
\begin{equation}
    \mathbf T
    =\frac{\partial\psi (\bm{\varepsilon},\phi)}{\partial\bm{\varepsilon}}
    =g(\phi)\frac{\partial\psi^+}{\partial\bm{\varepsilon}}
    (\bm{\varepsilon})
    +\frac{\partial\psi^-}{\partial\bm{\varepsilon}}
    (\bm{\varepsilon})
    \label{eq:stress_split}
\end{equation}
At the undamaged residual state
\((\bm{\varepsilon},\phi)=(\bm{\varepsilon}_{\mathrm{res}},0)\),
this expression recovers \(\mathbf T_{\mathrm{res}}\).

\subsection{Incremental fracture problem}
\label{Sec:Residual_Incremental_Problem}

A subscript denotes evaluation at the corresponding loading step.
Let \(\mathcal U_{n+1}\) consist of displacement fields in
\([H^1(\Omega)]^d\) satisfying
\(\mathbf u=\overline{\mathbf u}_{n+1}\) on \(\Gamma_u\).
These data prescribe total displacement; the corresponding increment has
trace \(\overline{\mathbf u}_{n+1}-\mathbf u_{\mathrm{res}}\).
Irreversibility and the prescribed initial crack are incorporated through
\begin{equation}
    \mathcal D_n
    =\left\{\varphi\in H^1(\Omega)\;\middle|\;
    \phi_n\leq\varphi\leq1\ \text{a.e. in }\Omega
    \quad \varphi=1\ \text{on }\Gamma_0\right\}
    \label{Eqn:Residual_admissible_phase_field_space}
\end{equation}
where \(0\leq\phi_n\leq1\), and the condition on \(\Gamma_0\) is
understood in the trace sense. With \(\Pi\) evaluated at the current
loading data, the constrained incremental problem is
\begin{equation}
    (\mathbf u_{n+1},\phi_{n+1})
    \in\operatorname*{arg\,min}_{
    \mathbf u\in\mathcal U_{n+1},\;\phi\in\mathcal D_n}
    \Pi[\mathbf u,\phi;\bm{\mathcal E}]
    \label{eq:variational_problem}
\end{equation}
For the current fields
\((\mathbf u,\phi)=(\mathbf u_{n+1},\phi_{n+1})\), the first-order
conditions are mechanical equilibrium
\begin{equation}
\begin{aligned}
    &\mathrm{div}[\mathbf T]=\mathbf0
    &&\qquad\text{in }\Omega\\
    &\mathbf T\widehat{\mathbf n}=\overline{\mathbf t}_{n+1}
    &&\qquad\text{on }\Gamma_t
\end{aligned}
    \label{Eqn:Residual_mechanical_strong_form}
\end{equation}
and the phase-field variational inequality
\begin{equation}
    \int_\Omega
    \left[g'(\phi)\psi^+(\bm{\varepsilon})
    +\frac{G}{\ell}\phi\right](\varphi-\phi)\,\mathrm d\Omega
    +\int_\Omega G\ell\,\mathrm{grad}[\phi]
    \bullet\mathrm{grad}[\varphi-\phi]\,\mathrm d\Omega
    \geq0
    \qquad\forall\,\varphi\in\mathcal D_n
    \label{Eqn:Residual_phase_field_variational_inequality}
\end{equation}
These conditions do not establish global minimality. On a region
\(\Omega_{\mathrm{in}}\subset\Omega\setminus\Gamma_0\) where neither
a phase-field bound nor the irreversibility constraint is active, the
bulk phase-field equation reduces to
\begin{equation}
    G\left(\frac{\phi}{\ell}
    -\ell\,\mathrm{div}[\mathrm{grad}[\phi]]\right)
    +g'(\phi)\psi^+(\bm{\varepsilon})=0
    \qquad\text{in }\Omega_{\mathrm{in}}
    \label{Eqn:Residual_phase_field_strong_form_exact}
\end{equation}
The associated zero-normal-gradient condition holds on unprescribed
boundary portions admitting two-sided variations. Where a constraint is
active, the variational inequality remains the governing statement.
Strong forms are understood weakly when the fields are nonsmooth.

\subsection{History-field approximation}
\label{Sec:APP_Residual_History}

The computations use the history-field approximation of
\citet{MieheHofackerWelschinger2010} in place of the phase-field
variational inequality; equivalence to the constrained minimization is
not assumed. The history is initialized at the undamaged residual state
and updated at every loading or preparation increment:
\begin{align}
    &\mathcal H_0(\mathbf x)
    =\psi^+\big(\bm{\varepsilon}_{\mathrm{res}}(\mathbf x)\big)
    \label{Eqn:Residual_history_initialization}\\
    &\mathcal H_{n+1}(\mathbf x)
    =\max\left\{\mathcal H_n(\mathbf x),
    \psi^+\big(\bm{\varepsilon}_{n+1}(\mathbf x)\big)\right\}
    \label{Eqn:Residual_history_update}
\end{align}
Any zero-load relaxation after imposing \(\phi_0\) is included in these
updates; the history is not reset when external loading begins.
The phase-field problem used in the computations is
\begin{equation}
\begin{aligned}
    &G\left(\frac{\phi}{\ell}
    -\ell\,\mathrm{div}[\mathrm{grad}[\phi]]\right)
    +g'(\phi)\mathcal H=0
    &&\text{in }\Omega\setminus\Gamma_0\\
    &\phi=1
    &&\text{on }\Gamma_0\\
    &\mathrm{grad}[\phi]\bullet\widehat{\mathbf n}=0
    &&\text{on }\partial\Omega\setminus\Gamma_0
\end{aligned}
    \label{Eqn:Residual_phase_field_strong_form_history}
\end{equation}
The history update does not replace the prescribed initial-crack
condition. Only the phase-field equation uses \(\mathcal H\): the current
stress and \(\Pi\) retain \(\psi^+(\bm{\varepsilon})\).
Thus, \(\mathcal H\) is not an additional stored-energy term and is not
substituted into the potential used for the configurational analysis.

%==========================;
%  Supplementary material  ;
%==========================;
\section*{SUPPLEMENTARY MATERIAL}
Supplementary movies illustrating the simulation results for
each problem considered in this study are available in the
accompanying GitHub repository at
\url{https://github.com/CAMLKBN/PF_Residual_Stress_Codes}.

%=====================;
%  Data availability  ;
%=====================;
\section*{DATA AND CODE AVAILABILITY STATEMENT}
All data generated in this study are synthetic and can be
reproduced using the source code, which will be made publicly
available upon publication at
\url{https://github.com/CAMLKBN/PF_Residual_Stress_Codes}.
Additional information is available from the corresponding
author upon reasonable request.

%======================================;
%  Declaration of competing interests  ;
%======================================;
\vspace{0.1in}
\noindent\textbf{Declaration of Competing Interests.} The authors declare that they have no known competing financial interests or personal relationships that could have appeared to influence the work reported in this paper.

%===================;
%  Acknowledgments  ;
%===================;
\vspace{0.1in}
\noindent\textbf{Acknowledgments.}
The authors gratefully acknowledge the Research Computing Data Core at the University of Houston, United States, for providing access to the Carya computing cluster and computational support for the numerical simulations.

%================;
%  AI Statement  ;
%================;
\vspace{0.1in}
\noindent\textbf{Declaration of Generative AI Use.}
During the preparation of this manuscript, the authors
used ChatGPT (OpenAI) and Claude (Anthropic) to improve
the clarity and readability of the text. The authors
reviewed and edited the manuscript as necessary and
take full responsibility for the content of the
published article.

%=======================;
%  Funding declaration  ;
%=======================;
\vspace{0.1in}
\noindent\textbf{Funding Declaration.} This work was supported by the U.S. Army Research Office under Contract No. W911NF2510289.

%======================;
%  Include references  ;
%======================;
\bibliographystyle{abbrvnat}
\bibliography{Master_References}
%%%
\end{document}